\documentclass[11pt]{amsart}

\usepackage[a4paper,left=2cm,right=2cm,top=2.5cm,bottom=2.5cm]{geometry}
\usepackage{amsmath,amssymb,amsthm}
\usepackage{graphicx}
\usepackage{mathrsfs}
\DeclareMathAlphabet{\mathpzc}{OT1}{pzc}{m}{it}
\usepackage{tikz}
\usepackage[section]{placeins}
\usepackage{xcolor}
\usepackage[colorlinks=true,linkcolor=black,citecolor=black,urlcolor=black]{hyperref}

\numberwithin{equation}{section}

\usetikzlibrary{calc,arrows.meta,positioning}
\providecommand{\figfont}{\fontsize{8}{9.5}\selectfont}
\providecommand{\figsmall}{\fontsize{7}{8.3}\selectfont}
\definecolor{fC0}{RGB}{31,119,180}
\definecolor{fC1}{RGB}{255,127,14}
\definecolor{fC2}{RGB}{44,160,44}
\definecolor{fC3}{RGB}{214,39,40}
\definecolor{fC4}{RGB}{148,103,189}
\colorlet{cE}{fC0!85!black}
\colorlet{cN}{fC1!90!black}
\colorlet{cY}{fC2!80!black}
\colorlet{cI}{fC3}
\colorlet{cD}{fC4!85!black}

\newtheoremstyle{numberdot}
    {6pt}
    {\topsep}
    {\itshape}
    {}
    {\bfseries}
    {.}
    {0.5em}
    {}

\theoremstyle{numberdot}
\newtheorem{theorem}{Theorem}[section]
\newtheorem{lemma}[theorem]{Lemma}
\newtheorem{proposition}[theorem]{Proposition}
\newtheorem{remark}[theorem]{Remark}

\newcommand{\cof}{\operatorname{cof}}
\newcommand{\R}{\mathbb{R}}

\title[Data-driven incompressible finite elasticity]{Data-driven incompressible finite elasticity: recovery from data versus exploitation of a priori material structure}

\author{R.~Codina}
\address{{R.~Codina: Department of Civil and Environmental Engineering, Universitat Po\-li\-t\`ec\-ni\-ca de Ca\-ta\-lu\-nya (UPC), Jordi Girona 1--3, 08034 Barcelona, Spain; and International Centre for Numerical Methods in Engineering (CIMNE), Edifici C1, Campus Nord UPC, C/ Gran Capit\`a, S/N, 08034 Barcelona, Spain. ORCID: \href{https://orcid.org/0000-0002-7412-778X}{0000-0002-7412-778X}}}
\email{{ramon.codina@upc.edu}}

\author{C.~G.~Gebhardt}
\address{{C.~G.~Gebhardt: Geophysical Institute and Bergen Offshore Wind Centre, University of Bergen, All\'{e}gaten 70, 5007 Bergen, Norway. ORCID: \href{https://orcid.org/0000-0003-0942-5526}{0000-0003-0942-5526}}}
\email{{cristian.gebhardt@uib.no}}
\thanks{{Corresponding author: C.~G.~Gebhardt (cristian.gebhardt@uib.no).}}

\author{M.~Ortiz}
\address{{M.~Ortiz: Division of Engineering and Applied Science, California Institute of Technology, 1200 East California Boulevard, Pasadena, CA 91125, USA; and International Centre for Numerical Methods in Engineering (CIMNE) and Universitat Polit\`ecnica de Catalunya (UPC), Edifici C1, Campus Nord UPC, C/ Gran Capit\`a, S/N, 08034 Barcelona, Spain}}
\email{{ortiz@caltech.edu}}

\date{\today}

\begin{document}

\begin{abstract}
We compare two levels of a priori material information in data-driven finite elasticity. Part~I uses measured deformation gradients and total nominal stresses in the original Conti--M\"uller--Ortiz (CMO) problem, without enforcing incompressibility or augmenting the material data. For compatible gradients in $L^4$, we bound the determinant residual in $L^{4/3}$ by the kinematic discrepancy and the volume defect of the selected data. Thus incompressibility is recovered in the zero-discrepancy data limit under uniform gradient control, without a multiplier or penalty. Part~II exploits known incompressible behavior by imposing the determinant constraint on admissible states and extending each observation along its cofactor pressure line, in the spirit of the material-symmetry augmentation of Kirchdoerfer and Ortiz (KO). We establish constrained existence under coercivity and lower semicontinuity, the $L^1$ penalty limit, conditional exact penalization, and discrete nodal-penalty consistency and diagonal convergence. For fixed representatives, a cofactor-weighted inf--sup condition restores stress coercivity lost through noncompact pressure augmentation and yields unique pressure recovery in the separated static problem. We prove convergence of direct pressure sampling on expanding grids to the augmented problem for either admissible class, and quantify the sampling error for bounded pressure ranges. The two formulations agree at an attainable zero-deviation limit but need not agree for finite or inconsistent data. Manufactured computations show that explicit constraint enforcement suppresses persistent volume errors caused by biased data. The pressure-sampling estimates quantify the reduction in required observations, and in the computations direct sampling remains markedly less accurate than the augmented block, even on fine pressure grids and at a much higher cost.
\end{abstract}


\maketitle

\section{Introduction}\label{sec:intro}

Data-driven computational mechanics poses boundary-value problems directly in phase space, bypassing the identification of a constitutive law \cite{KirchdoerferOrtiz2016,KirchdoerferOrtiz2017}. The material data comprise observed or attainable states and need not be the graph of a function. In finite elasticity, the local state consists of the deformation gradient $F$ and the first Piola--Kirchhoff (nominal) stress $P$ \cite{NguyenKeip2018,GebhardtEtAl2020}. Compatibility and force equilibrium constrain the computed fields independently of the material information. The solution is obtained by minimizing the deviation between an admissible state and a material state. This separation is particularly useful for sparse or inconsistent observations, when the two sets may not intersect.

Conti, M\"uller and Ortiz (CMO) established the mathematical foundations of data-driven elasticity in \cite{ContiMuellerOrtiz2018,ContiMuellerOrtiz2020}. In finite kinematics they use work-conjugate fields in $L^p\times L^{p'}$ and a convex function and its conjugate to measure the discrepancy. Material coercivity, expressed in terms of the work $F:P$, yields compactness, and div--curl closedness gives conditional attainment at zero deviation. Neither condition guarantees that the infimum is zero for specified loads and boundary values. For general data, positive-distance minimization also calls for suitable weak lower semicontinuity. Compensated compactness \cite{Murat1978,Tartar1979} establishes weak closure of moment equilibrium along compatible and equilibrated sequences. Our companion treatment \cite{CodinaGebhardtOrtiz2026b} develops hard, multiplier and penalty enforcement of this nonlinear constraint.

Here we ask what is gained, mathematically and computationally, by exploiting a priori knowledge of incompressible material behavior rather than recovering that behavior entirely from observations. Incompressibility differs from a universal balance law: it is a constitutive restriction on the class of materials considered. Accordingly, the standard CMO admissible set need not contain the determinant constraint if the constitutive restriction is to be inferred from data. Conversely, when incompressibility is known, it is natural both to require $\det F=1$ of the computed states and to exploit the pressure indeterminacy of the material in the construction of the data set. These are independent uses of the same prior information. Neither changes the CMO deviation.

Part~I provides the baseline with no such prior information used by the solver. Measured pairs $(\tilde F,\tilde P)$ are used directly, with $\tilde P$ the total nominal stress. Neither exact isochoricity of the data nor exact isochoricity of the reconstructed deformation is assumed. Different pressures at a fixed deformation must be covered by the observations. If the ideal incompressible material data are sampled sufficiently accurately and a zero-deviation solution is accessible, incompressibility should emerge as the data converge. We make this assertion precise without requiring convergence of the full stress: a determinant estimate controls the volume defect by the gradient mismatch and the volume defect of the selected material states. Uniform gradient control is essential. For fixed inconsistent data, merely refining the mesh need not reduce that defect. In the baseline singleton problem without moment balance, both the kinematic and static problems are strictly convex on their respective affine spaces, their solutions are unique, and conforming finite element approximations converge strongly without an incompressibility multiplier or a pressure inf--sup hypothesis.

Part~II exploits a priori knowledge of incompressible behavior. First, the admissible set is restricted by $\det F=1$, so that the continuous reconstruction is isochoric independently of the accuracy of the observations. The choice $p=4$ in three dimensions gives a reflexive determinant residual space $L^{4/3}$ and weak continuity of minors. Thus, in parallel with the angular-momentum companion paper \cite{CodinaGebhardtOrtiz2026b}, we develop existence, multiplier and penalty formulations for the additional nonlinear constraint. Moment balance may also be imposed in the continuous theory. Second, we exploit the geometry of the incompressible material set. Kirchdoerfer and Ortiz (KO) \cite{KirchdoerferOrtiz2016} reduce material sampling requirements by augmenting observations with their orbits under known material symmetries. In the present setting the constitutive response on the isochoric manifold determines stress only modulo the normal to that manifold: $P=DW(F)-q\cof F$ for a stored energy $W$ \cite{Ciarlet1988}. A single measured stress therefore generates a pressure line at its measured gradient. Unlike the compact rotations of KO, these translations form a noncompact group, and the augmented set violates ordinary CMO material coercivity. This provides a genuine mathematical motivation for the pressure analysis, as distinct from the enforcement of the determinant. We also distinguish this approach from earlier treatments of nearly incompressible data-driven elasticity \cite{ZhengEtAl2023}.

The principal results of Part~II are conditional attainment for general material sets under coercivity and weak lower semicontinuity, attainment for feasible fixed total-stress data, existence and sequential weak $\Gamma$-convergence of the integral $L^1$ penalty, and finite-weight exactness under a bounded global saddle-point multiplier. Fixed pressure-augmented representatives admit a quotient formulation with a projection depending on the data alone. A cofactor-weighted inf--sup inequality controls the missing stress component through equilibrium, restores coercivity and gives unique stress and relative pressure in the separated static problem. The Piola identity supplies a sufficient condition for this inequality. The same fixed-cofactor argument yields convergence of direct sampling on expanding pressure grids to the augmented deviation, whether or not the determinant is imposed on the admissible set. We give conditions for the two principal formulations, the baseline (direct data on $\mathcal E_0$) and the formulation with both priors (augmented data on $\mathcal E_I$), to have the same limit, and an error bound on a bounded pressure range. This shows precisely how an extra material sampling dimension may be replaced by an analytical operation, but not that every finite sample or every positive-distance reconstruction yields the same solution.

The finite element analysis draws on PDE-constrained optimization \cite{BazonEtAl2026,CodinaEtAl2026}. Direct sampling requires only mesh and data consistency. Explicit constraint enforcement adds a third approximation parameter in the penalty formulation. We distinguish the integral penalty from the nodal $\ell^1$ residual used in the computations, prove the liminf consistency of the latter and give a diagonal convergence theorem. For fixed singleton data, slowly increasing weights admit recovery sequences without exact discrete incompressibility. The pressure-augmented static block converges under a uniform discrete cofactor inf--sup bound. These results separate the mathematical gains of the prior (exact continuous incompressibility and reduced sampling) from its costs (nonconvex constrained minimization, additional multipliers and stability questions). The direct baseline, while algorithmically simpler, may require considerably more material data.

The manufactured twisting-column examples supply a controlled comparison of constrained and unconstrained kinematics for fixed exact or volumetrically perturbed data and test recovery of a missing reaction by pressure augmentation. They are reconstructions of prescribed spatial fields, not independently sampled constitutive databases. We quantify the observed benefit of the hard constraint and give an analytical sampling-cost comparison for the manufactured pressure range. We also compute the ordinary static block of Part~I with total-stress data, with the representative alone and with directly sampled pressure lines, and compare its stress accuracy and cost with those of the augmented block.

The paper is organized as follows. Part~I introduces the standard unconstrained-in-volume CMO problem, establishes recovery of incompressibility from data in Section~\ref{sec:continuous}, and gives the direct-data finite element theory in Section~\ref{sec:discrete}. Part~II begins with exact constraint enforcement and its penalty analysis in Section~\ref{sec:constraint}. Section~\ref{sec:contdec} addresses pressure augmentation and connects the two sampling approaches. Section~\ref{sec:augFE} develops the discrete constrained and augmented formulations. Section~\ref{sec:numball} reports the numerical experiments and Section~\ref{sec:assessment} assesses the benefits and costs of the prior knowledge, including the four possible combinations of admissibility and sampling. Section~\ref{sec:conclusions} summarizes the results and open questions.

\part{Direct material sampling: incompressibility not exploited a priori}\label{part:direct}

In this first part, we investigate the extent to which incompressible material behavior can be recovered from material data alone, without exploiting any a priori knowledge of incompressibility. To this end, we adopt the original data-driven formulation of CMO \cite{ContiMuellerOrtiz2020}, retaining both their admissible class, without a restriction on the determinant of the deformation gradient, and their discrepancy functional. The measured deformation gradients and total nominal stresses are used directly, without preprocessing or augmentation of the material data set. In particular, neither the measured nor the computed deformation gradients are required to be exactly isochoric, and the pressure indeterminacy characteristic of incompressible materials must be resolved through adequate sampling of the material response.

Our principal objective is to establish conditions under which incompressibility emerges in the limit of increasingly accurate and comprehensive material data. We show that the incompressibility defect of the computed deformation can be controlled in terms of the kinematic discrepancy and the incompressibility defect of the selected material states. Under appropriate boundedness and convergence conditions, incompressibility is thus recovered without introducing additional constraints, Lagrange multipliers or penalty terms. By contrast, for imperfect or insufficiently sampled data, incompressibility need not be recovered, even in the limit of vanishing mesh size.

The continuous and discrete formulations developed in this part provide a reference against which to assess the benefits and costs of exploiting a priori knowledge of incompressible material behavior. In Part~II, we investigate how such knowledge can be used both to restrict the admissible class and to reduce material sampling requirements, and elucidate the additional mathematical and computational issues arising from these two uses of prior information.

\section{Continuous theory}\label{sec:continuous}

We first set out the continuous phase-space problem and the compactness properties needed to study its solutions. The distinction between recovery at zero distance and reconstruction at positive distance is central to the analysis. We then specialize to prescribed total-stress data, for which the kinematic and static reconstructions can be studied separately.

\subsection{Classical three-dimensional finite elasticity}\label{sec:setting}

We recall the classical equations of finite elasticity and the constitutive role of incompressibility, following the conventions of \cite{Ciarlet1988}. These equations specify the target response against which the data-driven reconstructions will be assessed.

Let $\Omega\subset\R^3$ be bounded, connected and Lipschitz, with disjoint relatively open Dirichlet and Neumann parts $\Gamma_D,\Gamma_N$ covering the boundary up to surface-null sets, and both of positive surface measure. Let $\nu$ denote the outward normal. The characteristic length and stress are $\ell$ and $\kappa$. As in CMO, the phase space uses conjugate exponents $p,p'$; throughout this work we take $p=4$, $p'=4/3$. Deformations belong to $\ell W^{1,4}$, gradients are dimensionless and nominal stresses belong to $\kappa L^{4/3}$. Tensor and vector target spaces will be suppressed where unambiguous. Let $g$ be the trace of an $\ell W^{1,4}$ deformation on $\Gamma_D$, and let $W_g=\ell W^{1,4}_g$ and $W_0=\ell W^{1,4}_0$ denote the affine space with this trace and the space with zero trace on $\Gamma_D$, respectively. The body force $f$ and nominal traction $h$ define a bounded functional on $W_0$,
\begin{equation}
    \mathscr R(v)=\int_\Omega f\cdot v\,\mathrm dx+\int_{\Gamma_N}h\cdot v\,\mathrm ds.
\end{equation}
The classical field equations for the material of interest are
\begin{align}
    F&=\nabla\varphi,\quad \varphi=g\text{ on }\Gamma_D,\tag{C}\\
    \int_\Omega P:\nabla v\,\mathrm dx&=\mathscr R(v), \quad\forall v\in W_0,\tag{B}\\
    \det F&=1\quad\text{a.e. in }\Omega.\tag{I}
\end{align}
The first two equations express compatibility and force equilibrium. The last equation is the constitutive kinematic restriction of incompressibility. It is recalled here to identify the target behavior, but is not imposed on the admissible set of Part~I. In classical elasticity without body couples one additionally requires $PF^T=FP^T$. For a differentiable objective stored energy on the isochoric manifold $\det F=1$, the stress response is specified only modulo the normal $D(\det)(F)=\cof F$; choosing a smooth extension $W$ of the energy gives $P=DW(F)-q\cof F$.

\subsection{Data-driven formulation}

Following CMO \cite{ContiMuellerOrtiz2020}, we distinguish the constraints on computed fields from the description of the material response. This distinction allows the same phase space and deviation functional to be used in both parts of the paper.

\subsubsection{Phase space and admissible sets}
The phase space is the reflexive Banach space
\begin{equation}
    Z=L^4(\Omega;\R^{3\times3})\times\kappa L^{4/3}(\Omega;\R^{3\times3}).
\end{equation}
For estimates involving both fields we absorb the fixed dimensional scales into constants (equivalently, use dimensionless variables). Define
\begin{align*}
    \mathcal E_0&=\{(\nabla\varphi,P):\varphi\in W_g,\ P\in\mathcal S\},\\
    \mathcal S&=\{P\in\kappa L^{4/3}:\text{(B) holds}\},\quad
    \mathpzc{a}(F)=\det F-1,\\
    \mathcal K&=\{\varphi\in W_g:\mathpzc{a}(\nabla\varphi)=0\text{ a.e.}\},\\
    \mathcal E_I&=\{(F,P)\in\mathcal E_0:\mathpzc{a}(F)=0\text{ a.e.}\},\quad
    \mathpzc{b}(F,P)=PF^T-FP^T,\\
    \mathcal E_{IA}&=\{(F,P)\in\mathcal E_I:\mathpzc{b}(F,P)=0\text{ a.e.}\}.
\end{align*}
The set $\mathcal E_0$ is affine and weakly sequentially closed: Poincar\'e's inequality with the fixed trace (see, e.g., \cite{Evans2010,Ciarlet1988}) controls the deformations, and (B) is linear and weakly continuous. Norms of deformations are scaled as $\|v\|_{W^{1,4}}=\ell^{-1}\|v\|_{L^4}+\|\nabla v\|_{L^4}$. The choice $p>3$ gives continuous deformations by Morrey's embedding \cite{Evans2010} and excludes point cavitation, but not global self-interpenetration. Global injectivity is not imposed. We assume $\mathcal K\ne\emptyset$ whenever a finite-energy constrained state is needed; for the problem with moment balance, nonemptiness of $\mathcal E_{IA}$ is a separate hypothesis. The stress set is nonempty: minimization of $\int_\Omega\kappa|\nabla u|^4/4\,\mathrm dx-\mathscr R(u)$ on $W_0$ gives, by coercivity and strict convexity, a unique $u$ whose Euler equation says that $\kappa|\nabla u|^2\nabla u\in\mathcal S$.

Part~I uses $\mathcal E_0$ as its admissible set. Part~II uses $\mathcal E_I$ and, as the base set of the multiplier and penalty formulations and with pressure-augmented data, also $\mathcal E_0$; $\mathcal E_I$ is defined here for subsequent comparison. Moment balance may be imposed on either class by intersecting it with $\{(F,P)\in Z:\ \mathpzc b(F,P)=0\}$; we denote the moment-balanced subset of $\mathcal E_0$ by $\mathcal E_A$. In particular, the separated computations below do not enforce moment balance; even moment-balanced observations do not ensure moment balance of a positive-distance reconstruction. Its simultaneous imposition is natural when full mechanical admissibility is sought, as discussed in the companion paper \cite{CodinaGebhardtOrtiz2026b}.

\subsubsection{Material data and deviation functional}
A local material set $\mathcal D_{\rm loc}\subset\R^{3\times3}\times\R^{3\times3}$ describes the states attainable by the material, and $\mathcal D\subset Z$ is the set of measurable fields with values in $\mathcal D_{\rm loc}$ a.e. We also allow spatially dependent closed local sets, including prescribed singleton fields. For local formulations we assume a nonempty measurable closed-valued family admitting integrable near-optimal selections whenever the integral of the pointwise infimum is finite. These hypotheses hold for the usual fixed nonempty closed local sets and the prescribed singleton fields under consideration. Material-frame indifference of a constitutive data set is invariance under $(F',P')\mapsto(QF',QP')$ for $Q\in SO(3)$. Exact incompressible data satisfy $\det F'=1$, but observations need not satisfy this relation. Part~I does not impose a determinant constraint on either the observations or the computed field. The ideal material restriction is used to study convergence, not to preprocess data. In Part~I we take $\mathcal D_{\rm loc}=\mathcal D_{\rm loc}^{\rm meas}$, the directly supplied observations; for a finite data set,
\begin{equation}\label{eq:directData}
    \mathcal D_{\rm loc}^{\rm meas}
    =\{(\tilde F_i,\tilde P_i):i=1,\ldots,n_{\rm d}\}.
\end{equation}
No constitutive pressure translations are generated in this part. In Part~II we restrict the admissible set and also replace the material set by its augmented counterpart.

For an admissible state $(F,P)$ and a material state $(F',P')$, the deviation function is
\begin{equation}\label{eq:CMOdistance}
    d((F,P),(F',P'))=\psi(F-F')+\psi^*(P-P'),
\end{equation}
with the convex-conjugate pair
\begin{equation}
    \psi(G)=\frac\kappa2|G|^2+\frac{\kappa\gamma}4|G|^4,\quad \psi^*(X)=\sup_{G}\big(X:G-\psi(G)\big),\quad\gamma>0.
\end{equation}
The dimensionless weight $\gamma$ is fixed. By the standard properties of convex conjugacy \cite{Rockafellar1970}, both functions are smooth, strictly convex and isotropic, with two-sided growth estimates of powers $4$ and $4/3$, respectively, up to additive constants. In particular,
\begin{equation}
    c\kappa^{-1/3}|X|^{4/3}-C^*\kappa\le\psi^*(X)\le\min\{|X|^2/(2\kappa),C\kappa^{-1/3}|X|^{4/3}\},
\end{equation}
where the positive constants depend only on $\gamma$. Explicitly,
\begin{equation}
    \psi^*(X)=\frac\kappa2\,t^2+\frac{3\kappa\gamma}4\,t^4,\quad t=\frac{2}{\sqrt{3\gamma}}\,\sinh\!\Big(\frac13\operatorname{arsinh}\Big(\frac{3\sqrt{3\gamma}}{2}\,\frac{|X|}{\kappa}\Big)\Big).
\end{equation}
The derivative maps are mutually inverse, with $D\psi(G)=\kappa(1+\gamma|G|^2)G$ and $D\psi^*(X)=tX/|X|$ for $X\ne0$, $D\psi^*(0)=0$. Convexity concerns the auxiliary deviation, not a physical stored energy. Define
\begin{align*}
    \Psi_0(F,P)&=\inf_{(F',P')\in\mathcal D}\int_\Omega d((F,P),(F',P'))\,\mathrm dx,\\
    J^0(F,P)&=I_{\mathcal E_0}(F,P)+\Psi_0(F,P),\quad J(F,P)=I_{\mathcal E_I}(F,P)+\Psi_0(F,P),
\end{align*}
where $I_A$ is zero on $A$ and $+\infty$ elsewhere. In the local setting, $\Psi_0$ is equivalently the integral of the pointwise infimum under the selection hypothesis above. The data-driven problem is
\begin{equation}\label{eq:general}
    \inf_{(F,P)\in\mathcal E_0,\ (F',P')\in\mathcal D}\int_\Omega d((F,P),(F',P'))\,\mathrm dx=\inf_{z\in Z}J^0(z).
\end{equation}
The function $J$ is the comparison problem with explicit volume enforcement, treated in Part~II. Replacing $\mathcal E_0$ by $\mathcal E_A$ (or $\mathcal E_I$ by $\mathcal E_{IA}$) also imposes moment balance. In particular, the constraint (I) is not used to compute the solution of \eqref{eq:general}.

\subsection{Coercivity, compactness and closedness}
The CMO coercivity condition \cite{ContiMuellerOrtiz2020} requires, in dimensionless variables, constants $c_F,c_P>0$, $c\ge0$ such that
\begin{equation}\label{eq:datacoercivity}
    c_F|F'|^4+c_P|P'|^{4/3}-c\le F':P'\quad\text{for all }(F',P')\in\mathcal D_{\rm loc}.
\end{equation}
For spatially dependent data the constants are assumed uniform. This condition expresses a restriction on the material set, not convexity of a constitutive relation. A bounded local data set satisfies it with a sufficiently large $c$.

Combining the material work inequality with the equilibrium identity gives the fundamental compactness estimate. We record the specialization of the CMO argument \cite{ContiMuellerOrtiz2020} to $p=4$, since the same estimate will be used in the discrete setting.

\begin{proposition}[Fundamental estimate]\label{prop:compact}
Under \eqref{eq:datacoercivity}, there is a constant $C$ such that for every $(F,P)\in\mathcal E_0$ and every $(F',P')\in\mathcal D$,
\begin{equation}
    \|F\|_{L^4}^4+\|P\|_{L^{4/3}}^{4/3}+\|F'\|_{L^4}^4+\|P'\|_{L^{4/3}}^{4/3}
    \le C\Big(1+\int_\Omega d((F,P),(F',P'))\,\mathrm dx\Big).
\end{equation}
\end{proposition}
\begin{proof}
Let $\varphi_g\in W_g$ be a fixed lifting. Testing (B) with $\varphi-\varphi_g$ gives
\begin{equation}
    \int_\Omega F:P\,\mathrm dx=\int_\Omega\nabla \varphi_g:P\,\mathrm dx+\mathscr R(\varphi-\varphi_g)
    \le C_0(1+\|F\|_{L^4}+\|P\|_{L^{4/3}}).
\end{equation}
Write $A=F-F'$ and $B=P-P'$. The growth estimates bound $\|A\|_{L^4}^4+\|B\|_{L^{4/3}}^{4/3}$ by a constant times one plus the deviation. Expanding $F:P=F':P'+A:P'+F':B+A:B$ and using \eqref{eq:datacoercivity} yields an estimate for $c_F\|F'\|_{L^4}^4+c_P\|P'\|_{L^{4/3}}^{4/3}$ in terms of $1+\|F\|_{L^4}+\|P\|_{L^{4/3}}$ and the three mixed products. Substitute $\|F\|_{L^4}\le\|F'\|_{L^4}+\|A\|_{L^4}$ and the analogous stress bound. H\"older's inequality and Young's inequality with conjugate exponents $4,4/3$ absorb the terms involving $F',P'$ into the left-hand side, leaving $C(1+\|A\|_{L^4}^4+\|B\|_{L^{4/3}}^{4/3})$. The triangle inequalities give the asserted estimate for the admissible fields as well.
\end{proof}

A sequence $(F_j,P_j)$ is div--curl convergent if it converges weakly in $Z$ and the rowwise curls of $F_j$ and divergences of $P_j$ converge strongly in $W^{-1,4}$ and $W^{-1,4/3}$, respectively. CMO \cite{ContiMuellerOrtiz2020} call a material set div--curl closed if it contains the limits of its div--curl convergent sequences. If $z_j\in\mathcal E_0$, $z_j'\in\mathcal D$ and the deviation tends to zero, then $z_j-z_j'\to0$ strongly in $Z$. For the stress difference, which is quadratic near zero, this follows by splitting at a fixed positive amplitude: on the small-amplitude part use the quadratic bound from below and H\"older's inequality on the bounded domain, and on its complement use the $4/3$-power bound from below. Proposition~\ref{prop:compact} supplies boundedness. Any weak cluster point of the two sequences is common to both, and the material sequence div--curl converges to it since the admissible sequence has zero curl and fixed divergence. This is the zero-distance compactness argument of CMO; it does not require a constitutive graph.

\subsection{Weak continuity of the determinant and admissible-set closure}

To pass to the limit in the constraints, we use the weak continuity of minors of compatible gradients and, when moment equilibrium is included, the div--curl lemma. The following lemma collects the closure and lower-semicontinuity properties that will also be used in the constrained and penalized problems of Part~II.

\begin{lemma}[Weak stability of the constraints]\label{lem:detclosed}
If $(F_j,P_j)\in\mathcal E_0$ converges weakly to $(F,P)$ in $Z$, then $(F,P)\in\mathcal E_0$ and
\begin{equation}
    \cof F_j\rightharpoonup\cof F\ \text{in }L^2,\quad \mathpzc{a}(F_j)\rightharpoonup \mathpzc{a}(F)\ \text{in }L^{4/3}.
\end{equation}
Consequently $\mathcal E_I$, $\mathcal E_A$ and $\mathcal E_{IA}$ are weakly sequentially closed, and $\mathcal P(F)=\int_\Omega|\mathpzc{a}(F)|\,\mathrm dx$ is weakly sequentially lower semicontinuous on $\mathcal E_0$.
\end{lemma}
\begin{proof}
The trace and Poincar\'e estimate yield weak $W^{1,4}$ convergence of the associated deformations. Weak continuity of minors for gradients \cite{Ball1977,Mueller1990,ContiMuellerOrtiz2020} yields distributional convergence of the cofactors and determinants. Their boundedness in the reflexive spaces $L^2$ and $L^{4/3}$ identifies the weak limits. If $\mathpzc{a}(F_j)=0$, then $\mathpzc{a}(F)=0$. If also moment balance holds, the rowwise div--curl lemma \cite{Murat1978,Tartar1979,ContiMuellerOrtiz2020} gives $P_jF_j^T\to PF^T$ in distributions because the curls and divergences are fixed; symmetry is preserved. Finally $\mathcal P$ is the $L^1$ norm of $\mathpzc{a}(F)$, a convex continuous functional of the residual in $L^{4/3}$ on the bounded domain, hence weakly lower semicontinuous.
\end{proof}
Unlike the bilinear angular-momentum residual, the determinant residual depends only on compatibility, not on equilibrium. This distinction is important discretely, where force equilibrium is tested on a finite-dimensional space. If moment balance is imposed simultaneously, the div--curl argument remains valid in the continuum; its discrete counterpart requires separate control of the products as in \cite{CodinaGebhardtOrtiz2026b}.

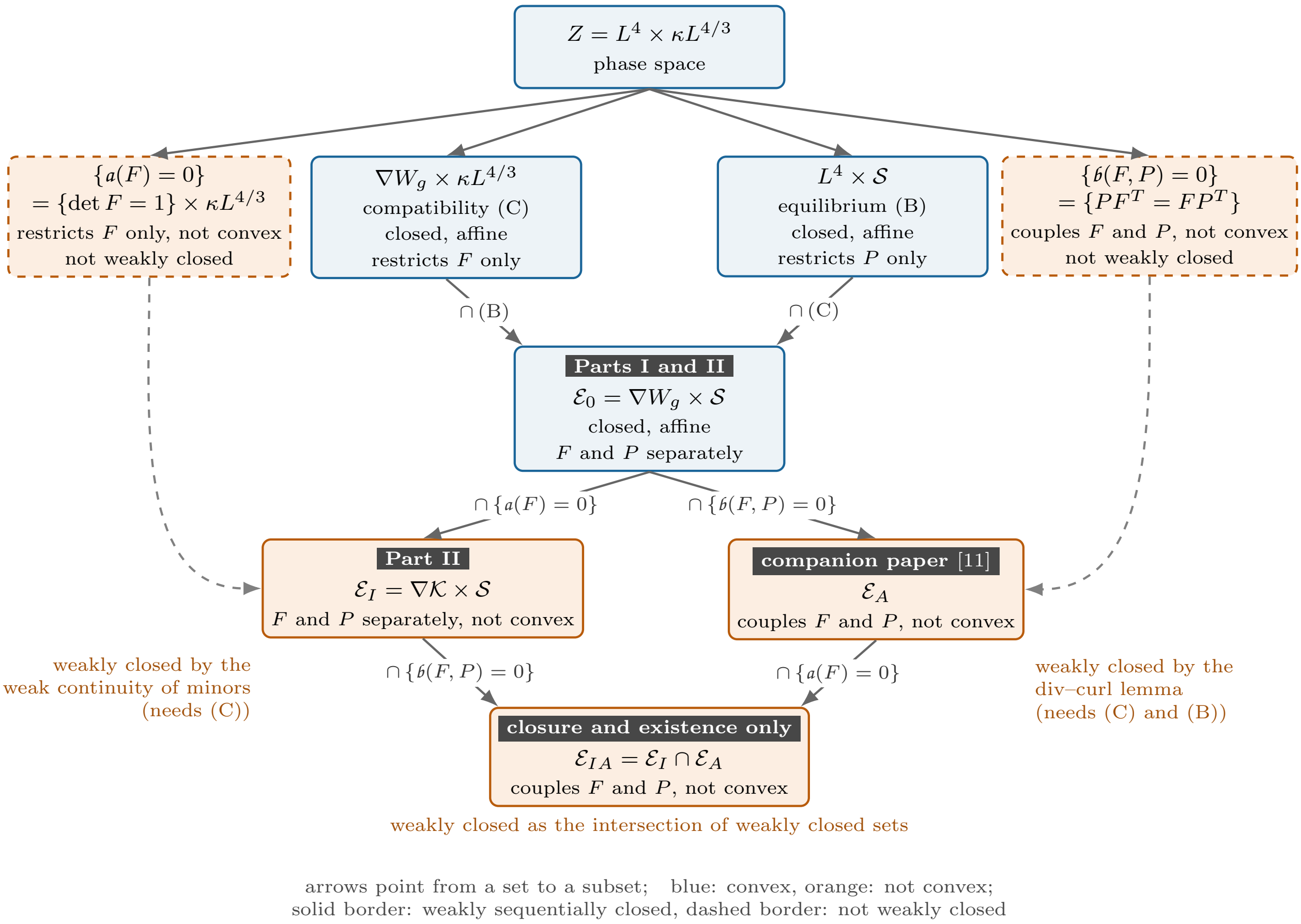
\begin{figure}[ht]
\centering
\providecommand{\partTag}[1]{{\setlength{\fboxsep}{1.5pt}\colorbox{black!72}{\textcolor{white}{\figsmall\bfseries\,#1\,}}}}
\begin{tikzpicture}[>=Latex,font=\figfont,
  set/.style={rounded corners=3pt,align=center,inner sep=3pt,minimum width=3.45cm,minimum height=1.05cm,line width=0.8pt},
  cvx/.style={set,draw=cE,fill=cE!8},
  ncv/.style={set,draw=cN!80!black,fill=cN!12},
  open/.style={dashed},
  inc/.style={->,thick,black!60},
  lab/.style={midway,fill=white,inner sep=1.5pt,font=\figsmall,text=black!80},
]
\def\gapV{0.85cm}%
\node[cvx,anchor=north] (Z) at (0,0) {$Z=L^4\times\kappa L^{4/3}$\\[1pt]{\figsmall phase space}};
\coordinate (r2) at ($(Z.south)+(0,-\gapV)$);
\node[ncv,open,anchor=north] (A) at (-6.4,0 |- r2) {$\{\mathpzc a(F)=0\}$\\$=\{\det F=1\}\times\kappa L^{4/3}$\\[1pt]{\figsmall restricts $F$ only, not convex}\\{\figsmall not weakly closed}};
\node[cvx,anchor=north] (C) at (-2.6,0 |- r2) {$\nabla W_g\times\kappa L^{4/3}$\\[1pt]{\figsmall compatibility (C)}\\{\figsmall closed, affine}\\{\figsmall restricts $F$ only}};
\node[cvx,anchor=north] (Q) at (2.6,0 |- r2) {$L^4\times\mathcal S$\\[1pt]{\figsmall equilibrium (B)}\\{\figsmall closed, affine}\\{\figsmall restricts $P$ only}};
\node[ncv,open,anchor=north] (B) at (6.4,0 |- r2) {$\{\mathpzc b(F,P)=0\}$\\$=\{PF^T=FP^T\}$\\[1pt]{\figsmall couples $F$ and $P$, not convex}\\{\figsmall not weakly closed}};
\path let \p1=(A.south),\p2=(C.south),\p3=(Q.south),\p4=(B.south),\n1={min(\y1,\y2,\y3,\y4)} in coordinate (r3) at (0,\n1-\gapV);
\node[cvx,anchor=north] (E0) at (0,0 |- r3) {\partTag{Parts I and II}\\[2pt]$\mathcal E_0=\nabla W_g\times\mathcal S$\\[1pt]{\figsmall closed, affine}\\{\figsmall $F$ and $P$ separately}};
\coordinate (r4) at ($(E0.south)+(0,-\gapV)$);
\node[ncv,anchor=north] (EI) at (-2.9,0 |- r4) {\partTag{Part II}\\[2pt]$\mathcal E_I=\nabla\mathcal K\times\mathcal S$\\[1pt]{\figsmall $F$ and $P$ separately, not convex}};
\node[ncv,anchor=north] (EA) at (2.9,0 |- r4) {\partTag{companion paper {\hypersetup{citecolor=white}\cite{CodinaGebhardtOrtiz2026b}}}\\[2pt]$\mathcal E_A$\\[1pt]{\figsmall couples $F$ and $P$, not convex}};
\path let \p1=(EI.south),\p2=(EA.south),\n1={min(\y1,\y2)} in coordinate (r5) at (0,\n1-\gapV);
\node[ncv,anchor=north] (EIA) at (0,0 |- r5) {\partTag{closure and existence only}\\[2pt]$\mathcal E_{IA}=\mathcal E_I\cap\mathcal E_A$\\[1pt]{\figsmall couples $F$ and $P$, not convex}};
\draw[inc] (Z.south) -- (A.north);
\draw[inc] (Z.south) -- (C.north);
\draw[inc] (Z.south) -- (Q.north);
\draw[inc] (Z.south) -- (B.north);
\draw[inc] (C.south) -- node[lab]{$\cap$\,(B)} ($(E0.north west)+(0.12,0)$);
\draw[inc] (Q.south) -- node[lab]{$\cap$\,(C)} ($(E0.north east)+(-0.12,0)$);
\draw[inc] (E0.south) -- node[lab]{$\cap\,\{\mathpzc a(F)=0\}$} (EI.north);
\draw[inc] (E0.south) -- node[lab]{$\cap\,\{\mathpzc b(F,P)=0\}$} (EA.north);
\draw[inc] (EI.south) -- node[lab]{$\cap\,\{\mathpzc b(F,P)=0\}$} ($(EIA.north west)+(0.12,0)$);
\draw[inc] (EA.south) -- node[lab]{$\cap\,\{\mathpzc a(F)=0\}$} ($(EIA.north east)+(-0.12,0)$);
\draw[inc,dashed,gray] (A.south) to[out=-90,in=180] (EI.west);
\draw[inc,dashed,gray] (B.south) to[out=-90,in=0] (EA.east);
\node[cN!70!black,align=right,anchor=north east,yshift=-3pt,font=\figsmall] at (EI.south west) {weakly closed by the\\weak continuity of minors\\(needs (C))};
\node[cN!70!black,align=left,anchor=north west,yshift=-3pt,font=\figsmall] at (EA.south east) {weakly closed by the\\div--curl lemma\\(needs (C) and (B))};
\node[cN!70!black,align=center,anchor=north,font=\figsmall] (nIA) at (EIA.south) {weakly closed as the intersection of weakly closed sets};
\node[anchor=north,align=center,font=\figsmall,text=black!72] at ($(nIA.south)+(0,-0.3)$)
  {arrows point from a set to a subset;\quad blue: convex, orange: not convex;\\
   solid border: weakly sequentially closed, dashed border: not weakly closed};
\end{tikzpicture}
\caption{Inclusions among the admissible and constraint sets: arrows point from a set to a subset, and labels give the condition added. In the diagram, $\{\mathpzc a(F)=0\}$ and $\{\mathpzc b(F,P)=0\}$ abbreviate $\{(F,P)\in Z:\ \mathpzc a(F)=0\}$ and $\{(F,P)\in Z:\ \mathpzc b(F,P)=0\}$.}\label{fig:sets}
\end{figure}

Figure~\ref{fig:sets} summarizes the inclusions among these sets, where $\nabla W_g$ and $\nabla\mathcal K$ denote the gradients of the deformations in $W_g$ and $\mathcal K$. Compatibility (C) and equilibrium (B) define closed affine, hence convex and weakly closed, sets, and $\mathcal E_0$ is their intersection. $\mathcal E_0$ is used in both parts, in Part~II with pressure-augmented data. The constraint $\mathpzc a(F)=0$ restricts $F$ alone, so $\mathcal E_I=\nabla\mathcal K\times\mathcal S$ still restricts $F$ and $P$ separately. The constraint $\mathpzc b(F,P)=0$ couples them, and so does $\mathcal E_A$. Neither constraint set is convex or weakly closed by itself. Lemma~\ref{lem:detclosed} shows that they become weakly closed on compatible gradients and on $\mathcal E_0$, respectively. Hence $\mathcal E_I$, $\mathcal E_A$ and $\mathcal E_{IA}$ are in general not convex but weakly sequentially closed. For $\mathcal E_{IA}$ only closure and existence are stated.

\subsection{Recovery of classical incompressible elasticity from data}

We now examine when the constitutive restriction of incompressibility is recovered without being imposed. We first recall the zero-distance compactness result of CMO \cite{ContiMuellerOrtiz2020}, specialized to the admissible classes considered here. A subsequent estimate treats the determinant residual directly, without requiring compactness of the stresses.

\begin{theorem}[Conditional zero-distance attainment]\label{thm:zero}
Assume \eqref{eq:datacoercivity}, div--curl closedness of $\mathcal D$, and that the infimum in \eqref{eq:general} is zero. Then the infimum is attained in $\mathcal E_0\cap\mathcal D$. If the ideal material states satisfy $\det F'=1$, the solution belongs to $\mathcal E_I$ without enforcing (I) in the minimization. If the ideal data also satisfy moment balance, it belongs to $\mathcal E_{IA}$. The zero-distance attainment assertion also holds for the problem restricted to any of the weakly closed classes $\mathcal E_A$, $\mathcal E_I$ or $\mathcal E_{IA}$, if the corresponding infimum is zero.
\end{theorem}
\begin{proof}
Apply the preceding compactness argument to a sequence of admissible and material states with deviation tending to zero. Its common weak limit is in $\mathcal D$ by div--curl closedness and in the chosen admissible class by Lemma~\ref{lem:detclosed} and the div--curl lemma. Membership in the ideal material set supplies any constitutive restrictions stated in the theorem.
\end{proof}
This is CMO's zero-distance theorem \cite{ContiMuellerOrtiz2020} applied without prescribing volume preservation. An exact incompressible response may consist of whole pressure lines $DW(F')-q\cof F'$ at $\det F'=1$. Such a set fails ordinary material coercivity; hence the theorem cannot automatically be applied to its unrestricted pressure range. Nor does it establish that the specified boundary-value problem has a zero-deviation solution. The following result isolates recovery of incompressibility from these stronger requirements.

\begin{theorem}[Recovery of incompressibility from material sampling]\label{thm:recovervolume}
Let $\mathcal D_k$ be material sets (sampled or perturbed), $(F_k,P_k)\in\mathcal E_0$ and $(F'_k,P'_k)\in\mathcal D_k$ be admissible and selected material states, or take compatible finite element gradients with convergent boundary traces. Set
\begin{equation}
        e_k^F=\int_\Omega\psi(F_k-F'_k)\,\mathrm dx\le e_k,\quad
        e_k=\int_\Omega d((F_k,P_k),(F'_k,P'_k))\,\mathrm dx,\quad
        \delta_k=\|\det F'_k-1\|_{L^{4/3}}.
\end{equation}
If $\|F_k\|_{L^4}+\|F'_k\|_{L^4}\le M$ for all $k$, then
\begin{equation}\label{eq:volumeFromData}
    \|\det F_k-1\|_{L^{4/3}}
    \le \delta_k+C M^2\left(\frac{4e_k^F}{\kappa\gamma}\right)^{1/4}.
\end{equation}
In particular, if $e_k^F\to0$ and $\delta_k\to0$, then $\det F_k\to1$ strongly in $L^{4/3}$, and every weak $W^{1,4}$ deformation limit is isochoric. No stress bound, pressure recovery, or explicit determinant constraint is required for this conclusion. It is enough that the material gradients be bounded, since bounded kinematic discrepancy then bounds the computed gradients.
\end{theorem}
\begin{proof}
For $A,B\in\R^{3\times3}$ and $X_t=B+t(A-B)$, the derivative of the determinant gives
$\det A-\det B=\int_0^1\cof X_t:(A-B)\,\mathrm dt$. The cofactor is quadratic, with
$|\cof X|\le|X|^2$, and $|X_t|^2\le(1-t)|B|^2+t|A|^2$ by convexity of $|\cdot|^2$. Hence
\begin{equation}
    |\det A-\det B|\le\tfrac12\big(|A|^2+|B|^2\big)|A-B|.
\end{equation}
We take $A=F_k$ and $B=F'_k$ and apply H\"older's inequality with
$\frac34=\frac12+\frac14$. Since $\||F|^2\|_{L^2}=\|F\|_{L^4}^2$, this gives
\begin{equation}
    \|\det F_k-\det F'_k\|_{L^{4/3}}
    \le\tfrac12\big(\|F_k\|_{L^4}^2+\|F'_k\|_{L^4}^2\big)\|F_k-F'_k\|_{L^4}
    \le\tfrac12M^2\|F_k-F'_k\|_{L^4}.
\end{equation}
The quartic term of $\psi$ gives $\psi(G)\ge\frac{\kappa\gamma}4|G|^4$, so
\begin{equation}
    \|F_k-F'_k\|_{L^4}^4\le\frac4{\kappa\gamma}\int_\Omega\psi(F_k-F'_k)\,\mathrm dx
    =\frac{4e_k^F}{\kappa\gamma}.
\end{equation}
Finally,
$\|\det F_k-1\|_{L^{4/3}}\le\|\det F_k-\det F'_k\|_{L^{4/3}}+\delta_k$, and the last
three estimates give \eqref{eq:volumeFromData} with $C=\frac12$.

If $e_k^F\to0$ and $\delta_k\to0$, the right-hand side of \eqref{eq:volumeFromData}
tends to zero, so $\det F_k\to1$ strongly in $L^{4/3}$. Let $F_k=\nabla\varphi_k$.
The traces of $\varphi_k$ are fixed, or converge in the finite element case, so
Poincar\'e's inequality and the bound on $\|F_k\|_{L^4}$ show that $\varphi_k$ is
bounded in $W^{1,4}$. Let $\varphi$ be the weak limit of a subsequence. By weak
continuity of minors, applied to the gradients alone (as in the proof of Lemma~\ref{lem:detclosed} or, for finite
element gradients, of Proposition~\ref{prop:discreteconsistency}(1)),
$\det\nabla\varphi_k\rightharpoonup\det\nabla\varphi$ in $L^{4/3}$. The strong and the
weak limits coincide, so $\det\nabla\varphi=1$ a.e.

For the last assertion, $\|F_k\|_{L^4}\le\|F'_k\|_{L^4}+\|F_k-F'_k\|_{L^4}
\le\|F'_k\|_{L^4}+(4e_k^F/(\kappa\gamma))^{1/4}$. Thus bounded material gradients and
a bounded kinematic discrepancy give the constant $M$.
\end{proof}

A useful sufficient condition for $e_k\to0$ is the existence of a zero-deviation comparison state $z_*=(F_*,P_*)\in\mathcal E_0$ for the ideal data, together with material selections $z'_k\in\mathcal D_k$ converging strongly to $z_*$ in $Z$. By continuity of the deviation, the sampled infima are bounded above by $d$ integrated at $(z_*,z'_k)$, which tends to zero. For almost minimizers with optimization and selection errors tending to zero, $e_k\to0$. This argument also works for a joint mesh--data approximation if admissible discrete comparison states converge strongly to $z_*$. Theorem~\ref{thm:recovervolume} then applies if the selected material gradients remain bounded and asymptotically isochoric. These last properties are automatic for uniformly bounded isochoric gradient samples, but not for arbitrary noisy or outlier-contaminated data. Alternatively, suppose there are isochoric fields $G_k$ uniformly bounded in $L^4$ with $\|F'_k-G_k\|_{L^4}\to0$; the same determinant estimate yields $\delta_k\to0$. These are explicit data-quality assumptions, not consequences of mesh refinement. Full phase-space convergence additionally needs control of the stress and material closedness or an appropriate variational convergence hypothesis.

The theorem provides a quantitative separation of data inconsistency from reconstruction error. For example, if $\delta_k=O(\eta_k)$ and the kinematic mismatch is $O(\eta_k)$ in $L^4$, the determinant residual is $O(\eta_k)$ for bounded gradients. In contrast, convergence of data sets alone to an ideal isochoric material set does not force isochoricity at positive distance: the computed and selected states can differ. Even exact data with an incompatible prescribed loading need not admit a zero-deviation solution. This is a reason to exploit the constitutive prior explicitly when it is available.

\begin{remark}[Isochoric data do not imply isochoric positive-distance solutions]
On the unit cube take the fixed singleton $(I,0)$ and zero loads. Prescribe $\varphi=(\Lambda x_1,x_2,x_3)$ on the two faces $x_1=0,1$, with $\Lambda>1$, and use homogeneous tractions on the other faces. The baseline minimizer is the affine deformation $\varphi^0=(\Lambda x_1,x_2,x_3)$ with $P=0$. Indeed, the kinematic integrand is strictly convex in the gradient, and the constant first variation $D\psi((\Lambda-1)e_1\otimes e_1)$ does zero work on all variations vanishing at the two end faces; the stress discrepancy attains zero. Thus $\det\nabla\varphi^0=\Lambda\ne1$, although the data gradient is exactly isochoric. Moreover the constrained class is nonempty. Set $\xi(t)=t+(\Lambda-1)(3t^2-2t^3)$ and define
\begin{equation}
    \varphi^I(x)=\big(\xi(x_1),x_2/\xi'(x_1),x_3\big).
\end{equation}
Since $\xi(0)=0$, $\xi(1)=\Lambda$, $\xi'(0)=\xi'(1)=1$ and $\xi'>0$, this deformation has the same end traces and determinant one everywhere. The stress $P=0$ is admissible for both deformations, also with moment balance. The example has a positive limiting discrepancy for the baseline because its prescribed end traces are incompatible with the singleton gradient. It shows that recovery from an isochoric data set is not automatic at positive distance, even when the exact volume constraint is feasible.
\end{remark}

\subsection{Existence and stability for the direct problem}\label{sec:directExistence}

The preceding results concern the recovery of incompressibility at vanishing kinematic discrepancy. At positive distance, the more basic question is whether the direct reconstruction attains its infimum. We use the standard direct method of the calculus of variations \cite{Dacorogna2008}, distinguishing the hypotheses required of general data sets from those verified for single-state data.

The unconstrained-in-volume problem $J^0$ attains its minimum whenever it has a finite comparison value, $\Psi_0$ is coercive on $\mathcal E_0$, and $\Psi_0$ is sequentially weakly lower semicontinuous there. Indeed, bounded minimizing sequences have weak cluster points in the weakly closed admissible class, and lower semicontinuity gives attainment. The same proof applies to $\mathcal E_A$ when it contains a finite-energy state. The coercivity assumption follows from Proposition~\ref{prop:compact} for material sets satisfying \eqref{eq:datacoercivity}. Weak lower semicontinuity does not follow solely from material closedness or objectivity. For fixed total-stress singleton data, coercivity and lower semicontinuity follow directly from the growth and convexity of the deviation. Nonemptiness of $\mathcal E_0$ follows from the trace lifting and nonemptiness of $\mathcal S$ proved above.

\subsection{Approximation of material data}\label{sec:dataapprox}

To assess recovery from material measurements, we must also allow the data set itself to vary. We formulate the required stability in the language of variational convergence, following the data-convergence framework of \cite{ContiMuellerOrtiz2018,ContiMuellerOrtiz2020} and the general theory of $\Gamma$-convergence \cite{DalMaso1993}.

Let $\mathcal D_k$ be sampled or perturbed material sets and $\Psi_k$ their CMO deviation energies. For stability of minimizers it is sufficient to assume uniform coercivity on $\mathcal E_0$, a weak liminf inequality for $\Psi_k$ on $\mathcal E_0$, and strongly convergent recovery sequences in $\mathcal E_0$ for every finite-value admissible state, with $\limsup\Psi_k\le\Psi_0$. Under these hypotheses $I_{\mathcal E_0}+\Psi_k$ sequentially weakly $\Gamma$-converges to $J^0$: weak closure supplies admissibility in the liminf, and the assumed recovery gives the limsup. With a finite limiting infimum, equicoercivity gives convergence of infima and subsequential convergence of approximate minimizers to minimizers of $J^0$. The same reasoning holds for $\mathcal E_A$, $\mathcal E_I$ and $\mathcal E_{IA}$ when recovery is required in the respective class. In the baseline, if the limiting minimum is zero and the limiting material set is isochoric, every limiting minimizer of zero energy is incompressible. At positive distance the conclusion does not follow.

For singleton data fields $\tilde F_k\to\tilde F$ in $L^4$, $\tilde P_k\to\tilde P$ in $L^{4/3}$, all these conditions hold. The growth inequalities give uniform coercivity since the data norms remain bounded. The derivative bounds $|D\psi(G)|\le C(1+|G|^3)$ and $|D\psi^*(X)|\le C(1+|X|^{1/3})$, together with H\"older's inequality and the fundamental theorem of calculus on line segments, give $\Psi_k-\Psi_0\to0$ uniformly on bounded subsets of $Z$. Weak lower semicontinuity of the limiting convex integral gives the liminf, and the constant admissible sequence gives recovery. This verifies the data approximation hypotheses without imposing incompressibility on each observation. General point clouds and pressure augmentations require different compactness and recovery hypotheses.

\subsection{Single-state reconstruction: total-stress data}\label{sec:full}

A useful reference case is a prescribed material assignment, as opposed to a joint minimization over admissible fields and general local data sets. It makes explicit which analytical and computational difficulties are intrinsic to the ordinary CMO reconstruction and which arise from the constitutive priors considered in Part~II.

For $\mathcal D=\{(\tilde F,\tilde P)\}$, the problem over $W_g\times\mathcal S$ is to minimize
\begin{equation}\label{eq:ordinary}
    J_K(\varphi)+J_P(P),\quad J_K(\varphi)=\int_\Omega\psi(\nabla\varphi-\tilde F)\,\mathrm dx,\quad J_P(P)=\int_\Omega\psi^*(P-\tilde P)\,\mathrm dx.
\end{equation}
There is no pressure projection. When used, the volume constraint acts on the deformation alone; equilibrium is imposed on the entire stress. Thus the problem of Part~I separates into (K$_0$), minimizing $J_K$ on $W_g$, and (S$_0$), minimizing $J_P$ on $\mathcal S$. In Part~II the same kinematic objective is minimized on $\mathcal K$ (problem (K)).

The resulting product structure is the basis for the following separation result. In the absence of moment balance, the determinant restriction changes only the kinematic minimization.

\begin{proposition}[Separation for prescribed total-stress data]\label{prop:ordinary}
Problem \eqref{eq:ordinary} over $W_g\times\mathcal S$ has a unique minimizer. Over $\mathcal K\times\mathcal S$ it attains its minimum if $\mathcal K\ne\emptyset$, and the static minimizer is unchanged and unique. If moment balance is additionally imposed, existence holds provided the corresponding class is nonempty, but separation and uniqueness are not asserted.
\end{proposition}
\begin{proof}
The direct method \cite{Dacorogna2008} gives existence by the growth of the objective and weak closure of the respective admissible classes (Lemma~\ref{lem:detclosed}). The Cartesian product structure gives separation. Strict convexity of $J_P$ on $\mathcal S$ and of $J_K$ on $W_g$ (using injectivity of the gradient on differences) gives uniqueness for the baseline. Nonconvexity of $\mathcal K$ prevents the analogous uniqueness assertion for its minimization.
\end{proof}

The static minimization can in turn be expressed entirely in terms of the multiplier of force equilibrium. The following characterization uses the standard Fenchel--Young equality and convex duality \cite{Rockafellar1970}.

\begin{proposition}[Static dual problem]\label{prop:fullstatic}
The functional
\begin{equation}
    \Phi(\lambda)=\int_\Omega\big(\psi(\nabla\lambda)+\tilde P:\nabla\lambda\big)\,\mathrm dx-\mathscr R(\lambda)
\end{equation}
has a unique minimizer over $W_0$. The unique solution of (S$_0$) is $P=\tilde P+D\psi(\nabla\lambda)$ and its value is $-\Phi(\lambda)$.
\end{proposition}
\begin{proof}
Strict convexity and coercivity on $W_0$ follow from the quartic growth and Poincar\'e's inequality. The Euler equation is precisely (B) for the reconstructed stress. For any $P'\in\mathcal S$, the Fenchel--Young inequality \cite{Rockafellar1970} gives
\begin{equation}
    J_P(P')\ge\int_\Omega \big((P'-\tilde P):\nabla\lambda-\psi(\nabla\lambda)\big)\,\mathrm dx=-\Phi(\lambda).
\end{equation}
Equality holds for the reconstructed stress by convex conjugacy; strict convexity gives uniqueness.
\end{proof}

The baseline kinematic minimizer $\varphi^0$ is characterized by the unconstrained Euler equation
\begin{equation}\label{eq:ordinarykinematic}
    \int_\Omega D\psi(\nabla\varphi^0-\tilde F):\nabla v\,\mathrm dx=0
    , \quad\forall v\in W_0.
\end{equation}
If $\tilde F=\nabla\varphi_*$ for $\varphi_*\in W_g$, then $\varphi^0=\varphi_*$. In particular, exact compatible isochoric gradient data give isochoric recovery even at positive static distance, because of separation. For a general singleton and a compatible comparison gradient $F_*=\nabla\varphi_*$, $\varphi_*\in W_g$, minimality gives $\int_{\Omega}\psi(\nabla\varphi^0-\tilde F)\,\mathrm dx\le\int_{\Omega}\psi(F_*-\tilde F)\,\mathrm dx$. Thus strong convergence of the gradient data to a compatible isochoric target yields strong convergence of the reconstructed gradients to that target without imposing (I).

\subsection{Sampling the pressure dimension}
Part~I makes no use of pressure invariance in the data assignment. For an ideal incompressible elastic response at a fixed deformation, stresses on a pressure line may be observed under different confinement or loading conditions. The local observations can be used without separating these contributions. As in KO, insufficient coverage of a relevant region of phase space can give a positive discrepancy even for physically admissible states. For example, the single observation $(I,0)$ need not be an adequate representative of a hydrostatically loaded incompressible body. On the unit cube with identity Dirichlet data on five faces, zero body force, and traction $-q_0e_1$ on the face with normal $e_1$, both $(I,-q_0 I)$ and $(I,-q_0e_1\otimes e_1)$ are admissible, including moment balance. For $q_0\ne0$, the ordinary discrepancy to $(I,0)$ strictly favors the second of these two states, since its stress norm is smaller. If the material set contains the entire pressure line through $(I,0)$, the hydrostatic state instead has zero discrepancy. In Part~II this line is supplied by known constitutive information. Direct and augmented sampling are not in general equivalent at a finite sampling resolution.

\section{Finite element approximation for direct data}\label{sec:discrete}

We next discretize the baseline formulation, retaining the separation between material-data approximation and spatial approximation. The absence of an explicit determinant constraint means that no nonlinear constraint-recovery condition or determinant penalty is needed. For prescribed material assignments we also obtain strong convergence by the standard conforming variational approximation argument \cite{Ciarlet1978}.

\subsection{Spatial discretization and consistency}\label{sec:spatial}
Assume that $\Omega$ is polyhedral and that $\Gamma_D$ and $\Gamma_N$ are unions of faces. Let $\mathcal T_{\mathrm h}$ be a shape-regular family of conforming affine tetrahedral meshes fitting the boundary decomposition, with maximum diameter tending to zero. We use $V_{\mathrm h}=(\mathrm{CG}_2)^3$ (continuous piecewise quadratic Lagrange elements), $V_{\mathrm h,g}$ and $V_{\mathrm h,0}$ with respective traces $g_{\mathrm h}$ and zero on $\Gamma_D$. The scalar space $Q_{\mathrm h}=\mathrm{CG}_1$ will be needed only for the constrained and augmented formulations of Part~II. Assume the boundary interpolant is defined from the continuous representative of $g$ and $g_{\mathrm h}\to g$ in the trace norm. Define the discrete affine set
\begin{equation}
    \mathcal E_{0,\mathrm h}=\{(\nabla\varphi_{\mathrm h},P):\varphi_{\mathrm h}\in V_{\mathrm h,g},\ P\in\kappa L^{4/3},\ \int_\Omega P:\nabla v_{\mathrm h}\,\mathrm dx=\mathscr R(v_{\mathrm h})\ \forall v_{\mathrm h}\in V_{\mathrm h,0}\}.
\end{equation}
Here stress is reconstructed rather than restricted to an independent finite element space. A finite-dimensional independent stress approximation can be used instead if it satisfies the recovery and stability conditions below. We use exact integration in the theory; numerical quadrature requires additional consistency. For the baseline let $\mathrm h_j\to0$, $k_j\to\infty$, and define
\begin{equation}\label{eq:directDiscrete}
    J^0_j(z)=I_{\mathcal E_{0,\mathrm h_j}}(z)+\Psi_{k_j}(z).
\end{equation}
There is no constraint multiplier and no penalty parameter. Under uniform coercivity on the discrete affine sets, the weak liminf condition of Section~\ref{sec:dataapprox}, and strongly converging discrete recovery sequences with the matching deviation limsup for each finite-energy state in $\mathcal E_0$, these functionals sequentially weakly $\Gamma$-converge to $J^0$. Indeed, discrete weak closedness is established in Proposition~\ref{prop:discreteconsistency}(1), and the stated energy liminf and recovery prove the two inequalities directly. Equicoercivity and a finite limiting infimum then give convergence of infima and convergence of weak cluster points of almost minimizers to minimizers. For strongly converging singleton fields, these hypotheses follow from the growth estimates, the uniform-on-bounded-sets estimate of Section~\ref{sec:dataapprox}, and strong interpolation recovery in Proposition~\ref{prop:discreteconsistency}(3). The more general sampled-data hypotheses remain conditional. This is the mesh--data diagonal of the original CMO problem. Theorem~\ref{thm:recovervolume} applies directly to its near-minimizers whenever the stated zero-deviation and gradient-data conditions hold. In particular it does not need a rate balancing a penalty against the mesh.

\subsection{Ordinary static block and convergence}\label{sec:fullFE}
For directly sampled total-stress singleton data, the static problem requires no pressure variable. One computes $\lambda_{\mathrm h}$ by minimizing $\Phi$ over $V_{\mathrm h,0}$:
\begin{equation}
    \int_\Omega (\tilde P+D\psi(\nabla\lambda_{\mathrm h})):\nabla v_{\mathrm h}\,\mathrm dx=\mathscr R(v_{\mathrm h}), \quad\forall v_{\mathrm h}\in V_{\mathrm h,0},\quad P_{\mathrm h}=\tilde P+D\psi(\nabla\lambda_{\mathrm h}).
\end{equation}
This is a strictly convex, coercive problem with a unique solution, and no pressure inf--sup condition is needed. It is the exact dual of minimizing $J_P$ over stresses equilibrated against $V_{\mathrm h,0}$. For exact integration and conforming spaces approximating every $v\in W_0$ strongly in $W^{1,4}$, $\lambda_{\mathrm h}\to\lambda$ strongly in $W^{1,4}$ and $P_{\mathrm h}\to P$ strongly in $L^{4/3}$. Indeed the variational minimum values converge by density and continuity, and coercivity and uniqueness identify every weak limit. The uniform convexity estimate for $\psi$ (its quartic term controls the fourth power of the gradient difference), together with stationarity of $\lambda$ on $W_0$, then bounds $\|\nabla(\lambda_{\mathrm h}-\lambda)\|_{L^4}^4$ by a constant times $\Phi(\lambda_{\mathrm h})-\Phi(\lambda)$. Continuity of $D\psi:L^4\to L^{4/3}$ gives the stress convergence.

The conforming discretization of (K$_0$) likewise minimizes $J_K$ over $V_{\mathrm h,g}$ without a multiplier. For fixed or strongly converging singleton data and exact integration, strong interpolation recovery of the continuous minimizer, weak lower semicontinuity, strict convexity and the quartic midpoint inequality yield strong convergence of the gradients. The boundary traces are treated by consistent liftings as above; the weak limit is the unique minimizer, and convergence of the integral values gives the strong convergence by uniform convexity. This proof requires neither exact incompressibility of the interpolants nor an inf--sup condition. For the direct and augmented formulations alike, quadrature consistency is an additional requirement.

\FloatBarrier

\part{Incompressibility exploited a priori: admissibility and material augmentation}\label{part:aug}

In this second part, we investigate the mathematical and computational benefits of exploiting a priori knowledge of incompressible material behavior. Such knowledge enters the data-driven formulation in two distinct and complementary ways. First, we restrict the admissible class to deformations that satisfy the incompressibility constraint exactly, independently of the accuracy and coverage of the material data. Second, we exploit the pressure indeterminacy characteristic of incompressible materials to augment the material data set, thereby generating from each measured state an entire line of material states in stress space. This latter construction is analogous to the exploitation of a priori known material symmetries in KO \cite{KirchdoerferOrtiz2016}. In both cases, the original CMO discrepancy functional remains unchanged.

These two uses of a priori information give rise to distinct mathematical challenges. The restriction of the admissible class introduces a nonlinear pointwise constraint, whose enforcement and approximation we investigate by means of Lagrange multipliers and penalty methods. Pressure augmentation, in turn, differs fundamentally from augmentation by rotational symmetries in that the underlying transformation group is noncompact. Consequently, the augmented material data set no longer satisfies the standard CMO coercivity condition. We investigate conditions under which coercivity can instead be recovered by exploiting equilibrium.

The resulting formulation provides a basis for assessing what is gained by incorporating known material behavior into data-driven calculations. In particular, explicit enforcement of incompressibility protects the reconstructed deformation against volumetric inconsistencies in the material data, whereas pressure augmentation reduces by one the intrinsic dimension of the material sampling problem. These benefits are to be weighed against the additional analytical and computational complexity introduced by the nonlinear constraint and the unbounded material data set. The analysis and numerical examples that follow aim to elucidate this trade-off and establish the relationship between the present formulation and the purely data-driven approach developed in Part~I.

\section{Explicit constraint enforcement}\label{sec:constraint}
In this part the prior information is used in two ways: we restrict the computed state to $\mathcal E_I$ and, in Section~\ref{sec:contdec}, augment the material data. The first operation is independent of the second. For the same deviation $\Psi_0$, the constrained problem is
\begin{equation}\label{eq:constrained}
    \inf_{z\in\mathcal E_I}\Psi_0(z)=\inf_{z\in Z}J(z).
\end{equation}
Its infimum cannot be less than the unconstrained-in-volume infimum for the same data. If $\inf J^0=0$ is attained at an isochoric state, both have zero minimum. At positive distance the constraint may increase the deviation, but it guarantees isochoricity of the computed state irrespective of measurement defects. This is the benefit of using the kinematic prior. The cost is the nonconvexity of the admissible set; the continuous and discrete constraint analysis below parallels the thermodynamic and angular-momentum companion papers \cite{CodinaGebhardtOrtiz2026a,CodinaGebhardtOrtiz2026b}. No determinant restriction is imposed on measured gradients.

\subsection{Existence for inconsistent data}
For the constrained problem, at positive distance the direct method requires more than the zero-distance theorem. We adopt the following assumptions in exact parallel with the angular-momentum companion paper \cite{CodinaGebhardtOrtiz2026b}.
\begin{description}
 \item[(D1)] There exists $z\in\mathcal E_I$ with $\Psi_0(z)<\infty$.
 \item[(D2)] $\Psi_0(z)\ge c_1(\|F\|_{L^4}^4+\|P\|_{L^{4/3}}^{4/3})-c_2$ on $\mathcal E_0$, for constants $c_1>0$, $c_2\ge0$.
 \item[(D3)] $\Psi_0$ is sequentially weakly lower semicontinuous on $\mathcal E_0$.
\end{description}
Proposition~\ref{prop:compact} gives (D2) when \eqref{eq:datacoercivity} holds. Condition (D3) is independent of ordinary closedness and objectivity. To see this within the isochoric constraint, take the unit cube, $F_\pm=I\pm \theta\,e_2\otimes e_1$ with $\theta>0$, and the compact objective data set $\mathcal D_{\rm loc}=\{(QF_\pm,0):Q\in SO(3)\}$. Let $w$ be a one-periodic Lipschitz function with $w(0)=0$ and derivative alternating between $\theta$ and $-\theta$ on the two half-periods. With zero loads and identity Dirichlet data on the two faces normal to $e_1$, the fields $\varphi_j=x+j^{-1}w(jx_1)e_2$, $P_j=0$ have gradients $F_\pm$ a.e., satisfy $\det\nabla\varphi_j=1$ and have zero deviation. They converge weakly to $(I,0)$, whose deviation is strictly positive since neither $F_\pm$ is a rotation. The data set is bounded and moment-balanced but not div--curl closed. Thus (D3) is not a consequence of ordinary closedness, even for incompressible objective data.

With the lower-semicontinuity hypothesis made explicit, the usual direct-method argument \cite{Dacorogna2008} gives existence also when the two sets do not intersect.

\begin{theorem}[Positive-distance attainment]\label{thm:attainment}
Under (D1)--(D3), $J$ attains its infimum. If (D1) instead holds on $\mathcal E_{IA}$, the corresponding moment-balanced problem also attains its infimum.
\end{theorem}
\begin{proof}
A minimizing sequence with finite bounded values is bounded in $Z$ by (D2). Extract a weakly convergent subsequence by reflexivity, and use Lemma~\ref{lem:detclosed} for admissibility and (D3) for lower semicontinuity. Condition (D1) ensures a finite comparison value.
\end{proof}
For fixed total-stress singleton data $(\tilde F,\tilde P)\in Z$, the deviation is the sum of two convex integrals with the required growth. It is finite on all of $Z$, so (D1)--(D3) hold whenever the corresponding constrained set is nonempty. Thus no relaxation or pressure regularization is needed to establish attainment at positive distance for this case.

\subsection{Lagrange-multiplier formulation}

Having established existence under the preceding hypotheses, we turn to the representation of the constraint in a form suitable for computation. The multiplier representation is exact at the level of the functional; the existence of a multiplier at a minimizer is a separate question.

Since $\mathpzc{a}(F)\in L^{4/3}$, its natural dual space is $L^4$ (with stress scaling $\kappa$). With the sign convention used below, define
\begin{equation}
    \mathscr L(z,\pi)=I_{\mathcal E_0}(z)+\Psi_0(z)-\int_\Omega\pi\,\mathpzc{a}(F)\,\mathrm dx,
    \quad \pi\in\kappa L^4.
\end{equation}
Then $I_{\{\mathpzc{a}(F)=0\}}(z)=\sup_{\pi\in\kappa L^4}(-\int_{\Omega}\pi \mathpzc{a}(F)\,\mathrm dx)$: the supremum is zero when $\mathpzc{a}(F)=0$ and infinite otherwise (bounded test functions already separate nonzero residuals). Consequently $\inf J=\inf_z\sup_\pi\mathscr L(z,\pi)$. This exact representation is not a min--max identity and asserts neither a saddle point nor a stationary multiplier. The same representation may be used with the weakly closed moment-balanced subset of $\mathcal E_0$ as the base set.

The determinant map is Fr\'echet differentiable from $W_g$ to $L^{4/3}$, with derivative $v\mapsto\cof\nabla\varphi:\nabla v$.
Existence of a multiplier in $L^4$ requires a separate constraint qualification; in particular, even at smooth states with bounded cofactor, the derivative has image in $L^4$ and hence cannot be onto $L^{4/3}$ on a nontrivial domain.
When a multiplier exists, it enforces the volume constraint of the optimization, and is not in general the physical reaction pressure carried by the total stress $P$. For exact data the deviation has a zero derivative at its zero, and zero optimization multipliers are possible even when the physical pressure is nonzero.

\subsection{Penalty enforcement of incompressibility}\label{sec:penalty}
Following the penalty analysis of \cite{CodinaGebhardtOrtiz2026b} and the standard framework of $\Gamma$-convergence \cite{DalMaso1993}, for $\rho\ge0$ define
\begin{equation}\label{eq:continuouspenalty}
    J_\rho(z)=I_{\mathcal E_0}(z)+\Psi_0(z)+\rho\mathcal P(F),\quad
    \mathcal P(F)=\int_\Omega|\det F-1|\,\mathrm dx.
\end{equation}
The $L^1$ penalty is finite at the natural regularity and equals the supremum of $-\int_{\Omega}\pi \mathpzc{a}(F)\,\mathrm dx$ over $\pi\in L^\infty$ with $\|\pi\|_{L^\infty}\le\rho$. It imposes no volume restriction on the material data.

The weak lower semicontinuity of the residual in Lemma~\ref{lem:detclosed} makes it possible to pass from the penalized problems to the hard constraint. The following result gives the associated existence and convergence statements without assuming the existence of a multiplier.

\begin{theorem}[Penalized existence and penalty limit]\label{thm:penalty}
Assume (D1)--(D3) and let $m=\min J$. For every $\rho\ge0$, $J_\rho$ has a minimizer. If $\rho_j\to\infty$, the functionals $J_{\rho_j}$ sequentially $\Gamma$-converge to $J$ for the weak topology of $Z$ and are equicoercive. If $\epsilon_j\downarrow0$ and $z_j$ are $\epsilon_j$-minimizers, then
\begin{equation}
    \mathcal P(F_j)\le\frac{m+\epsilon_j}{\rho_j}\to0,
    \quad\inf J_{\rho_j}\to m,
\end{equation}
and every weak cluster point is a minimizer of $J$. These results also hold with moment balance imposed on the base set, provided (D1) holds there with incompressibility.
\end{theorem}
\begin{proof}
Comparison with a constrained minimizer gives $\inf J_\rho\le m$. Nonnegativity of the penalty and (D2) give bounded sublevels, and Lemma~\ref{lem:detclosed} and (D3) give weak lower semicontinuity on the base set. The direct method yields attainment. For the $\Gamma$-liminf inequality, restrict a weakly convergent sequence to a subsequence realizing its finite liminf. The residual has $L^1$ norm at most the bounded values divided by $\rho_j$, so its limit vanishes by Lemma~\ref{lem:detclosed}. The weak limit is constrained and (D3) yields the liminf inequality. For the limsup inequality a constant sequence at each finite-value constrained state suffices; elsewhere the inequality is vacuous. Uniform boundedness of sublevels is (D2). Applying the comparison with $m$ to the approximate minimizers gives the residual estimate and compactness, and the liminf inequality identifies every cluster point and gives convergence of minimum values. If moment balance is imposed, the base set is weakly closed by div--curl as above.
\end{proof}

The preceding limit concerns diverging penalty weights. Under a stronger global saddle-point hypothesis, the $L^1$ penalty is already exact at a finite weight. We use the usual multiplier bound for exact penalties (cf. the finite-dimensional treatment in \cite{NocedalWright2006} and the companion analysis in \cite{CodinaGebhardtOrtiz2026a,CodinaGebhardtOrtiz2026b}).

\begin{proposition}[Exact penalization under a saddle-point hypothesis]\label{prop:exact}
Suppose $\mathscr L$ has a global saddle point $(z_*,\pi_*)$ of finite value with $\pi_*\in L^\infty$. Then $z_*$ minimizes $J$ and also $J_\rho$ for $\rho\ge\|\pi_*\|_{L^\infty}$. For $\rho>\|\pi_*\|_{L^\infty}$, the sets of global minimizers coincide.
\end{proposition}
\begin{proof}
The multiplier supremum forces $\mathpzc{a}(F_*)=0$. The other saddle inequality gives, for every $z\in\mathcal E_0$,
\begin{equation}
    \Psi_0(z)-\int_\Omega\pi_* \mathpzc{a}(F)\,\mathrm dx\ge\Psi_0(z_*)=m.
\end{equation}
Hence
\begin{equation}
    J_\rho(z)\ge m+(\rho-\|\pi_*\|_{L^\infty})\mathcal P(F).
\end{equation}
The claims follow because the penalty is zero on constrained states. At equality only inclusion of the constrained minimizers is assured.
\end{proof}
Unlike the asymptotic penalty limit, finite-weight global exactness is guaranteed by the existence of a bounded global saddle-point multiplier; a stationary multiplier alone does not provide such a guarantee. Also, $L^4$ regularity alone is not sufficient for the finite threshold of this $L^1$ penalty. If a multiplier is known only in $L^4$, the alternative norm penalty $\rho\|\mathpzc{a}(F)\|_{L^{4/3}}$ has the analogous saddle-point threshold in the $L^4$ norm by H\"older duality. Both penalties retain the original deviation, and no multiplier is needed for the asymptotic limit. For pressure-augmented data, (D2) must be established separately; the penalty theory does apply independently to the common kinematic block, whose fixed-data objective is coercive in the deformation.

\section{Pressure-augmented material data}\label{sec:contdec}

We now consider the second, independent use of the incompressibility prior: the incorporation of pressure invariance into the material set. We first relate the construction to material-symmetry augmentation, then study the compactness and pressure-recovery problems for fixed representatives, and finally quantify the relation to direct sampling.

\subsection{Material augmentation and reduction of sampling requirements}
The use of a priori material information to reduce sampling requirements is already part of the original data-driven paradigm. In KO \cite{KirchdoerferOrtiz2016}, a measured strain--stress pair for an isotropic material in geometrically linear elasticity generates the orbit
\begin{equation}\label{eq:KOorbit}
    \big\{(R^T\tilde\epsilon R,R^T\tilde\sigma R):R\in SO(3)\big\}.
\end{equation}
Their formulation minimizes the original local discrepancy over the observations and their rotation orbits. Material information enters by enlarging the data set, not by changing the discrepancy or relaxing the admissible constraints. In finite elasticity, a corresponding objective data augmentation is obtained by simultaneous left rotations of the nominal pair $(F',P')$.

For an incompressible constitutive response (see \cite{Ciarlet1988}), $D(\det)(F)=\cof F$ is the normal to the isochoric manifold, so the constitutive response is defined modulo that normal. The analogous augmentation is generated by the additive group of pressure translations
\begin{equation}\label{eq:pressureaction}
    \mathscr T_q(F',P')=(F',P'-q\cof F'),
    \quad q\in\R.
\end{equation}
Indeed, $\mathscr T_q\circ\mathscr T_r=\mathscr T_{q+r}$ and $\mathscr T_0$ is the identity. For an ideal incompressible elastic response, the complete constitutive set is invariant under these translations; an exact observation is one representative of its orbit, independently of the pressure present in the measured stress. The augmented local data set is
\begin{equation}\label{eq:augmentedlocal}
    \mathcal D_{\rm loc}^{\rm aug}
    =\bigcup_{(F',P')\in\mathcal D_{\rm loc}^{\rm meas}}
    \big\{(F',P'-q\cof F'):q\in\R\big\}.
\end{equation}
The corresponding global material set consists of its measurable selections in $Z$. The CMO discrepancy \eqref{eq:CMOdistance} is unchanged. In Part~II the admissible class is $\mathcal E_I$; the same augmentation may also be considered on $\mathcal E_0$ to separate the effects of the two priors. The local assignment is now
\begin{equation}\label{eq:augmentedassignment}
    \inf_{(F',P')\in\mathcal D_{\rm loc}^{\rm meas}}\inf_{q\in\R}
    \big\{\psi(F-F')+\psi^*(P-P'+q\cof F')\big\}.
\end{equation}
This is the pressure-translation counterpart of KO's rotation minimization. Neither the measured deformation gradients nor the measured total stresses have to be preprocessed. If the measured gradients are not exactly isochoric, the extension along the measured cofactor is an augmentation based on the observed state, not an assertion that the observation is a physical incompressible state. In the following explicit reductions we assume that this cofactor is nonzero a.e. If it vanishes, its orbit is a singleton and the unprojected discrepancy applies there. The pressure coefficient is relative to the representative and need not be the absolute physical pressure.

For a smooth response specified by one stress class at each isochoric deformation, the local material manifold has dimension nine (eight deformation dimensions and one pressure dimension), whereas the independent sampling of representatives requires only eight dimensions, before other symmetries are exploited. Schematically, if $N_F$ deformation states and $N_q$ pressure levels are needed to cover the relevant range, direct sampling requires $N_FN_q$ measurements on a product grid, and augmentation requires only $N_F$. This is a sampling-count illustration, not a rate theorem for arbitrary point clouds.

The analogy has an important mathematical limit. Unlike $SO(3)$, the pressure-translation group is noncompact. Rotational orbits preserve the stress and deformation norms and the work $F':P'$, hence preserve CMO material coercivity. A pressure line with nonzero cofactor is unbounded and violates \eqref{eq:datacoercivity}. In particular, for $\det F'=1$,
\begin{equation}\label{eq:pressurework}
    F':(P'-q\cof F')=F':P'-3q,
\end{equation}
whereas $|P'-q\cof F'|^{4/3}$ grows superlinearly with $|q|$. This is the new compactness difficulty introduced by exploiting the known material structure, and is independent of the enforcement of the incompressibility constraint. Even when Part~I data are bounded on each sampling level, material coercivity constants need not be uniform if the sampled pressure range increases without bound.

\subsection{Fixed representatives: quotient problem and pressure recovery}

For a prescribed representative at each material point, pressure augmentation reduces the stress discrepancy to a function on a quotient space. The missing stress component must nevertheless be recovered to enforce full equilibrium. We examine these two steps separately before studying convergence of sampled pressure lines.

Given prescribed representatives $(\tilde F,\tilde P)\in Z$, assume $\tilde H=\cof\tilde F$ is nonzero a.e. (for example, $\det\tilde F>0$). The augmented global set is
\begin{equation}\label{eq:extended}
    \mathcal D^{\rm aug}=\{(\tilde F,\tilde P-q\tilde H):
    q\text{ measurable},\ q\tilde H\in\kappa L^{4/3}\}.
\end{equation}
Using \eqref{eq:extended} in \eqref{eq:constrained} gives the independent kinematic problem (K) and the static problem
\begin{equation}\label{eq:extendedstatic}
    \inf_{P\in\mathcal S,\ q\tilde H\in\kappa L^{4/3}}\int_\Omega\psi^*(P+q\tilde H-\tilde P)\,\mathrm dx.
\end{equation}
For each $P$, the minimizing scalar is $q=-(P-\tilde P):\tilde H/|\tilde H|^2$, with $|q\tilde H|\le|P-\tilde P|$. This follows from isotropy and monotonicity of $\psi^*$ in the norm. Eliminating $q$ gives $J_S(P)=\int_\Omega\psi^*(\Pi(P-\tilde P))\,\mathrm dx$, where $\Pi X=X-(X:\tilde H)\tilde H/|\tilde H|^2$. This is the ordinary CMO distance to the fixed augmented set, not a state-dependent deviation function.

For example, if $\tilde F=I$, $\tilde P=0$ and equilibrium requires a nonzero hydrostatic stress $-qI$, that stress has positive deviation from the singleton but zero deviation from its pressure augmentation. The two data interpretations are not interchangeable. Nor should one replace $\tilde H$ by $\cof\nabla\varphi$ in \eqref{eq:extended}: this would make the material set depend on the computed state and would define a different optimization problem.

\paragraph{Quotient problem.} Put $\mathcal V=\{v\in W_0:\tilde H:\nabla v=0\text{ a.e.}\}$ and $\mathcal S_{\mathcal V}=\{P\in\kappa L^{4/3}:\int_{\Omega} P:\nabla v\,\mathrm dx=\mathscr R(v)\ \forall v\in\mathcal V\}$. Since $\tilde H\in L^2$, $\mathcal V$ is closed. The bounded projection $\Pi$ on $L^{4/3}$ satisfies $\ker\Pi\subset\mathcal S^0_{\mathcal V}=\{P\in\kappa L^{4/3}:\int_{\Omega} P:\nabla v\,\mathrm dx=0\ \forall v\in\mathcal V\}$, the homogeneous balance subspace. Hence $\Pi\mathcal S_{\mathcal V}=\Pi P_0+(\mathcal S^0_{\mathcal V}\cap\operatorname{ran}\Pi)$ for any $P_0\in\mathcal S$; it is closed affine and nonempty. Coercivity and strict convexity on the projected space give attainment and a unique projected mismatch for the relaxed minimization (S) of $J_S$ over $\mathcal S_{\mathcal V}$. This relaxed problem alone does not guarantee a fully equilibrated stress. The following result establishes that conclusion under an additional hypothesis, using the closed-range principle underlying mixed variational formulations \cite{BrezziFortin1991} and convex conjugacy \cite{Rockafellar1970}.
\begin{proposition}[The stress problem]\label{prop:S} Let $\tilde P\in\kappa L^{4/3}$, $\tilde H\in L^\infty$ and $\mathscr R\in W_0^*$, and assume the inf--sup condition
\begin{equation}\label{eq:infsup}
    \sup_{0\ne v\in W_0}\frac{\int_\Omega q\,\tilde H:\nabla v\,\mathrm{d}x}{\|v\|_{W^{1,4}}}\ \ge\ \beta\|q\|_{L^{4/3}}, \quad\forall\,q\in \kappa L^{4/3},\quad \beta>0 .
\end{equation}
Then $\Phi(\lambda)=\int_\Omega\psi(\nabla\lambda)\,\mathrm{d}x+\int_\Omega\tilde P:\nabla\lambda\,\mathrm{d}x-\mathscr R(\lambda)$ has a unique minimizer $\lambda$ on $\mathcal V$, and:
\begin{enumerate}
\item[(a)] there is a unique $q\in\kappa L^{4/3}$ such that $P=\tilde P-q\tilde H+D\psi(\nabla\lambda)$ is in equilibrium,
\begin{equation}\label{eq:stokes}
    \int_\Omega\big(\tilde P-q\tilde H+D\psi(\nabla\lambda)\big):\nabla\delta\varphi\,\mathrm{d}x=\mathscr R(\delta\varphi), \quad\forall\,\delta\varphi\in W_0;
\end{equation}
\item[(b)] $(P,q)$ is the unique minimizer of $\int_\Omega\psi^*(P+q\tilde H-\tilde P)\,\mathrm{d}x$ over $\mathcal S\times\kappa L^{4/3}$, and $P$ minimizes {\rm(S)}.
\end{enumerate}
\end{proposition}
The inf--sup hypothesis also implies $\operatorname*{ess\,inf}|\tilde H|\ge\beta$: if $q$ is supported on a set on which $|\tilde H|<\beta' <\beta$, H\"older's inequality bounds the supremum in \eqref{eq:infsup} by $\beta'\|q\|_{L^{4/3}}$, a contradiction for a nonzero $q$. Thus the weighted scalar class in \eqref{eq:extendedstatic} coincides with $L^{4/3}$ under the hypothesis; the uniqueness assertion extends to that formulation.

In particular, the minimizers of {\rm(S)} form the set $P+\ker\Pi$, and $P$ is the one that lies in $\mathcal S$: the pressure term $-q\tilde H$ completes the relaxed solution to a stress that is in equilibrium for all variations. The pair also solves \eqref{eq:extendedstatic}, since pointwise minimization over the a priori larger weighted class of scalars yields the same lower bound. The auxiliary field $\lambda$ characterizes the solution. The condition $\tilde H:\nabla\lambda=0$ is the weak form of the duality condition for $q$: since $D\psi^*(P+q\tilde H-\tilde P)=\nabla\lambda$, it reads $\int_{\Omega} s\,\tilde H:D\psi^*(P+q\tilde H-\tilde P)\,\mathrm dx=0$ for all $s$, a pairing of the strain $\nabla\lambda\in L^4$ with the stress direction $s\tilde H\in \kappa L^{4/3}$.

\begin{proof}[Proof of Proposition~\ref{prop:S}]\leavevmode
\begin{itemize}
\item[(i)] \emph{The multiplier $\lambda$.}\newline
Since $\tilde H\in L^\infty$, the map $\delta\varphi\mapsto\tilde H:\nabla\delta\varphi$ is linear and continuous from $W_0$ to $L^4$, and $\mathcal V$ is its kernel; hence $\mathcal V$ is a closed subspace of $W_0$, and, being convex, it is also weakly closed (Mazur). The data stress $\tilde P\in\kappa L^{4/3}$ is fixed, so the second term of $\Phi$ is a continuous linear functional of $\lambda$, $|\int_{\Omega}\tilde P:\nabla\lambda\,\mathrm dx|\le\|\tilde P\|_{L^{4/3}}\|\nabla\lambda\|_{L^4}$; it can be interpreted as a loading term, and the last two terms of $\Phi$ are minus the work of the effective load $\mathscr R-\int_{\Omega}\tilde P:\nabla(\cdot)\,\mathrm dx$ on $\lambda$. The function $\psi$ is strictly convex and $\nabla$ is injective on $W_0$ because $|\Gamma_D|>0$, so $\Phi$ is strictly convex; it is continuous, and it is coercive on $W_0$ because $\psi(G)\ge\frac{\kappa\gamma}4|G|^4$, the linear terms are bounded by $C\|\lambda\|_{W^{1,4}}$, and Poincar\'e's inequality holds. Hence $\Phi$ has a unique minimizer $\lambda$ on $\mathcal V$, and the residual $r(\delta\varphi)=\int_{\Omega} D\psi(\nabla\lambda):\nabla\delta\varphi\,\mathrm dx+\int_{\Omega}\tilde P:\nabla\delta\varphi\,\mathrm dx-\mathscr R(\delta\varphi)$ vanishes on $\mathcal V$.

\item[(ii)] \emph{The pressure $q$; part (a).}\newline
Let $B:W_0\to L^4$, $Bv=\tilde H:\nabla v$, be the map of (i), so that $\ker B=\mathcal V$, with adjoint $B^*:\kappa L^{4/3}\to W_0^*$, $(B^*q)(\delta\varphi)=\int_\Omega q\,\tilde H:\nabla\delta\varphi\,\mathrm{d}x$. The residual $r$ of (i) is the virtual work of the stress $\tilde P+D\psi(\nabla\lambda)$ minus the work of the loads, and \eqref{eq:stokes} reads
\begin{equation}
    r(\delta\varphi)-\int_\Omega q\,\tilde H:\nabla\delta\varphi\,\mathrm{d}x=0, \quad\forall\,\delta\varphi\in W_0,\quad\text{that is,}\quad r-B^*q=0 .
\end{equation}
By (i), $r(\delta\varphi)=0$ for all $\delta\varphi\in\mathcal V=\ker B$, so $r$ lies in the annihilator $(\ker B)^\circ$, the set of functionals in $W_0^*$ that vanish on $\ker B$. Condition \eqref{eq:infsup} says $\|B^*q\|_{W_0^*}\ge\beta\|q\|_{L^{4/3}}$, so $B^*$ is injective with closed range, and by the closed range theorem $\operatorname{ran}B^*=(\ker B)^\circ$. Hence $B^*:\kappa L^{4/3}\to(\ker B)^\circ$ is a bijection with inverse bounded by $1/\beta$, and $q=(B^*)^{-1}r$ is the unique solution of $r-B^*q=0$, that is, of \eqref{eq:stokes}, with $\|q\|_{L^{4/3}}\le\beta^{-1}\|r\|_{W_0^*}$. Since $|D\psi(G)|\le\kappa(|G|+\gamma|G|^3)$, $P=\tilde P-q\tilde H+D\psi(\nabla\lambda)\in\kappa L^{4/3}$, and \eqref{eq:stokes} is the balance (B); hence $P\in\mathcal S$.

\item[(iii)] \emph{Minimality and uniqueness over $\mathcal S\times\kappa L^{4/3}$; part (b), first claim.}\newline
Let $(P',q')\in\mathcal S\times\kappa L^{4/3}$, and let $\lambda$ be the minimizer of $\Phi$ on $\mathcal V$ from (i); it is fixed here and plays the role of the optimal dual variable. The Fenchel--Young inequality $\psi^*(X)\ge X:G-\psi(G)$ with $X=P'+q'\tilde H-\tilde P$ and $G=\nabla\lambda$ gives
\begin{equation}
    \int_{\Omega}\psi^*(P'+q'\tilde H-\tilde P)\,\mathrm dx\ge\mathscr R(\lambda)+\int_{\Omega} q'\tilde H:\nabla\lambda\,\mathrm dx-\int_{\Omega}\tilde P:\nabla\lambda\,\mathrm dx-\int_{\Omega}\psi(\nabla\lambda)\,\mathrm dx=-\Phi(\lambda),
\end{equation}
using (B) for $P'$ tested with $\lambda$ and $\tilde H:\nabla\lambda=0$. The same bound holds with any $\lambda'\in\mathcal V$ in place of $\lambda$ (weak duality), $\int_{\Omega}\psi^*(P'+q'\tilde H-\tilde P)\,\mathrm dx\ge-\Phi(\lambda')$, and the optimal $\lambda$ gives the largest one. For $(P,q)$ equality holds, because $P+q\tilde H-\tilde P=D\psi(\nabla\lambda)$ by (ii) is the equality case of Fenchel--Young, so the primal and dual values coincide and $(P,q)$ is a minimizer. If $(P',q')$ is another minimizer, the nonnegative function $\psi^*(X)-X:\nabla\lambda+\psi(\nabla\lambda)$ has zero integral, so it vanishes a.e., and since $\psi$ is differentiable, $P'+q'\tilde H-\tilde P=D\psi(\nabla\lambda)=P+q\tilde H-\tilde P$. Then $P'-P=(q-q')\tilde H$ satisfies the homogeneous balance, so $B^*(q'-q)=0$, hence $q'=q$ by \eqref{eq:infsup}, and $P'=P$.

\item[(iv)] \emph{Minimality for {\rm(S)}; part (b), second claim.}\newline
The bound in (iii) uses the balance only for the variation $\lambda\in\mathcal V$ and the pointwise identity $\tilde H:\nabla\lambda=0$, so it holds for every $P'\in\mathcal S_{\mathcal V}$ and every scalar field $s$ with $s\tilde H\in \kappa L^{4/3}$ in place of $q'$. Taking for $s$ the pointwise minimizer, for which $|s\tilde H|\le|P'-\tilde P|$, gives $J_S(P')\ge-\Phi(\lambda)$. On the other hand, $D\psi(G)=\kappa(1+\gamma|G|^2)G$ is parallel to $G$, so $D\psi(\nabla\lambda):\tilde H=0$ and $\Pi(P-\tilde P)=D\psi(\nabla\lambda)$; thus $J_S(P)=\int_{\Omega}\psi^*(D\psi(\nabla\lambda))\,\mathrm dx=-\Phi(\lambda)$. Hence $J_S(P')\ge J_S(P)$, and $P$ minimizes {\rm(S)}.
\end{itemize}
\end{proof}

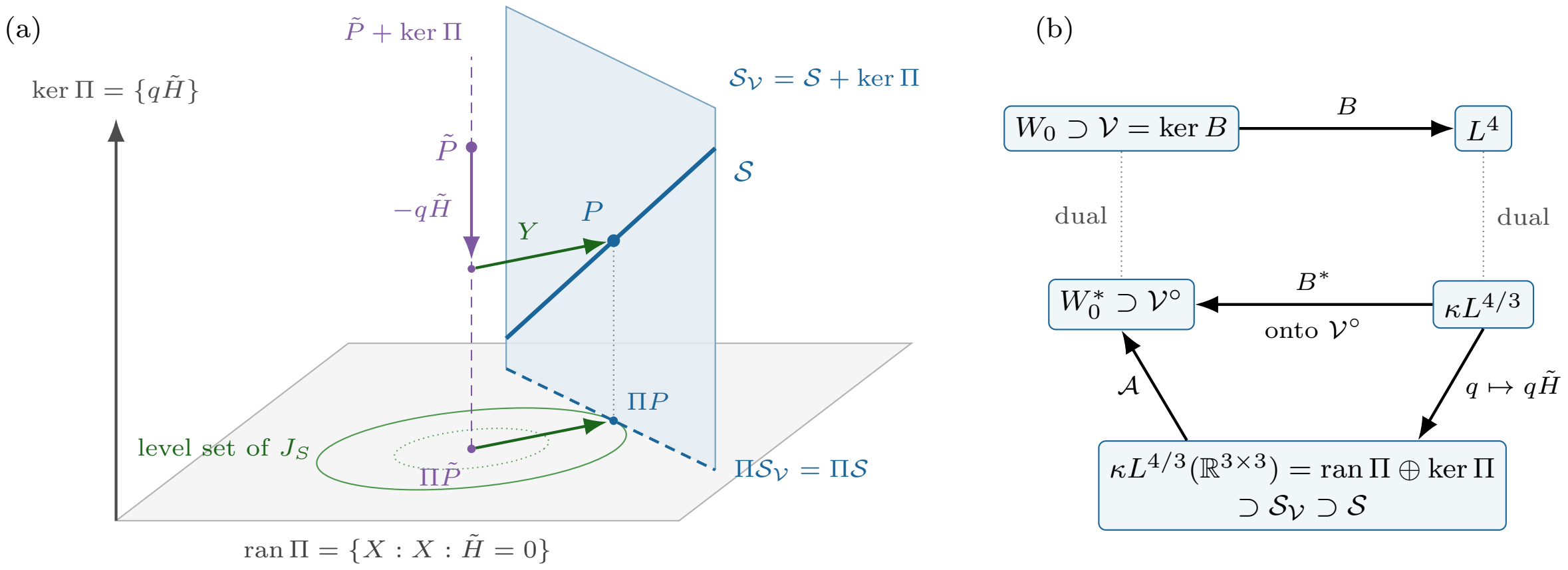
\begin{figure}[ht]
\centering
\begin{tikzpicture}[>=Latex,font=\figfont]
\begin{scope}[x={(1cm,0cm)},y={(0.55cm,0.42cm)},z={(0cm,1cm)}]
  \fill[gray!8] (0,0,0) -- (5.6,0,0) -- (5.6,4.2,0) -- (0,4.2,0) -- cycle;
  \draw[gray!60] (0,0,0) -- (5.6,0,0) -- (5.6,4.2,0) -- (0,4.2,0) -- cycle;
  \node[gray!50!black,anchor=north,font=\figsmall] at (2.8,0,0) {$\operatorname{ran}\Pi=\{X:X:\tilde H=0\}$};
  \draw[->,thick,gray!60!black] (0,0,0) -- (0,0,4.0) node[above,font=\figsmall]{$\ker\Pi=\{q\tilde H\}$};
  \draw[cY!70,densely dotted] (2.6,1.7,0) ellipse (0.72 and 0.485);
  \draw[cY!80] (2.6,1.7,0) ellipse (1.444 and 0.969);
  \node[cY!80!black,anchor=east,font=\figsmall] at (1.15,1.7,0) {level set of $J_S$};
  \fill[cE!12,opacity=0.85] (1.9,3.6,0) -- (5.3,1.2,0) -- (5.3,1.2,3.6) -- (1.9,3.6,3.6) -- cycle;
  \draw[cE!60] (1.9,3.6,0) -- (1.9,3.6,3.6) -- (5.3,1.2,3.6) -- (5.3,1.2,0);
  \node[cE,anchor=south west,font=\figsmall] at (5.3,1.2,3.65) {$\mathcal S_{\mathcal V}=\mathcal S+\ker\Pi$};
  \draw[cE,thick,densely dashed] (1.9,3.6,0) -- (5.3,1.2,0);
  \node[cE,anchor=west,font=\figsmall] at (5.35,1.2,0) {$\Pi\mathcal S_{\mathcal V}=\Pi\mathcal S$};
  \draw[cE,very thick] (1.9,3.6,0.3) -- (5.3,1.2,3.2);
  \node[cE,anchor=north west] at (5.35,1.2,3.2) {$\mathcal S$};
  \draw[cD,densely dashed] (2.6,1.7,0) -- (2.6,1.7,3.9);
  \node[cD,anchor=south east,font=\figsmall] at (2.65,1.7,3.9) {$\tilde P+\ker\Pi$};
  \fill[cD] (2.6,1.7,3.0) circle (1.6pt) node[left]{$\tilde P$};
  \fill[cD] (2.6,1.7,0) circle (1.2pt) node[below left,font=\figsmall,xshift=1pt]{$\Pi\tilde P$};
  \draw[cD,->,thick] (2.6,1.7,2.95) -- (2.6,1.7,1.88);
  \node[cD,anchor=east,font=\figsmall] at (2.55,1.7,2.4) {$-q\tilde H$};
  \fill[cD] (2.6,1.7,1.79) circle (1.1pt);
  \draw[cY!80!black,->,thick] (2.63,1.72,1.79) -- (3.6,2.34,1.79);
  \node[cY!80!black,anchor=south,font=\figsmall] at (3.0,2.0,1.82) {$Y$};
  \draw[cY!80!black,->,thick] (2.63,1.72,0) -- (3.6,2.34,0);
  \draw[gray,densely dotted] (3.647,2.367,1.79) -- (3.647,2.367,0);
  \fill[cE] (3.647,2.367,1.79) circle (1.8pt);
  \node[cE,anchor=south east,xshift=1pt] at (3.647,2.367,1.85) {$P$};
  \fill[cE] (3.647,2.367,0) circle (1.2pt) node[anchor=south west,font=\figsmall,xshift=2.5pt,yshift=2pt,inner sep=1pt]{$\Pi P$};
  \node[anchor=north west] at (-1.25,0,5.15) {(a)};
\end{scope}
\begin{scope}[xshift=10.0cm,yshift=0.15cm]
  \tikzset{sp/.style={draw=cE,fill=cE!6,rounded corners=2pt,inner sep=3pt,align=center,font=\figfont}}
  \node[anchor=north west] at (-1.0,5.0) {(b)};
  \node[sp] (W0)  at (0,3.75)   {$W_0\supset\mathcal V=\ker B$};
  \node[sp] (L4)  at (3.6,3.75) {$L^4$};
  \node[sp] (W0s) at (0,2.0)    {$W_0^*\supset\mathcal V^\circ$};
  \node[sp] (Lq)  at (3.6,2.0)  {$\kappa L^{4/3}$};
  \node[sp] (St)  at (1.8,0.2)  {$\kappa L^{4/3}(\mathbb R^{3\times3})=\operatorname{ran}\Pi\oplus\ker\Pi$\\[1pt]$\supset\mathcal S_{\mathcal V}\supset\mathcal S$};
  \draw[->,thick] (W0) -- node[above,font=\figsmall]{$B$} (L4);
  \draw[->,thick] (Lq) -- node[above,font=\figsmall]{$B^*$} node[below,font=\figsmall]{onto $\mathcal V^\circ$} (W0s);
  \draw[gray,densely dotted] (W0) -- node[left,font=\figsmall,text=black!70]{dual} (W0s);
  \draw[gray,densely dotted] (L4) -- node[right,font=\figsmall,text=black!70]{dual} (Lq);
  \draw[->,thick] (Lq.south) -- node[right,font=\figsmall]{$q\mapsto q\tilde H$} ($(St.north)+(1.15,0)$);
  \draw[->,thick] ($(St.north)+(-1.15,0)$) -- node[left,font=\figsmall]{$\mathcal A$} (W0s.south);
\end{scope}
\end{tikzpicture}
\caption{The quotient problem under the inf--sup condition \eqref{eq:infsup}: (a) the stress space split by $\Pi$, with $\mathcal S$, $\mathcal S_{\mathcal V}$ and the pressure line of the data; (b) the operators.}\label{fig:quotient}
\end{figure}

Figure~\ref{fig:quotient} illustrates the quotient problem and Proposition~\ref{prop:S}. Let $\mathcal A:\kappa L^{4/3}(\Omega;\R^{3\times3})\to W_0^*$, $\mathcal AP=\int_\Omega P:\nabla(\cdot)\,\mathrm dx$, and let $\mathcal V^\circ\subset W_0^*$ be the annihilator of $\mathcal V$. Then $\mathcal S=\mathcal A^{-1}\{\mathscr R\}$ and $\mathcal S_{\mathcal V}=\mathcal A^{-1}(\mathscr R+\mathcal V^\circ)$, so that $\mathcal S\subset\mathcal S_{\mathcal V}$. The stress space splits as $\operatorname{ran}\Pi\oplus\ker\Pi$, where $\ker\Pi=\{q\tilde H\}$ consists of the pressure fields along $\tilde H$ and $\operatorname{ran}\Pi=\{X:X:\tilde H=0\text{ a.e.}\}$. Since $\mathcal A(q\tilde H)=B^*q$ vanishes on $\mathcal V=\ker B$, we have $\ker\Pi\subset\mathcal S^0_{\mathcal V}$ and $\mathcal S+\ker\Pi\subset\mathcal S_{\mathcal V}$. Under the inf--sup condition \eqref{eq:infsup}, $B^*$ maps $\kappa L^{4/3}$ onto $\mathcal V^\circ$, and $\mathcal S_{\mathcal V}=\mathcal S+\ker\Pi$. The augmented data form the pressure line $\tilde P+\ker\Pi$. The relaxed problem (S) only sees the projection $\Pi\mathcal S_{\mathcal V}=\Pi\mathcal S$ and determines the mismatch $Y=\Pi(P-\tilde P)=D\psi(\nabla\lambda)$. The inf--sup condition makes $\mathcal S$ transversal to $\ker\Pi$, so that the pressure coefficient $q$ and the equilibrated stress $P=\tilde P-q\tilde H+Y$ are unique. The geometry is schematic: the point $\Pi P$ of $\Pi\mathcal S$ selected by (S) is where $\Pi\mathcal S$ touches a level set of $J_S$, which is not a Euclidean ball.

The inf--sup condition \eqref{eq:infsup} assumed in Proposition~\ref{prop:S} can be verified for cofactor fields associated with regular compatible deformations and their bounded multiples bounded away from zero. The argument reduces the corresponding operator to the divergence, using the Piola identity and a bounded right inverse of the divergence \cite{Ciarlet1988,Galdi2011}.

\begin{lemma}[A sufficient condition for the inf--sup condition]\label{lem:infsup} Let $\tilde H=\eta\cof\nabla\tilde\varphi$ with $\tilde\varphi\in W^{2,\infty}$, $\det\nabla\tilde\varphi\ge c_0>0$, $\eta\in L^\infty$ with $\eta\ge\eta_0>0$, and assume the boundary decomposition of Section~\ref{sec:setting}, in particular the relatively open Neumann patch. Then $\tilde H$ satisfies \eqref{eq:infsup}. This includes $\tilde H=\cof\tilde F$ for $\tilde F=\nabla\tilde\varphi$ ($\eta=1$), in particular for isochoric data.
\end{lemma}

\begin{proof}[Proof of Lemma~\ref{lem:infsup}] Write $\tilde F=\nabla\tilde\varphi$ and $H_1=\cof\tilde F\in W^{1,\infty}$. By the Piola identity \cite{Ciarlet1988}, the rows of $H_1$ are divergence free, and $H_1^T\tilde F=(\det\tilde F)I$; hence, for $v=\tilde Fw/\det\tilde F$, $H_1:\nabla v=\operatorname{div}(H_1^Tv)=\operatorname{div}w$ and $\|v\|_{W^{1,4}}\le C\|w\|_{W^{1,4}}$. Since $\Gamma_N$ contains a nonempty relatively open boundary patch, there is a field in $W_0$ of nonzero boundary flux (take a smooth field supported near a Lipschitz graph patch, with a nonnegative cutoff and a transverse direction). Thus the divergence is onto from $W_0$ to $L^4$, with a bounded right inverse: fix $w_0\in W_0$ with $\int_\Omega\operatorname{div}w_0\,\mathrm dx=\ell^3$ (flux through $\Gamma_N$); for $\zeta\in L^4$ put $c=\ell^{-3}\int_\Omega \zeta\,\mathrm dx$ and $w=c\,w_0+\mathfrak B(\zeta-c\operatorname{div}w_0)$, where $\mathfrak B$ is Bogovski\u{\i}'s operator \cite{Galdi2011} applied to the zero-mean function $\zeta-c\operatorname{div}w_0$; then $\operatorname{div}w=\zeta$ and $\|w\|_{W^{1,4}}\le C\|\zeta\|_{L^4}$. By duality, this gives \eqref{eq:infsup} for $H_1$ with some $\beta_1>0$. For $\tilde H=\eta H_1$, $\int_{\Omega} q\,\tilde H:\nabla v\,\mathrm dx=\int_{\Omega}(\eta q)\,H_1:\nabla v\,\mathrm dx$ and $\|\eta q\|_{L^{4/3}}\ge\eta_0\|q\|_{L^{4/3}}$, so \eqref{eq:infsup} holds with $\beta=\eta_0\beta_1$.
\end{proof}

In fact, with $\tilde H\in L^\infty$ and \eqref{eq:infsup}, the projected deviation controls full equilibrated stresses. For any $P\in\mathcal S$, let $Y=\Pi(P-\tilde P)$ and let $q$ be the pointwise minimizing coefficient. Then $P=\tilde P+Y-q\tilde H$ and
\begin{equation}
    \beta\|q\|_{L^{4/3}}\le \sup_{\|v\|_{W^{1,4}}=1}\left|\int_\Omega(\tilde P+Y):\nabla v\,\mathrm dx-\mathscr R(v)\right|
    \le \|\tilde P+Y\|_{L^{4/3}}+\|\mathscr R\|_{W_0^*}.
\end{equation}
Consequently the growth of $\psi^*$ supplies (D2) on $\mathcal E_0$ for the pressure-augmented singleton, despite the failure of material coercivity \eqref{eq:datacoercivity}. Since $\Pi$ is a bounded linear operator independent of the state, the projected objective is weakly lower semicontinuous, giving (D3). Thus Theorems~\ref{thm:attainment} and \ref{thm:penalty} apply to this singleton under the inf--sup hypothesis and the corresponding finite-energy feasibility assumption, also with moment balance if imposed. The latter joint problem does not separate, and uniqueness of its stress is not asserted.

The proposition also supplies the estimate $\|q\|_{L^{4/3}}\le\beta^{-1}\|r\|_{W_0^*}$ with $r$ defined in its proof; thus $P$ is bounded in the full stress space for fixed data and a fixed positive inf--sup constant. Without the hypothesis, quotient attainment does not imply full-equilibrium attainment.

\subsection{Recovery of the augmented problem by direct pressure sampling}\label{sec:pressureSampling}
We now isolate the effect of pressure sampling from that of imposing the determinant constraint. The following result applies to each of the four admissible classes $\mathcal E_0$, $\mathcal E_A$, $\mathcal E_I$, $\mathcal E_{IA}$ and makes precise the notion that sufficiently extensive and fine direct sampling of pressure lines recovers the augmented deviation. It does not assume that the sampled nonconvex objectives attain their infima.

\begin{theorem}[Pressure-sampling limit]\label{thm:pressureSampling}
Let $(\tilde F,\tilde P)\in Z$, let $\tilde H=\cof\tilde F\in L^\infty$ satisfy \eqref{eq:infsup}, and let $\mathcal B$ be any nonempty one of $\mathcal E_0$, $\mathcal E_A$, $\mathcal E_I$, $\mathcal E_{IA}$. For integers $k\ge1$, define the finite set of pressure levels
\begin{equation}\label{eq:pressureGrid}
    S_k=\{\kappa j/k:j\in\mathbb Z,\ |j|\le k^2\}.
\end{equation}
Let $\Psi_k$ be the ordinary CMO deviation to the spatially dependent local data set
\begin{equation}\label{eq:sampledLines}
    \mathcal D_{{\rm loc},k}(x)
    =\{(\tilde F(x),\tilde P(x)-s\tilde H(x)):s\in S_k\},
\end{equation}
and $\Psi_{\rm aug}$ the deviation to \eqref{eq:extended}. Then $I_{\mathcal B}+\Psi_k$ sequentially weakly $\Gamma$-converges to $I_{\mathcal B}+\Psi_{\rm aug}$ and is equicoercive. The infima converge to the attained augmented minimum, and every weak cluster point of almost minimizers is an augmented minimizer.
\end{theorem}
\begin{proof}
For every $z=(F,P)\in Z$, $\Psi_k(z)\ge\Psi_{\rm aug}(z)$ by inclusion of material sets. The fixed-cofactor estimate above bounds the full admissible stress on sublevels of $\Psi_{\rm aug}$, uniformly in $k$, and the kinematic growth bounds the gradient. This gives equicoercivity. The projected augmented deviation is weakly lower semicontinuous, and Lemma~\ref{lem:detclosed} and the div--curl lemma supply weak closedness of each of the four admissible sets. Together these observations prove the weak liminf inequality.

For recovery at a fixed admissible state, choose the pointwise minimizing coefficient $q=-(P-\tilde P):\tilde H/|\tilde H|^2$. The inf--sup hypothesis implies $\operatorname*{ess\,inf}|\tilde H|\ge\beta$, so $q\in\kappa L^{4/3}$. Let $q_k$ be a measurable nearest-grid approximation to $q$ in $S_k$ (ties may be resolved by the smaller level). The maximum sampled pressure tends to infinity and the grid spacing tends to zero. Since $0\in S_k$, $|q_k-q|\le|q|$; thus dominated convergence gives $q_k\to q$ strongly in $L^{4/3}$. Boundedness of $\tilde H$ yields $q_k\tilde H\to q\tilde H$ in $L^{4/3}$. By the continuity and growth of $\psi^*$,
\begin{equation}
    \begin{aligned}
        \Psi_k(z)&\le\int_\Omega
        \big[\psi(F-\tilde F)+\psi^*(P-\tilde P+q_k\tilde H)\big]\,\mathrm dx\\
        &\to\int_\Omega
        \big[\psi(F-\tilde F)+\psi^*(P-\tilde P+q\tilde H)\big]\,\mathrm dx
        =\Psi_{\rm aug}(z).
    \end{aligned}
\end{equation}
The constant admissible sequence is therefore a recovery sequence. Augmented attainment was established above; comparison with a minimizer gives the upper bound on the sampled infima, and equicoercivity and the liminf inequality applied to almost minimizers give the lower bound and the asserted convergence. Moment balance changes only the weakly closed admissible set, so the same proof applies.
\end{proof}

The pressure grids in Theorem~\ref{thm:pressureSampling} represent a controlled, spatially dependent theoretical sampling construction, not a general convergence assertion for experimental point clouds. In particular, the representatives are fixed, and the coercivity estimate is obtained through equilibrium rather than from a uniform CMO material-coercivity hypothesis on the expanding grids. The result illustrates why augmentation can substitute for a large number of pressure measurements while retaining the same data-driven variational problem in the limit on each fixed admissible class. It does not identify the limits for different admissible classes at positive distance. For arbitrary data sets, uniform pressure control and material-data liminf and recovery conditions remain to be established.

The pressure-sampling theorem compares data sets on a fixed admissible class. We next identify a case in which the two principal formulations, which also differ in their admissible classes, converge to the same state.

\begin{proposition}[Agreement of the principal formulations at zero distance]\label{prop:commonlimit}
Under the fixed-cofactor assumptions of Theorem~\ref{thm:pressureSampling}, suppose that there exists $z_*=(\nabla\varphi_*,P_*)\in\mathcal E_I$ with $\nabla\varphi_*=\tilde F$ and $P_*=\tilde P-q_*\tilde H$ for some $q_*\in\kappa L^{4/3}$. Then the limiting augmented minimizers over $\mathcal E_0$ and $\mathcal E_I$ coincide and consist of $z_*$. Almost minimizers of the directly sampled problem on $\mathcal E_0$ converge strongly to $z_*$ in $Z$, and their determinants converge strongly to $1$ in $L^{4/3}$. The same statement holds with moment balance imposed on both problems if $z_*$ satisfies it.
\end{proposition}
\begin{proof}
The state $z_*$ gives zero augmented deviation on either class. Zero deviation fixes the gradient to $\tilde F$ and forces the stress to differ from $\tilde P$ only along $\tilde H$. If two such stresses equilibrate the same loads, their difference satisfies $\int_{\Omega}(q_1-q_2)\tilde H:\nabla v\,\mathrm dx=0$ for all $v\in W_0$; \eqref{eq:infsup} implies equality. By Theorem~\ref{thm:pressureSampling} the sampled values tend to zero. Choose nearly optimal material coefficients $q_k\in S_k$ for almost minimizers $z_k$, and set $Y_k=P_k-\tilde P+q_k\tilde H$. Vanishing discrepancy gives $\|F_k-\tilde F\|_{L^4}\to0$ and $\|Y_k\|_{L^{4/3}}\to0$ by the growth argument in Section~\ref{sec:continuous}. Equilibrium of $P_k$ and $P_*$ yields
\begin{equation}\label{eq:stressSamplingError}
    \beta\|q_k-q_*\|_{L^{4/3}}\le\|Y_k\|_{L^{4/3}},
    \quad \|P_k-P_*\|_{L^{4/3}}\le(1+\|\tilde H\|_{L^\infty}/\beta)\|Y_k\|_{L^{4/3}}.
\end{equation}
Thus the full phase-space convergence is strong, and Theorem~\ref{thm:recovervolume} yields the determinant convergence. Moment balance does not change these estimates.
\end{proof}

In fact, if the fixed gradient representative is compatible and isochoric, the kinematic minimization of the baseline without moment balance already has zero value on every pressure grid, since pressure sampling changes only the stress part. For a nonisochoric fixed gradient representative the two kinematic problems need not have the same minimizer, no matter how well the pressure line is sampled. More general data convergence can eliminate this discrepancy only if the gradient observations and the joint reconstruction satisfy the conditions of Theorem~\ref{thm:recovervolume}.

\paragraph{Finite pressure resolution.} Suppose the coefficient $q_*$ in Proposition~\ref{prop:commonlimit} takes values in a bounded interval $[a,b]$. For a pressure grid containing both endpoints and with maximum spacing $\Delta q$, a nearest level $s(x)$ satisfies $|s(x)-q_*(x)|\le\Delta q/2$. Let $\Psi_{\Delta q}$ be the deviation to the lines sampled at these levels and $m_{\Delta q}$ its infimum over the admissible class. Evaluating $\Psi_{\Delta q}$ at $z_*$ gives an explicit upper bound on $m_{\Delta q}$, whether or not (I) is imposed:
\begin{equation}\label{eq:pressureResolution}
    0\le m_{\Delta q}\le\Psi_{\Delta q}(z_*)
    \le\frac{(\Delta q)^2}{8\kappa}\int_\Omega|\tilde H|^2\,\mathrm dx.
\end{equation}
Here we used $\psi^*(X)\le |X|^2/(2\kappa)$; the gradient contribution is zero. The augmented infimum is exactly zero. For almost minimizers $z_k$ of the sampled problem, with deviations $e_k$ and $Y_k$ defined as in the proof of Proposition~\ref{prop:commonlimit}, with optimization and selection errors $O((\Delta q)^2)$, the norm estimate $\|Y_k\|_{L^{4/3}}\le C(e_k^{1/2}+e_k^{3/4})$ follows by the small/large amplitude split of the conjugate growth bound, with fixed units and domain. Consequently \eqref{eq:stressSamplingError} gives $O(\Delta q)$ stress error at this continuum benchmark under the fixed inf--sup hypothesis. This is not a rate for arbitrary point clouds or discrete stationary points. In particular it is a sampling error estimate rather than an estimate of the total finite element error. To halve the uniform pressure spacing in a fixed range one needs approximately twice as many pressure samples at each representative; the augmented problem has no such error or extra sampling dimension. For variable deformation samples the requisite approximation of the pressure directions and their uniform stability are additional questions.

\section{Finite element approximation with a priori information}\label{sec:augFE}

We extend the discretization of Part~I to the two uses of a priori information. The principal issues are the consistency of the discrete determinant residual, the simultaneous limits in mesh size, material sampling and penalty weight, and the stability of the mixed static block introduced by pressure augmentation. The kinematic constraint and the static block have different multiplier roles and are analyzed separately.

\subsection{Nodal determinant penalty and consistency}\label{sec:nodal}
We retain the affine discrete sets of Section~\ref{sec:spatial}; the following analysis adds the determinant constraint to these sets. The nodal residuals and their norm are
\begin{equation}\label{eq:nodalpenalty}
    c_i(F_{\mathrm h})=\int_\Omega\vartheta_i\,\mathpzc{a}(F_{\mathrm h})\,\mathrm dx,\quad
    \mathcal P_{\mathrm h}(F_{\mathrm h})=\sum_i|c_i(F_{\mathrm h})|,
\end{equation}
where $\vartheta_i$ are the continuous piecewise affine nodal basis functions of $Q_{\mathrm h}$ (including boundary nodes). In particular the discrete hard constraint is $c_i=0$ for all $i$. The finite-dimensional bounded-multiplier representation is
\begin{equation}
    \rho\mathcal P_{\mathrm h}(F_{\mathrm h})=\max_{|\pi_i|\le\rho}-\int_\Omega\Big(\sum_i\pi_i\vartheta_i\Big)\mathpzc{a}(F_{\mathrm h})\,\mathrm dx.
\end{equation}
It is a discrete approximation of the integral penalty, not the same functional.

The nodal penalty never exceeds the integral penalty, so its consistency is not a consequence of pointwise equality. The next proposition establishes the weak liminf property and strong recovery needed for the discrete penalty limit, using weak continuity of minors and conforming interpolation.

\begin{proposition}[Discrete weak closedness, residual consistency and recovery]\label{prop:discreteconsistency}
Suppose $V_{\mathrm h,0}$ approximates every $v\in W_0$ strongly in $W^{1,4}$, the boundary traces converge as above, and the meshes have the stated shape regularity. Then:
\begin{enumerate}
 \item If $(F_{\mathrm h},P_{\mathrm h})\in\mathcal E_{0,\mathrm h}$ converges weakly in $Z$ to $(F,P)$, then $(F,P)\in\mathcal E_0$ and $\mathpzc{a}(F_{\mathrm h})\rightharpoonup \mathpzc{a}(F)$ in $L^{4/3}$.
 \item For these sequences,
\begin{equation}\label{eq:nodalliminf}
    \mathcal P(F)\le\liminf_{\mathrm h\to0}\mathcal P_{\mathrm h}(F_{\mathrm h}),\quad
    \mathcal P_{\mathrm h}(F_{\mathrm h})\le\mathcal P(F_{\mathrm h}).
\end{equation}
 In particular a vanishing nodal penalty, even without pointwise incompressibility on any mesh, enforces the exact constraint in the weak limit. For strongly convergent gradients, the nodal penalty converges to the integral penalty.
 \item For every $(F,P)\in\mathcal E_0$, the nodal interpolant $\widehat\varphi_{\mathrm h}=\mathcal I_{\mathrm h}\varphi$ and $\widehat P_{\mathrm h}=P$ give a strongly convergent sequence in $\mathcal E_{0,\mathrm h}$ when $g_{\mathrm h}=\mathcal I_{\mathrm h}g$. For $F$ incompressible,
\begin{equation}\label{eq:detestimate}
    \|\mathpzc{a}(\widehat F_{\mathrm h})\|_{L^{4/3}}\le C(\|\widehat F_{\mathrm h}\|_{L^4}^2+\|F\|_{L^4}^2)\|\widehat F_{\mathrm h}-F\|_{L^4},
    \quad \widehat F_{\mathrm h}=\nabla\widehat\varphi_{\mathrm h}.
\end{equation}
\end{enumerate}
\end{proposition}
\begin{proof}
For (1), Poincar\'e's inequality with a bounded trace lifting bounds the deformations in $W^{1,4}$; alternatively one can use bounded discrete liftings $\mathcal I_{\mathrm h}\varphi_g=\varphi_{g,\mathrm h}$ of the boundary data. Compatibility and the trace pass to the limit. In the discrete equilibrium equation take a strongly approximating test $v_{\mathrm h}\to v$ and use the weak--strong pairing with $P_{\mathrm h}$ to pass to (B). Weak continuity of the minors requires compatibility only, so the determinant convergence follows as in Lemma~\ref{lem:detclosed}.

For (2), nonnegativity and partition of unity of the nodal basis give $\sum_i|\int_{\Omega}\vartheta_i \mathpzc{a}\,\mathrm dx|\le\int_{\Omega}|\mathpzc{a}|\,\mathrm dx$. For any $\zeta\in C_c^\infty(\Omega)$ with $|\zeta|\le1$, its piecewise affine interpolant $\mathcal I^1_{\mathrm h}\zeta$ has coefficients in $[-1,1]$ and converges uniformly to $\zeta$. Thus
\begin{equation}
    \int_\Omega\zeta \mathpzc{a}(F)\,\mathrm dx=\lim_{\mathrm h\to0}\int_\Omega \mathcal I^1_{\mathrm h}\zeta\,\mathpzc{a}(F_{\mathrm h})\,\mathrm dx\le\liminf_{\mathrm h\to0}\mathcal P_{\mathrm h}(F_{\mathrm h}).
\end{equation}
Taking the supremum over these tests gives $\int_{\Omega}|\mathpzc{a}(F)|\,\mathrm dx$. For strong gradient convergence the determinants converge strongly in $L^{4/3}$ by the estimate below, and the two inequalities give convergence of the nodal penalties.

For (3), we use the standard reference-element scaling and density argument \cite{Ciarlet1978}. Nodal interpolation on shape-regular tetrahedra is bounded in $W^{1,4}$ for this purpose because $4>3$: on each reference tetrahedron the nodal evaluation functionals are bounded by Sobolev embedding, the interpolant reproduces constants, and scaling and the Poincar\'e inequality give a uniform gradient bound by the element gradient seminorm. Approximation of smooth functions and density in $W^{1,4}$ give strong convergence for every $\varphi\in W^{1,4}$. The interpolated trace agrees with $g_{\mathrm h}$ on boundary faces. The same argument gives the stated density of $V_{\mathrm h,0}$ for zero Dirichlet trace. The exact stress $P$ satisfies every discrete equilibrium equation, so no stress recovery error is needed in the reconstructed-stress setting. Finally the polynomial identity for determinants gives pointwise $|\det A-\det B|\le C(|A|^2+|B|^2)|A-B|$; H\"older's inequality with three $L^4$ factors proves \eqref{eq:detestimate}.
\end{proof}
For the discrete affine sets, the estimate in Proposition~\ref{prop:compact} remains uniform if the material coercivity constants are uniform and there is a uniformly bounded discrete lifting $\varphi_{g,\mathrm h}$. Indeed the same work identity follows by testing with $\varphi_{\mathrm h}-\varphi_{g,\mathrm h}\in V_{\mathrm h,0}$. This establishes uniform coercivity from the same material hypothesis as in the continuum. For fixed or strongly approximated singleton data it also follows immediately from the growth bounds, with no material coercivity condition.

\subsection{Fully discrete diagonal convergence}\label{sec:diagonal}

The preceding consistency result allows the determinant constraint to be approached by penalization rather than by constructing exactly incompressible discrete recovery sequences. We now combine the three approximation parameters, in the spirit of the diagonal convergence results for the thermodynamic and angular-momentum constraints \cite{CodinaGebhardtOrtiz2026a,CodinaGebhardtOrtiz2026b}.

Let $\Psi_k$ be the deviation for sampled material data (or $\Psi_0$ if the data are fixed), and let $\mathrm h_j\to0$, $k_j\to\infty$, $\rho_j\to\infty$. With either the nodal or the integral penalty, define
\begin{equation}\label{eq:discretepenalty}
    J_j(z)=I_{\mathcal E_{0,\mathrm h_j}}(z)+\Psi_{k_j}(z)+\rho_j\mathcal P_{\mathrm h_j}(F),
\end{equation}
where $\mathcal P_{\mathrm h_j}$ can be replaced throughout by $\mathcal P$. The following assumptions are the incompressibility counterparts of the consistency and stability conditions in the angular-momentum companion paper \cite{CodinaGebhardtOrtiz2026b}.
\begin{description}
 \item[(A1)] The discrete weak closedness and determinant convergence of Proposition~\ref{prop:discreteconsistency} hold.
 \item[(A2)] The nonnegative deviation energies are uniformly coercive on the discrete affine sets in the sense of (D2).
 \item[(A3)] For $z_j\in\mathcal E_{0,\mathrm h_j}$ with $z_j\rightharpoonup z$, $\Psi_0(z)\le\liminf_j\Psi_{k_j}(z_j)$.
 \item[(A4)] For every $z=(F,P)\in\mathcal E_I$ of finite deviation there exist $\widehat z_j\in\mathcal E_{0,\mathrm h_j}$ with $\widehat z_j\to z$ strongly in $Z$, $\limsup_j\Psi_{k_j}(\widehat z_j)\le\Psi_0(z)$ and $\rho_j\mathcal P(\widehat F_j)\to0$.
\end{description}
The last requirement is sufficient for either penalty; for the nodal penalty alone it may be weakened to $\rho_j\mathcal P_{\mathrm h_j}(\widehat F_j)\to0$. It is a condition on the joint approximation parameters, not a requirement of exact discrete incompressibility.

These assumptions provide the weak liminf inequality, equicoercivity and a common recovery diagonal. The following theorem is an application of the fundamental variational convergence argument \cite{DalMaso1993} to the discretized incompressibility constraint.

\begin{theorem}[Fully discrete penalty limit]\label{thm:discretegamma}
Under (A1)--(A4) the functionals $J_j$ sequentially weakly $\Gamma$-converge to $J$ and are equicoercive. If $J$ has a finite infimum, then for any $\epsilon_j\downarrow0$ and $\epsilon_j$-minimizers of $J_j$ (for all sufficiently large $j$), every weak cluster point is a minimizer of $J$, and $\inf J_j\to\min J$.
\end{theorem}
\begin{proof}
For a weakly converging sequence realizing a finite liminf, bounded energy and $\rho_j\to\infty$ imply that its discrete penalty tends to zero. By (A1) and \eqref{eq:nodalliminf} (or Lemma~\ref{lem:detclosed}'s residual argument for the integral penalty) the limit is in $\mathcal E_I$. Condition (A3) then gives $J(z)\le\liminf J_j(z_j)$. The recovery sequence in (A4) proves the limsup inequality, using $\mathcal P_{\mathrm h_j}\le\mathcal P$. Equicoercivity follows from (A2) and nonnegativity. For a finite limiting infimum $m$, apply (A4) to states with energy arbitrarily close to $m$ to get $\limsup\inf J_j\le m$. In particular discrete infima are finite eventually. Approximate minimizers are bounded; every weak cluster point has $J(z)\le\liminf\inf J_j\le m$ along that subsequence by the liminf inequality. This proves attainment and identifies every limit, and the argument applied to a subsequence realizing the lower limit of the infima proves convergence of the values.
\end{proof}
For singleton data, (A2)--(A3) hold for fixed data and for strongly converging data fields by the argument in Section~\ref{sec:dataapprox}. Proposition~\ref{prop:discreteconsistency} supplies strong unpenalized recovery, and \eqref{eq:detestimate} gives the penalty consistency. In particular, a constrained state with $\varphi\in W^{s+1,4}$, $0<s\le2$, and the standard interpolation estimate $\|\nabla \mathcal I_{\mathrm h}\varphi-F\|_{L^4}=O(\mathrm h^s)$ has a determinant error $O(\mathrm h^s)$ in $L^{4/3}$ and in $L^1$. The choice $\rho_j\mathrm h_j^s\to0$ is sufficient for recovery of such states. The estimate applies to any approximate gradient with the given error, regardless of its discrete equilibrium properties. The convergence theorem on the entire admissible set still requires (A4) for all finite-value states, not just the smooth manufactured solution.

In the ordinary singleton case, approximate minimizers on an admissible diagonal also converge strongly in $Z$ along each weakly convergent subsequence: the two nonnegative convex deviation terms are separately weakly lower semicontinuous, and convergence of minimum values forces convergence of both integral values to those of the limit. The strong convergence criterion for convex integral functionals (see the general variational framework in \cite{Dacorogna2008}) gives strong convergence here (alternatively, use the midpoint inequality and the quadratic/quartic and conjugate Hessian bounds). In particular, the gradient conclusion follows from quartic uniform convexity. For the stress, the radial conjugate Hessian is bounded below by $c(1+|X|)^{-2/3}$ in dimensionless variables. Integrating along segments gives a midpoint deficit bounded below by $c|X-Y|^2/(1+|X|+|Y|)^{2/3}$; H\"older's inequality and bounded $L^{4/3}$ norms convert the vanishing integrated deficit into $\|X-Y\|_{L^{4/3}}\to0$. The same argument applies with strongly convergent singleton data, since the objectives differ by $o(1)$ on bounded sets. This strengthens the weak compactness statement for these fixed-data problems, without asserting uniqueness of the kinematic minimizer.

For fixed singleton data, a common slowly increasing penalty sequence satisfying (A4) exists without a uniform interpolation rate. Indeed, the constrained set is separable in the strong topology of $Z$; choose a countable dense family $z^n$. For each such state, its interpolated sequence has residual tending to zero. Choose successive mesh-index thresholds such that for every index beyond the $M$th threshold the first $M$ residuals are at most $M^{-2}$, and use weight $M$ until the next threshold. Each fixed family member then has recovery with penalization cost tending to zero. Strong continuity of the fixed deviation on $Z$ allows a second diagonal selection of these recovery sequences to approximate any finite-value state, with the same weights.
Strong recovery and the energy limsup follow. This existence of an admissible diagonal does not certify a prescribed sequence of weights in the computations.

For fixed singleton data and a fixed $\rho\ge0$, the same reasoning gives sequential weak $\Gamma$-convergence of the discrete penalized functionals to $J_\rho$: the liminf follows from \eqref{eq:nodalliminf} and weak lower semicontinuity of the deviation, and strong interpolation recovery for every state of the affine base set gives the limsup, since the nodal residual converges to the integral residual on strongly convergent gradients. Uniform coercivity then gives convergence of minimum values and of weak cluster points of approximate minimizers. This fixed-weight result also applies to the separate kinematic block with pressure-augmented data, and it explains why a bounded weight need not enforce exact volume preservation in the limit.

For the pressure-augmented singleton, uniform full-stress coercivity (A2) does not follow from the material set. A separate uniform inf--sup condition on the discrete pressure space controls the full stress of the computed static block; we do not assume (A2) on all discrete affine states for the unrestricted pressure augmentation. The same diagonal result applies to the constrained kinematic objective on compatible gradients alone, by the identical proof with the stress variable omitted. The separate static convergence conditions are treated with the static block. For the discrete hard kinematic constraint $\mathcal P_{\mathrm h}=0$, a convergence proof needs an exactly feasible recovery sequence, as opposed to the asymptotically feasible sequences used here. The numerical solution of the nonlinear stationarity equations need not be a global minimizer.

\subsection{Kinematic block: hard constraint and penalty}\label{sec:ball}

We now specify the discrete equations used for the kinematic minimization with prescribed deformation data. The hard nodal constraint and its bounded-multiplier alternative are compared below; their numerical stationarity conditions must be distinguished from the global minimization results of the preceding section.

The kinematic objective for fixed representatives is the same as in the baseline, but here it is minimized subject to incompressibility. This adds a nonlinear constraint or a residual penalty to the strictly convex baseline problem. The following discretizations also apply if the material data are not pressure augmented.

The discrete kinematic set is the weak form of the constraint (I) tested on $Q_{\mathrm h}\subset L^4$, with the minors computed exactly from $\nabla\varphi_{\mathrm h}$,
\begin{equation}
    \mathcal K_{\mathrm h}=\Big\{\varphi_{\mathrm h}\in V_{\mathrm h,g}:\ \int_\Omega\delta\pi_{\mathrm h}(\det\nabla\varphi_{\mathrm h}-1)\,\mathrm{d}x=0\ \ \forall\,\delta\pi_{\mathrm h}\in Q_{\mathrm h}\Big\}.
\end{equation}
The kinematic problem is discretized in two ways, both stated first as primal problems in $\varphi_{\mathrm h}$ alone, with $\rho>0$ a stress and $\vartheta_i$ the nodal basis of $Q_{\mathrm h}$:
\begin{align*}
    \text{variant A:}\quad &\min\big\{J_K(\varphi_{\mathrm h}):\ \varphi_{\mathrm h}\in\mathcal K_{\mathrm h}\big\},\\
    \text{variant B:}\quad &\min\big\{\mathcal F_{\mathrm h}(\varphi_{\mathrm h}):\ \varphi_{\mathrm h}\in V_{\mathrm h,g}\big\},\\
    &\mathcal F_{\mathrm h}(\varphi_{\mathrm h})=J_K(\varphi_{\mathrm h})+\rho\sum_i|c_i(\nabla\varphi_{\mathrm h})|,\quad c_i(\nabla\varphi_{\mathrm h})=\int_\Omega\vartheta_i(\det\nabla\varphi_{\mathrm h}-1)\,\mathrm{d}x.
\end{align*}
Variant A requires $\mathcal K_{\mathrm h}\ne\emptyset$, which is not automatic, since the interpolant of an incompressible deformation is in general not in $\mathcal K_{\mathrm h}$. Its optimality condition, as for {\rm(K)}, is a variational inequality in the primal field: $J_K'(\varphi_{\mathrm h})\delta\varphi_{\mathrm h}\ge0$ for all $\delta\varphi_{\mathrm h}$ in the tangent cone $T_{\mathcal K_{\mathrm h}}(\varphi_{\mathrm h})$. Variant B is an $\ell^1$ penalty of the discrete constraint, defined on all of $V_{\mathrm h,g}$. The set $\mathcal K_{\mathrm h}$ is defined by cubic equations in the degrees of freedom; it is nonconvex and in general admits only local, implicit minimal coordinates, so the stationarity conditions are written with a multiplier of the constraint, used only to compute $\varphi_{\mathrm h}$. Define
\begin{equation}
    r_K(\varphi,\pi;\delta\varphi,\delta\pi)=\int_\Omega D\psi(\nabla\varphi-\tilde F):\nabla\delta\varphi\,\mathrm{d}x-\int_\Omega\pi\cof\nabla\varphi:\nabla\delta\varphi\,\mathrm{d}x-\int_\Omega\delta\pi\,(\det\nabla\varphi-1)\,\mathrm{d}x.
\end{equation}
$r_K$ is the derivative of $J_K(\varphi)-\int_\Omega\pi(\det\nabla\varphi-1)\,\mathrm{d}x$ in the direction $(\delta\varphi,\delta\pi)$.

\paragraph{Variant A (K$_{\mathrm h}$):} Find $\varphi_{\mathrm h}\in V_{\mathrm h,g}$ and $\pi_{\mathrm h}\in Q_{\mathrm h}$ such that
\begin{equation}
    r_K(\varphi_{\mathrm h},\pi_{\mathrm h};\delta\varphi_{\mathrm h},\delta\pi_{\mathrm h})=0, \quad\forall\,(\delta\varphi_{\mathrm h},\delta\pi_{\mathrm h})\in V_{\mathrm h,0}\times Q_{\mathrm h} .
\end{equation}
These are the stationarity conditions of $J_K$ on $\mathcal K_{\mathrm h}$. If the constraint Jacobian, the bilinear form $(\delta\pi_{\mathrm h},\delta\varphi_{\mathrm h})\mapsto\int_\Omega\delta\pi_{\mathrm h}\cof\nabla\varphi_{\mathrm h}:\nabla\delta\varphi_{\mathrm h}\,\mathrm{d}x$, has full rank (a positive discrete inf--sup constant at $\varphi_{\mathrm h}$), $\mathcal K_{\mathrm h}$ is a smooth manifold near $\varphi_{\mathrm h}$, $T_{\mathcal K_{\mathrm h}}(\varphi_{\mathrm h})$ is the kernel of the Jacobian, and the variational inequality is equivalent to the existence of a multiplier $\pi_{\mathrm h}\in Q_{\mathrm h}$ satisfying these equations, which is then unique. The multiplier also gives a stationarity threshold for the $\ell^1$ penalty: for every $\rho\ge\max_i|\pi_i|$, $\varphi_{\mathrm h}$ is a stationary point of $\mathcal F_{\mathrm h}$ in the Clarke sense. This does not assert minimality. If $\varphi_{\mathrm h}$ is a constrained local minimizer and the constraint Jacobian has full rank, $\rho>\max_i|\pi_i|$ suffices for local exactness: in local coordinates $(y,c)$ supplied by the submersion theorem, the objective at $(y,0)$ is no smaller than at the minimizer, and its variation in $c$ is bounded in magnitude by $M\|c\|_1$ with $M<\rho$, by continuity of its partial derivative and the multiplier equation.
\paragraph{Variant B (K$_{\mathrm h,\rho}$):} Fix $\rho>0$ and let $\mathbb B_{\rho}=\{\bar\pi_{\mathrm h}\in Q_{\mathrm h}:\max_i|\bar\pi_i|\le\rho\}$ be the box of bounded multipliers. Find $\varphi_{\mathrm h}\in V_{\mathrm h,g}$ and $\pi_{\mathrm h}\in \mathbb B_{\rho}$ such that
\begin{align*}
    &\int_\Omega D\psi(\nabla\varphi_{\mathrm h}-\tilde F):\nabla\delta\varphi_{\mathrm h}\,\mathrm{d}x-\int_\Omega\pi_{\mathrm h}\cof\nabla\varphi_{\mathrm h}:\nabla\delta\varphi_{\mathrm h}\,\mathrm{d}x=0, \quad\forall\,\delta\varphi_{\mathrm h}\in V_{\mathrm h,0},\\
    &\int_\Omega(\bar\pi_{\mathrm h}-\pi_{\mathrm h})(\det\nabla\varphi_{\mathrm h}-1)\,\mathrm{d}x\ge0, \quad\forall\,\bar\pi_{\mathrm h}\in \mathbb B_{\rho} .
\end{align*}
Since $\mathbb B_{\rho}$ is symmetric, $\rho\sum_i|c_i|=\max_{\pi_{\mathrm h}\in \mathbb B_{\rho}}\big(-\int_\Omega\pi_{\mathrm h}(\det\nabla\varphi_{\mathrm h}-1)\,\mathrm{d}x\big)$, so $\mathcal F_{\mathrm h}$ is the maximum over $\mathbb B_{\rho}$ of the Lagrangian $J_K(\varphi_{\mathrm h})-\int_\Omega\pi_{\mathrm h}(\det\nabla\varphi_{\mathrm h}-1)\,\mathrm{d}x$, and these are the first-order conditions of the minimization of $\mathcal F_{\mathrm h}$. The Lagrangian is not convex in $\varphi_{\mathrm h}$, so stationarity does not in general give a saddle point. A node with $|\pi_i|=\rho$ is called \emph{saturated}. If no node is saturated, the inequality is an equation, $c(\nabla\varphi_{\mathrm h})=0$, and $(\varphi_{\mathrm h},\pi_{\mathrm h})$ solves (K$_{\mathrm h}$): the computed solution of variant B is then a solution of variant A ((K$_{\mathrm h}$) may have several, since $\mathcal K_{\mathrm h}$ is not convex), and $\rho$ is an upper bound that never acts. Unlike variant A, variant B has a minimizer for every $\mathrm h$, with no nonemptiness condition on the discrete constraint set.

For the hard kinematic discretization, suppose the boundary traces converge to $g$, the spaces $Q_{\mathrm h}$ approximate every $L^4$ test function strongly, and each continuous minimizer admits a strongly convergent recovery sequence in $\mathcal K_{\mathrm h}$. With exact integration, discrete global minimizers then have weakly convergent subsequences, every limit is a continuous minimizer and the objective values converge. In fact coercivity bounds the deformations, weak continuity of the determinant and the approximating tests imply the volume constraint in the limit, and recovery gives the matching upper bound. Uniform convexity of the gradient objective and convergence of its integral values also give strong gradient convergence along such subsequences: apply the midpoint uniform convexity inequality to the sequence and its weak limit and use weak lower semicontinuity at their midpoints. These recovery assumptions are not proved for the chosen mixed spaces.

\subsection{Pressure-augmented static block}\label{sec:augstatic}
The constrained kinematic discretizations of Section~\ref{sec:ball} are independent of pressure augmentation. For the separated fixed-representative problem, the pressure-augmented stress block is a Galerkin discretization of Proposition~\ref{prop:S}. The scalar space $Q_{\mathrm h}$ is used for the relative pressure coefficient $q_{\mathrm h}$ as well as, independently, for the volume multiplier $\pi_{\mathrm h}$. Define
\begin{equation}\label{eq:augResidual}
        r_S(\lambda,q;\delta\lambda,\delta q)
        =\int_\Omega (\tilde P-q\tilde H+D\psi(\nabla\lambda)):
        \nabla\delta\lambda\,\mathrm dx
        -\mathscr R(\delta\lambda)
        +\int_\Omega\delta q\,\tilde H:\nabla\lambda\,\mathrm dx.
\end{equation}
The $\delta\lambda$ term expresses equilibrium, and the $\delta q$ term enforces the dual linear constraint.
\paragraph{Stress block (S$_{\mathrm h}$):} Find $\lambda_{\mathrm h}\in V_{\mathrm h,0}$ and $q_{\mathrm h}\in Q_{\mathrm h}$ such that
\begin{equation}
    r_S(\lambda_{\mathrm h},q_{\mathrm h};\delta\lambda_{\mathrm h},\delta q_{\mathrm h})=0, \quad\forall\,(\delta\lambda_{\mathrm h},\delta q_{\mathrm h})\in V_{\mathrm h,0}\times Q_{\mathrm h} ,
\end{equation}
and set
\begin{equation}
    P_{\mathrm h}=\tilde P-q_{\mathrm h}\tilde H+D\psi(\nabla\lambda_{\mathrm h}).
\end{equation}
The multiplier $q_{\mathrm h}$ enforces $\tilde H:\nabla\lambda_{\mathrm h}=0$ tested on $Q_{\mathrm h}$, i.e. $\lambda_{\mathrm h}\in\mathcal V_{\mathrm h}=\{\delta\varphi_{\mathrm h}\in V_{\mathrm h,0}:\int_\Omega\sigma_{\mathrm h}\,\tilde H:\nabla\delta\varphi_{\mathrm h}\,\mathrm{d}x=0\ \forall\sigma_{\mathrm h}\in Q_{\mathrm h}\}$, the discrete counterpart of $\mathcal V$, and it carries the loads on the remaining variations, so that $P_{\mathrm h}$ is in equilibrium for all $\delta\varphi_{\mathrm h}\in V_{\mathrm h,0}$. In finite dimension a solution $(\lambda_{\mathrm h},q_{\mathrm h})$ always exists; $q_{\mathrm h}$ is unique if the form $\int_\Omega\delta q_{\mathrm h}\,\tilde H:\nabla\delta\lambda_{\mathrm h}\,\mathrm{d}x$ satisfies an inf--sup condition on $V_{\mathrm h,0}\times Q_{\mathrm h}$. The spaces are chosen with such a condition in mind: under standard mesh hypotheses and in the classical Hilbert-space norms, the Taylor--Hood pair $\mathrm{CG}_2$--$\mathrm{CG}_1$ is inf--sup stable \cite{BrezziFortin1991} for the divergence, that is for the form $(\sigma_{\mathrm h},\delta\varphi_{\mathrm h})\mapsto\int_\Omega\sigma_{\mathrm h}\,H:\nabla\delta\varphi_{\mathrm h}\,\mathrm{d}x$ with $H=I$; an alternative is stabilization, for instance a variational multiscale formulation \cite{CodinaEtAl2026}, which also admits equal-order spaces at the price of additional consistent terms. For the variable coefficients $H=\tilde H$ (static block) and $H=\cof\nabla\varphi_{\mathrm h}$ (constraint of variant A), and in the norms of $W^{1,4}$ and $L^{4/3}$, the condition is not proved here, and the classical result for the divergence does not imply it; only numerical upper bounds, not a proof, are reported with the experiments (Section~\ref{sec:comparison}). The stress is not introduced as an independent finite element unknown; it is reconstructed pointwise from $q_{\mathrm h}$, $\lambda_{\mathrm h}$ and the data. By Fenchel duality \cite{Rockafellar1970}, $(P_{\mathrm h},q_{\mathrm h})$ minimizes $\int_\Omega\psi^*(P+q\tilde H-\tilde P)\,\mathrm{d}x$ over the stresses $P$ satisfying the balance tested on $V_{\mathrm h,0}$ and over $q\in Q_{\mathrm h}$, and $\lambda_{\mathrm h}$ is the discrete multiplier of that balance. This is not $J_S(P_{\mathrm h})$: $\tilde H:\nabla\lambda_{\mathrm h}=0$ holds only weakly, so $D\psi(\nabla\lambda_{\mathrm h})$ is not pointwise orthogonal to $\tilde H$, and $q_{\mathrm h}$ differs from the pressure defined by the stress, $q(P_{\mathrm h})=q_{\mathrm h}-D\psi(\nabla\lambda_{\mathrm h}):\tilde H/|\tilde H|^2$.
The constrained kinematic block and the pressure-augmented static block are solved by Newton's method applied to the residuals, that is, by solving $r+Dr[\delta]=0$ for the increment $\delta$ in $V_{\mathrm h,0}\times Q_{\mathrm h}$ at each iteration; there are no independent fields for $F$, $\cof F$ or $\det F$, no penalty parameter in variant A (the equivalent $\ell^1$ penalty is not used in its computations; in variant B the bound $\rho$ is the penalty parameter) and no frozen coefficients. (K$_{\mathrm h,\rho}$) is a variational inequality with bounds on $\pi_{\mathrm h}$ only, solved by an active-set (semismooth) Newton method (see \cite{HintermullerItoKunisch2002} for the relation between primal-dual active sets and semismooth Newton methods; PETSc \texttt{vinewtonrsls}).

The kinematic problem is started from the minimizer of $J_K$ without the constraint, which satisfies the boundary conditions; (S$_{\mathrm h}$) is solved from scratch. The distance stiffness $\kappa$ is taken of the order of the ratio of stress to strain in the data.

In both variants $\pi_{\mathrm h}$ is a device to compute the primal field $\varphi_{\mathrm h}$; no multiplier of the continuous problem is assumed. The sign convention for $\pi_{\mathrm h}$ is that of the Lagrangian $J_K-\int_{\Omega}\pi(\det\nabla\varphi-1)\,\mathrm dx$, but $\pi_{\mathrm h}$ is an optimization multiplier, distinct from the relative material pressure $q_{\mathrm h}$.

All discrete unknowns lie in the spaces of the continuous ones: $\varphi_{\mathrm h}\in V_{\mathrm h}\subset \ell W^{1,4}$, $q_{\mathrm h}\in Q_{\mathrm h}\subset \kappa L^{4/3}$, and $P_{\mathrm h}\in \kappa L^{4/3}$; for $q_{\mathrm h}$ this is the space of the pressure when $\tilde H\in L^\infty$ satisfies \eqref{eq:infsup} (Section~\ref{sec:contdec}).

For the pressure-augmented block, suppose $\tilde H\in L^\infty$, the continuous inf--sup hypothesis \eqref{eq:infsup} holds, the finite element spaces are dense in their respective $W^{1,4}$ and $L^{4/3}$ norms, and the discrete inf--sup constants for $\tilde H$ are bounded below by $\beta_0>0$ in those norms. Then $\lambda_{\mathrm h}\to\lambda$ strongly in $W^{1,4}$ and $q_{\mathrm h}\to q$, $P_{\mathrm h}\to P$ strongly in $L^{4/3}$ for exact integration. Indeed, the discrete constraint defines an operator $B_{\mathrm h}:V_{\mathrm h,0}\to Q_{\mathrm h}^*$ by $\langle B_{\mathrm h}v,\sigma\rangle=\int_{\Omega} \sigma\tilde H:\nabla v\,\mathrm dx$. The inf--sup bound gives surjectivity and a bounded inverse on the quotient by its kernel, as in the standard mixed-method argument \cite{BrezziFortin1991}, so each $w_{\mathrm h}\to\lambda$ in $W^{1,4}$ can be corrected by $v_{\mathrm h}$ with $B_{\mathrm h}v_{\mathrm h}=B_{\mathrm h}w_{\mathrm h}$ and $\|v_{\mathrm h}\|_{W^{1,4}}\le C\|B_{\mathrm h}(w_{\mathrm h}-\lambda)\|_{Q_{\mathrm h}^*}\to0$ (the latter notation means the same pairings on $W_0$). This gives recovery in $\mathcal V_{\mathrm h}$. Conversely, weak limits in $W_0$ of bounded sequences in $\mathcal V_{\mathrm h}$ belong to $\mathcal V$ by density of $Q_{\mathrm h}$ and boundedness of $\tilde H$. The direct method for $\Phi$ on these subspaces gives convergence of minimum values and identifies the unique weak limit. Uniform convexity gives strong convergence: use the midpoint inequality for the sequence and its weak limit and weak lower semicontinuity at the midpoints. For any $\sigma_{\mathrm h}\in Q_{\mathrm h}$ the two equilibrium equations yield
\begin{equation}
    \beta_0\|q_{\mathrm h}-\sigma_{\mathrm h}\|_{L^{4/3}}\le \|D\psi(\nabla\lambda_{\mathrm h})-D\psi(\nabla\lambda)\|_{L^{4/3}}+\|\tilde H\|_{L^\infty}\|q-\sigma_{\mathrm h}\|_{L^{4/3}}.
\end{equation}
Approximation of $q$ and continuity of $D\psi$ prove strong pressure convergence, and the reconstruction formula gives strong stress convergence. These hypotheses are not established for the variable-coefficient finite element pair used in the computations. The general diagonal theorem concerns the ordinary deviation and the constrained kinematic objective; this separate conditional result supplies convergence of the pressure-augmented static block.

\section{Numerical experiments}\label{sec:numball}

The computations compare the constrained and unconstrained singleton kinematic problems and evaluate the pressure-augmented static block. The unconstrained kinematics coincide with Part~I for the same fixed deformation data. The ordinary CMO static block of Section~\ref{sec:fullFE} is evaluated with total-stress data $\tilde P=P_{\rm ex}$, whose zero-distance continuous solution is the exact stress, with the representative $\tilde P=P^0_{\rm ex}$ alone, and with the representative sampled on pressure grids of increasing resolution. The benchmark tests recovery of the omitted reaction by the pressure augmentation and compares it with direct pressure sampling for fixed representatives; it is not a comparison with independently sampled constitutive databases.

In both tests the data fields are smooth and obtained from a manufactured solution: a deformation $\varphi_{\rm ex}$ with $\det\nabla\varphi_{\rm ex}=1$ and a stress $P_{\rm ex}$ are prescribed, and the loads and boundary values are taken from them, $f=-\operatorname{div}P_{\rm ex}$, the traction $P_{\rm ex}\nu$ on $\Gamma_N$ and $g=\varphi_{\rm ex}$ on $\Gamma_D$, so that $(\varphi_{\rm ex},P_{\rm ex})\in\mathcal K\times\mathcal S$. The stress is derived from an objective, polyconvex energy of growth $6$, which differs from the distance $\psi$ of growth $4$, so that the data are not generated by the distance. The subscript ``${\rm ex}$'' refers to this state: the data $\tilde F$, $\tilde P$ and $\tilde H$ are built from it, with the prescribed additional reaction $-\bar q\cof F_{\rm ex}$ removed from the stress data, and the errors below are measured against it. In these tests the data are bounded and satisfy $\det\tilde F\ge1>0$ ($\det\tilde F=\det F_{\rm ex}=1$ in Test~1 and $\det\tilde F=(1+\tau_vb)^3\ge1$ in Test~2), so that $\tilde H=\cof\tilde F$ is invertible, as required in Section~\ref{sec:contdec}. By Lemma~\ref{lem:infsup} they satisfy the inf--sup condition of Proposition~\ref{prop:S}, and this is the sense of $q_{\rm ex}$ and of the errors of $q_{\mathrm h}$; in Test~2, $\tilde H=(1+\tau_vb)^2\cof F_{\rm ex}$ is a smooth positive multiple of a cofactor field, although $\tilde F$ itself is not a gradient, so Lemma~\ref{lem:infsup} applies with $\eta=(1+\tau_vb)^2$.

\subsection{The test problems}\label{sec:tests}

The two tests use the same twisting-column geometry, manufactured stress and loading construction. They differ in the supplied deformation gradients: the first uses compatible isochoric data, whereas the second introduces a controlled volumetric perturbation. This design separates discretization errors from the effect of inconsistent observations.

\subsubsection{Test~1: exact data}\label{sec:test1}

The first test provides a reference with an attainable incompressible deformation and with a pressure-augmented stress representative that resolves the manufactured total stress. It therefore tests consistency of the two separated reconstruction blocks.

\begin{figure}[ht]
\centering\figfont
\begin{minipage}[t]{0.49\linewidth}
\centering
\begin{tikzpicture}[>=Latex,scale=1.25,shift={(-1.075,-0.15)}]
\useasboundingbox (-3.2+1.075,-0.85+0.15) rectangle (3.2+1.075,6.55+0.15);
\coordinate (A) at (0,0);
\coordinate (B) at (1.6,0);
\coordinate (d) at (0.55,0.3);
\coordinate (A2) at ($(A)+(d)$);
\coordinate (B2) at ($(B)+(d)$);
\coordinate (At) at ($(A)+(0,5.2)$);
\coordinate (Bt) at ($(B)+(0,5.2)$);
\coordinate (A2t) at ($(A2)+(0,5.2)$);
\coordinate (B2t) at ($(B2)+(0,5.2)$);
\fill[black!60] (At)--(Bt)--(B2t)--(A2t)--cycle;
\fill[gray!22] (A)--(B)--(Bt)--(At)--cycle;
\fill[gray!30] (B)--(B2)--(B2t)--(Bt)--cycle;
\fill[black!60] (A)--(B)--(B2)--(A2)--cycle;
\draw (A)--(B)--(B2)--(B2t)--(A2t)--(At)--(A);
\draw (B)--(Bt)--(At);
\draw (Bt)--(B2t);
\draw[dotted] (A2)--(A2t);
\coordinate (O) at (A);
\foreach \v/\n/\p in {{1.0,0}/x_1/right, {0.70,0.38}/x_2/above right, {0,1.0}/x_3/above}{
  \draw[->,thick] (O)--++(\v) node[\p]{$\n$};
}
\fill (O) circle (1.2pt);
\coordinate (Ctop) at ($(At)!0.5!(B2t)$);
\coordinate (Cbottom) at ($(A)!0.5!(B)$);
\coordinate (Fcenter) at ($(B)!0.5!(B2t)$);
\draw[->] (Fcenter)--++(0.7,0) node[right]{$\nu$};
\node[below] at (1.075,-0.30+0.15) {$x_3=0$ ($\Gamma_D$, clamped)};
\draw[<->] ($(At)+(0,0.75)$) -- ($(Bt)+(0,0.75)$) node[midway,above]{$\ell$};
\draw[<->] ($(A)+(-0.55,0)$) -- ($(At)+(-0.55,0)$) node[midway,left]{$6\ell$};
\draw[dotted] ($(A)+(-0.6,0)$) -- ($(A)+(-0.02,0)$) ($(At)+(-0.6,0)$) -- ($(At)+(-0.02,0)$);
\draw[dotted] ($(At)+(0,0.1)$) -- ($(At)+(0,0.8)$) ($(Bt)+(0,0.1)$) -- ($(Bt)+(0,0.8)$);
\node[above] at (1.075,6.15+0.15) {$x_3=L$ ($\Gamma_D$, rotated by $\Theta$)};
\node[below right] at ($(Fcenter)+(0.35,-0.3)$) {$\Gamma_N$};
\end{tikzpicture}
\end{minipage}\hfill
\begin{minipage}[t]{0.49\linewidth}
\centering
\begin{tikzpicture}[>=Latex,scale=1.25]
\useasboundingbox (-3.2,-0.85) rectangle (3.2,6.55);
\def\Wh{0.8}
\def\Dx{0.275}
\def\Dy{0.15}
\def\Height{5.2}
\def\ThetaRad{2.6179938780}
\def\AQ{0.7853981634}
\def\ATh{2.3561944902}
\def\AFi{3.9269908170}
\def\ASe{5.4977871438}
\def\Rt{1.41421356}
\pgfmathsetmacro\bflx{\Rt*cos(\AFi r)*\Wh+\Rt*sin(\AFi r)*\Dx}
\pgfmathsetmacro\bfly{\Rt*sin(\AFi r)*\Dy}
\pgfmathsetmacro\bfrx{\Rt*cos(\ASe r)*\Wh+\Rt*sin(\ASe r)*\Dx}
\pgfmathsetmacro\bfry{\Rt*sin(\ASe r)*\Dy}
\pgfmathsetmacro\bbrx{\Rt*cos(\AQ r)*\Wh+\Rt*sin(\AQ r)*\Dx}
\pgfmathsetmacro\bbry{\Rt*sin(\AQ r)*\Dy}
\pgfmathsetmacro\bblx{\Rt*cos(\ATh r)*\Wh+\Rt*sin(\ATh r)*\Dx}
\pgfmathsetmacro\bbly{\Rt*sin(\ATh r)*\Dy}
\coordinate (BFL) at (\bflx,\bfly);
\coordinate (BFR) at (\bfrx,\bfry);
\coordinate (BBR) at (\bbrx,\bbry);
\coordinate (BBL) at (\bblx,\bbly);
\pgfmathsetmacro\tflA{\AFi+\ThetaRad}
\pgfmathsetmacro\tfrA{\ASe+\ThetaRad}
\pgfmathsetmacro\tbrA{\AQ+\ThetaRad}
\pgfmathsetmacro\tblA{\ATh+\ThetaRad}
\pgfmathsetmacro\tflx{\Rt*cos(\tflA r)*\Wh+\Rt*sin(\tflA r)*\Dx}
\pgfmathsetmacro\tfly{\Rt*sin(\tflA r)*\Dy+\Height}
\pgfmathsetmacro\tfrx{\Rt*cos(\tfrA r)*\Wh+\Rt*sin(\tfrA r)*\Dx}
\pgfmathsetmacro\tfry{\Rt*sin(\tfrA r)*\Dy+\Height}
\pgfmathsetmacro\tbrx{\Rt*cos(\tbrA r)*\Wh+\Rt*sin(\tbrA r)*\Dx}
\pgfmathsetmacro\tbry{\Rt*sin(\tbrA r)*\Dy+\Height}
\pgfmathsetmacro\tblx{\Rt*cos(\tblA r)*\Wh+\Rt*sin(\tblA r)*\Dx}
\pgfmathsetmacro\tbly{\Rt*sin(\tblA r)*\Dy+\Height}
\coordinate (TFL) at (\tflx,\tfly);
\coordinate (TFR) at (\tfrx,\tfry);
\coordinate (TBR) at (\tbrx,\tbry);
\coordinate (TBL) at (\tblx,\tbly);
\shade[shading=radial,inner color=black!70,outer color=gray!25] (BFL)--(BFR)--(BBR)--(BBL)--cycle;
\draw[gray] (BFL)--(BFR)--(BBR)--(BBL)--cycle;
\def\drawcorner#1#2{%
  \foreach \i in {1,...,12}{%
    \pgfmathsetmacro\tA{(\i-1)/12}%
    \pgfmathsetmacro\tB{\i/12}%
    \pgfmathsetmacro\angA{#1+\ThetaRad*\tA}%
    \pgfmathsetmacro\angB{#1+\ThetaRad*\tB}%
    \pgfmathsetmacro\xA{\Rt*cos(\angA r)*\Wh+\Rt*sin(\angA r)*\Dx}%
    \pgfmathsetmacro\yA{\Rt*sin(\angA r)*\Dy+\Height*\tA}%
    \pgfmathsetmacro\xB{\Rt*cos(\angB r)*\Wh+\Rt*sin(\angB r)*\Dx}%
    \pgfmathsetmacro\yB{\Rt*sin(\angB r)*\Dy+\Height*\tB}%
    \draw[#2] (\xA,\yA) -- (\xB,\yB);%
  }%
}
\drawcorner{\ATh}{dashed,gray}
\drawcorner{\AFi}{}
\drawcorner{\ASe}{}
\drawcorner{\AQ}{}
\draw[thick] (TFL)--(TFR)--(TBR)--(TBL)--cycle;
\def\drawslice#1#2{%
  \pgfmathsetmacro\ao{\AFi+\ThetaRad*#1}%
  \pgfmathsetmacro\at{\ASe+\ThetaRad*#1}%
  \pgfmathsetmacro\au{\AQ+\ThetaRad*#1}%
  \pgfmathsetmacro\av{\ATh+\ThetaRad*#1}%
  \pgfmathsetmacro\xo{\Rt*cos(\ao r)*\Wh+\Rt*sin(\ao r)*\Dx}%
  \pgfmathsetmacro\yo{\Rt*sin(\ao r)*\Dy+\Height*#1}%
  \pgfmathsetmacro\xt{\Rt*cos(\at r)*\Wh+\Rt*sin(\at r)*\Dx}%
  \pgfmathsetmacro\yt{\Rt*sin(\at r)*\Dy+\Height*#1}%
  \pgfmathsetmacro\xu{\Rt*cos(\au r)*\Wh+\Rt*sin(\au r)*\Dx}%
  \pgfmathsetmacro\yu{\Rt*sin(\au r)*\Dy+\Height*#1}%
  \pgfmathsetmacro\xv{\Rt*cos(\av r)*\Wh+\Rt*sin(\av r)*\Dx}%
  \pgfmathsetmacro\yv{\Rt*sin(\av r)*\Dy+\Height*#1}%
  \draw[#2] (\xo,\yo)--(\xt,\yt)--(\xu,\yu)--(\xv,\yv)--cycle;%
}
\coordinate (O) at (BFL);
\foreach \v/\n/\p in {{1.0,0}/x_1/right, {0.70,0.38}/x_2/above, {0,1.0}/x_3/above}{
  \draw[->,thick] (O)--++(\v) node[\p]{$\n$};
}
\fill (O) circle (1.2pt);
\node[below] at (0,-0.30) {$x_3=0$ (clamped base)};
\node[above] at (0,6.15) {$x_3=L$ (twisted tip)};
\node[right] at (1.45,{\Height*0.5}) {total twist $\Theta$};
\end{tikzpicture}
\end{minipage}
\caption{Twisting column of side $\ell$ and length $L=6\ell$ (not to scale): left:~reference configuration, clamped base, top rotated by $\Theta=2\pi$; right:~illustrative twist $\Theta=5\pi/6$.}
\label{fig:column}
\end{figure}
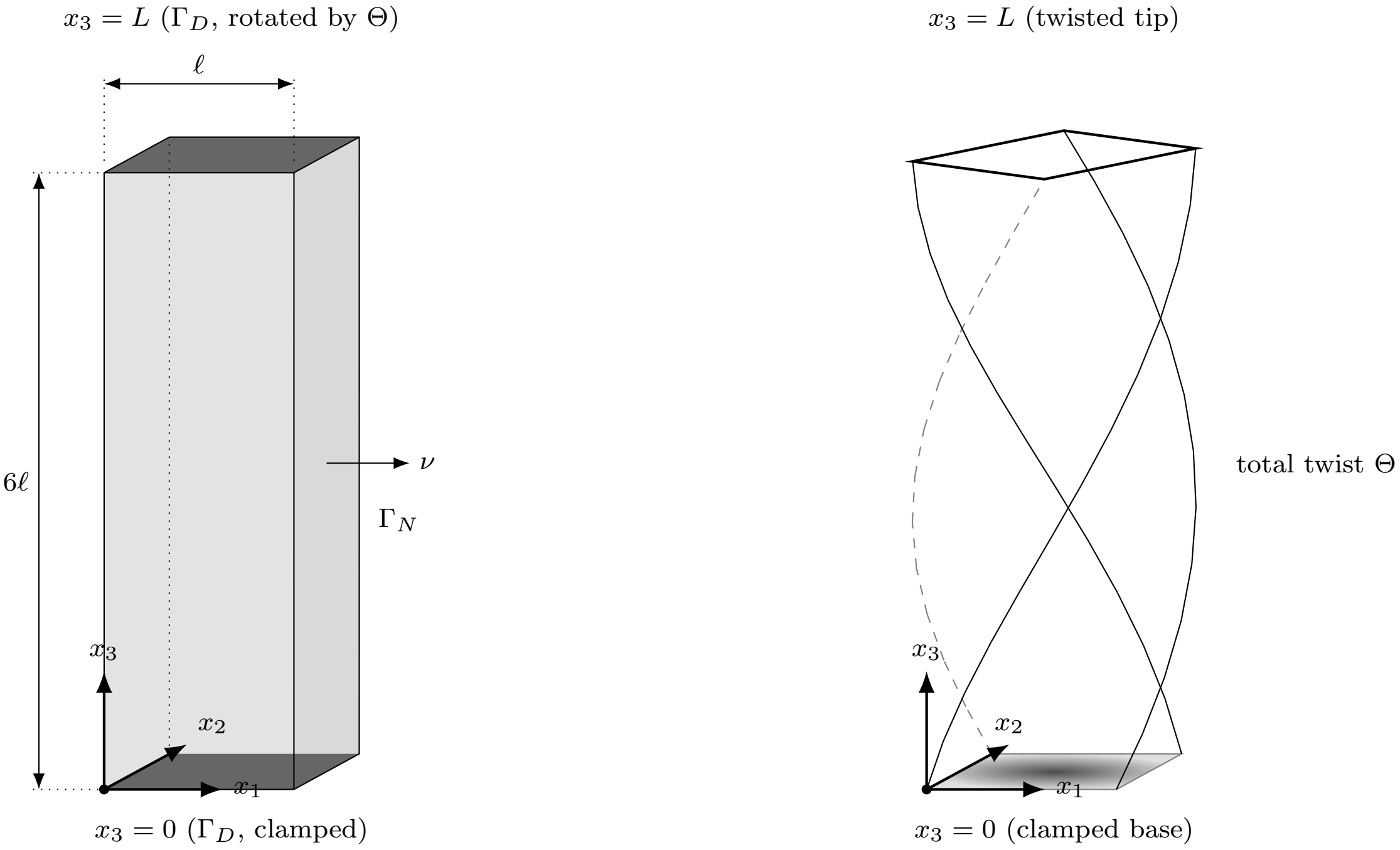

Twisting column (Figure~\ref{fig:column}; $\ell=1$, $\alpha=1$, $\kappa=10\alpha$, $\Omega=(0,\ell)^2\times(0,L)$, $L=6\ell$, total twist $2\pi$, mesh $N\times N\times6N$ cubes split into tetrahedra, $N=2,\dots,8$), $\varphi=\varphi_{\rm ex}$ on the end faces and the traction of the manufactured solution on the lateral faces; $\det F_{\rm ex}=1$. With $\bar x_1=x_1-\ell/2$, $\bar x_2=x_2-\ell/2$, $r^2=\bar x_1^2+\bar x_2^2$, $\omega=2\pi/L$, $\mathsf c=\cos\omega x_3$ and $\mathsf s=\sin\omega x_3$, each cross-section is rotated about the axis of the column by the angle $\omega x_3$,
\begin{equation}
    \begin{gathered}
        \varphi_{\rm ex}=\begin{pmatrix}\ell/2+\mathsf c\,\bar x_1-\mathsf s\,\bar x_2\\ \ell/2+\mathsf s\,\bar x_1+\mathsf c\,\bar x_2\\ x_3\end{pmatrix},\\
        F_{\rm ex}=\begin{pmatrix}\mathsf c&-\mathsf s&-\omega(\mathsf s\,\bar x_1+\mathsf c\,\bar x_2)\\ \mathsf s&\mathsf c&\omega(\mathsf c\,\bar x_1-\mathsf s\,\bar x_2)\\ 0&0&1\end{pmatrix},\quad
        \cof F_{\rm ex}=\begin{pmatrix}\mathsf c&-\mathsf s&0\\ \mathsf s&\mathsf c&0\\ \omega\bar x_2&-\omega\bar x_1&1\end{pmatrix},
    \end{gathered}
\end{equation}
so that $\det F_{\rm ex}=1$ and $|F_{\rm ex}|^2=3+\omega^2r^2$. The stress without the pressure term is that of the energy
\begin{equation}
    W_6(F)=\alpha\Big(\frac12|F|^2+\frac{a_4}4|F|^4+\frac{a_6}6|F|^6\Big)+\frac{\alpha\mu}2\Big(\det F-1-\frac{1+3a_4+9a_6}{\mu}\Big)^2,\quad a_4=1,\quad a_6=4,\quad \mu>0,
\end{equation}
which is objective, polyconvex and stress free at $F=I$, with $\alpha$ a stress; on isochoric deformations the last term contributes only the constant $\chi_1=-\alpha(1+3a_4+9a_6)$, and $\mu$ drops out. Then
\begin{equation}
    P^0_{\rm ex}=DW_6(F_{\rm ex})=\chi\,F_{\rm ex}+\chi_1\cof F_{\rm ex},\quad \chi=\alpha\big(1+a_4|F_{\rm ex}|^2+a_6|F_{\rm ex}|^4\big),
\end{equation}
and, since the rows of $\cof F_{\rm ex}$ are divergence free and $\chi$ depends only on $r$,
\begin{equation}
    f^0=-\operatorname{div}P^0_{\rm ex}=\alpha\omega^2\big(1+a_4(1+\omega^2r^2)+a_6(3+\omega^2r^2)(\omega^2r^2-1)\big)\begin{pmatrix}\mathsf c\,\bar x_1-\mathsf s\,\bar x_2\\ \mathsf s\,\bar x_1+\mathsf c\,\bar x_2\\ 0\end{pmatrix}.
\end{equation}
The distance stiffness $\kappa=10\alpha$ is of the order of the ratio of stress to strain of these data. The stress carries a reaction pressure varying nonlinearly in space,
\begin{equation}\label{eq:qbar}
    P_{\rm ex}=P^0_{\rm ex}-\bar q\cof F_{\rm ex},\quad \bar q=-\alpha\big(1+\sin(2\pi x_3/L)\cos(\pi x_1/\ell)\big),\quad q_{\rm ex}=\bar q,
\end{equation}
with the body force $f=f^0+\cof F_{\rm ex}\nabla \bar q$, where $f^0$ is the body force above and the second term is that of the volumetric stress, so that $f=-\operatorname{div}P_{\rm ex}$. The pressure is added to give the exact stress a pressure component $-\bar q\cof F_{\rm ex}$: the stress $P_{\rm ex}$ equilibrates the loads, which carry the corresponding term, while the data stress $\tilde P=P_{\rm ex}+\bar q\cof F_{\rm ex}$ does not contain it, so that the stress block has to recover it. Without the pressure term ($\bar q=0$) the exact pressure vanishes and the loads balance the data stress exactly, so the stress problem returns the data: $\|P_{\mathrm h}-P_{\rm ex}\|_{L^{4/3}}$ and $\|q_{\mathrm h}-q_{\rm ex}\|_{L^{4/3}}$ are $9.3\cdot10^{-6}$ and $2.5\cdot10^{-6}$ at $N=2$ and $1.5\cdot10^{-9}$ and $2.0\cdot10^{-10}$ at $N=8$, at the level of the quadrature, and the recovery of the pressure is not tested. A constant pressure would be a weaker test: $\operatorname{div}(\bar q\cof F_{\rm ex})=\cof F_{\rm ex}\nabla \bar q$ vanishes for constant $\bar q$, so it exerts no body force and enters the loads only through the traction $-\bar q\cof F_{\rm ex}\nu$ on $\Gamma_N$. A varying $\bar q$ gives a nonzero, nonconstant $q_{\rm ex}=\bar q$, loads that depend on it, and data that do not contain it, so the stress problem has to recover it from equilibrium. The kinematic block does not depend on the loads: its results are the same as for $\bar q=0$ in every printed digit. For exact data the stress block does not depend on the material law either: since $(\varphi_{\rm ex},P_{\rm ex})$ is in equilibrium, the effective load $\mathscr R-\int_\Omega\tilde P:\nabla(\cdot)\,\mathrm{d}x$ of Proposition~\ref{prop:S} is the work of the pressure term $-\bar q\cof F_{\rm ex}$ alone, and $P^0_{\rm ex}$ enters the separated method only through the quadrature. The data are those of the exact solution, with the prescribed reaction removed: $\tilde F=F_{\rm ex}$, $\tilde P=P_{\rm ex}+\bar q\cof F_{\rm ex}$, $\tilde H=\cof F_{\rm ex}$. The supplied stress is not in general orthogonal to the cofactor: $\tilde P:\cof F_{\rm ex}=3\chi+\chi_1|\cof F_{\rm ex}|^2$. Thus $q_{\rm ex}=\bar q$ is the pressure relative to the data, not the entire hydrostatic component of the Cauchy stress. The distance weight is $\gamma=1$ and the quadrature degree $6$. The errors of the unknowns are measured in the norms of their spaces: $W^{1,4}$ for $\varphi_{\mathrm h}$ (reported as the $L^4$ norms of $\varphi_{\mathrm h}-\varphi_{\rm ex}$ and of its gradient) and $L^{4/3}$ for $P_{\mathrm h}$ and $q_{\mathrm h}$. The incompressibility residual is measured in $L^{4/3}$. The discrete multipliers $\pi_{\mathrm h}$ and $\lambda_{\mathrm h}$ are unknowns of the discrete systems, solved for together with $\varphi_{\mathrm h}$ and $q_{\mathrm h}$, but not unknowns of the problem: they are auxiliary variables used to compute $\varphi_{\mathrm h}$ and $P_{\mathrm h}$. For exact data zero multipliers are consistent with the continuous solution ($\pi=0$ because $J_K(\varphi_{\rm ex})=0$, and $\lambda=0$ because the stress mismatch of the exact solution is zero), so the norms of $\pi_{\mathrm h}$ in $L^1$ and of $\nabla\lambda_{\mathrm h}$ in $L^4$ are reported as a consistency check, as errors against zero.

\subsubsection{Test~2: deformation data violating incompressibility}\label{sec:test2}

The second test retains the manufactured target and loads but perturbs the deformation observations volumetrically. The resulting discrepancy is no longer attributable to spatial approximation alone, making this test particularly useful for assessing explicit constraint enforcement.

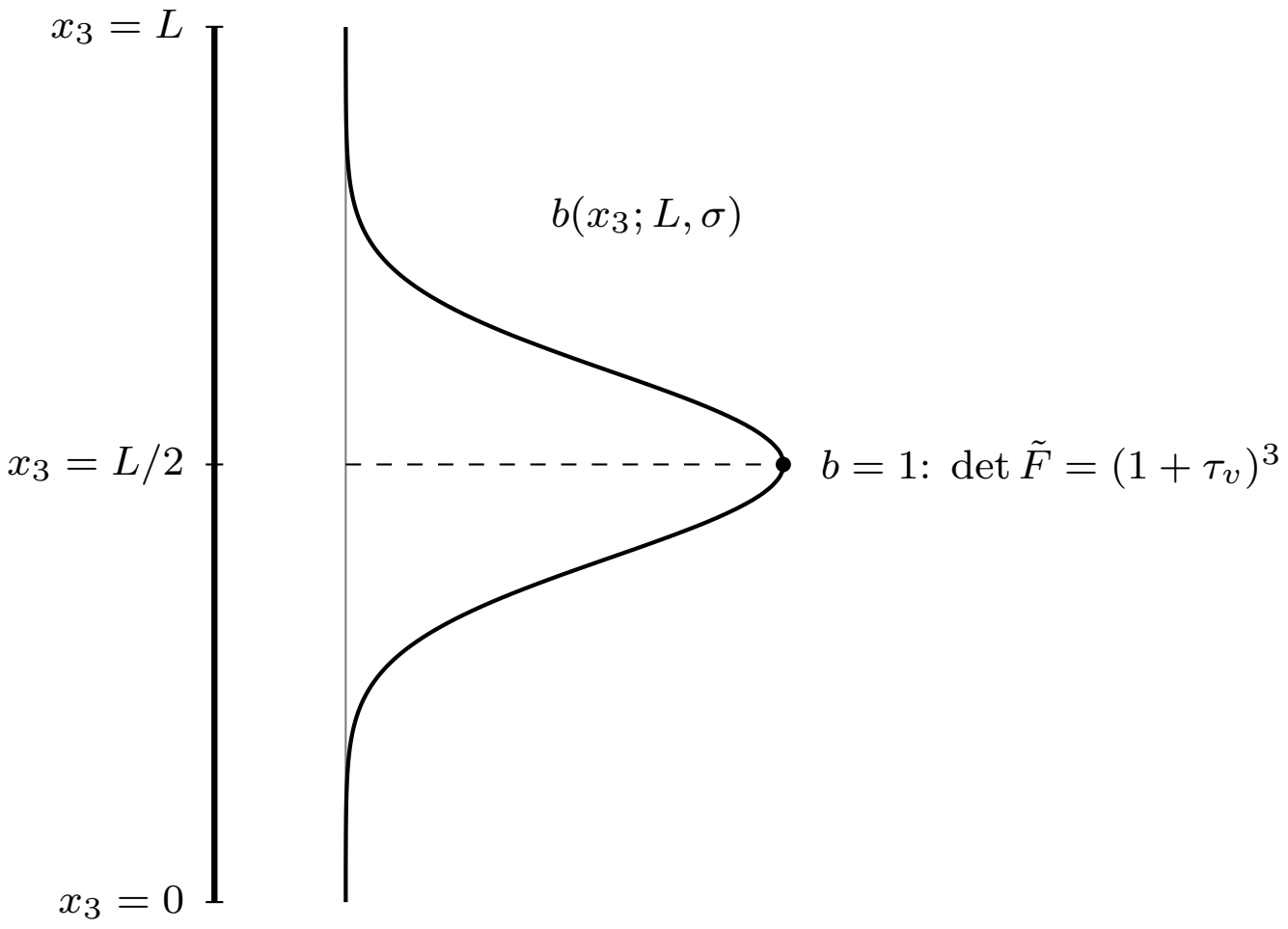
\begin{figure}[ht]
\centering\figfont
\begin{tikzpicture}[>=Latex]
\draw[very thick] (0,0)--(0,6);
\foreach \y/\lbl in {0/{$x_3=0$},3/{$x_3=L/2$},6/{$x_3=L$}}{
  \draw (-0.06,\y)--(0.06,\y);
  \node[left] at (-0.1,\y) {\lbl};
}
\draw[gray,thin] (0.9,0)--(0.9,6);
\draw[thick,domain=0:6,samples=100,smooth,variable=\y]
  plot ({0.9+3*exp(-((\y/6-0.5)^2)/0.0225)},{\y});
\node[anchor=west] at (2.2,4.7) {$b(x_3;L,\sigma)$};
\draw[dashed] (0.9,3)--(3.9,3);
\fill (3.9,3) circle (1.5pt);
\node[anchor=west] at (4.05,3) {$b=1$: $\det\tilde F=(1+\tau_v)^3$};
\end{tikzpicture}
\caption{Test~2: the bump $b(x_3)$ (plotted sideways) scales the deformation data, $\tilde F=(1+\tau_vb)F_{\rm ex}$, so that $\det\tilde F=(1+\tau_vb)^3$ departs from $1$ near mid-height.}
\label{fig:bump}
\end{figure}

The deformation data are given a localized volumetric perturbation (Figure~\ref{fig:bump}),
\begin{equation}
    \tilde F=(1+\tau_v b)\,F_{\rm ex},\quad b=\exp\!\big(-(x_3/L-\tfrac12)^2/\sigma^2\big),\quad \tau_v=0.1,\ \sigma=0.15,
\end{equation}
so that $\det\tilde F=(1+\tau_vb)^3$ reaches $1.331$ at mid-height and $\|\det\tilde F-1\|_{L^{4/3}}=0.412$. The direction of the pressure term is that of the data, $\tilde H=\cof\tilde F=(1+\tau_vb)^2\cof F_{\rm ex}$, and the stress data are the exact stress with the prescribed additional reaction removed, $\tilde P=P_{\rm ex}+\bar q\cof F_{\rm ex}$, as in Test~1. Then $P_{\rm ex}=\tilde P-q_{\rm ex}\tilde H$ with $q_{\rm ex}=\bar q/(1+\tau_vb)^2$: the exact stress differs from the data stress only by a pressure term along $\tilde H$, so the stress block of the separated method has an exact solution, while the kinematic block has a positive minimum deviation because the gradient data violate incompressibility on a set of positive measure. The minimizer of the distance to the perturbed deformation data need not be $\varphi_{\rm ex}$; $\varphi_{\rm ex}$ is admissible, and the distance to it measures how close the incompressible minimizer stays to the exact incompressible deformation. Everything else is as in Test~1. The constrained problem (K$_{\mathrm h}$) is compared with the same problem without the constraint.

\subsection{Results for the pressure-augmented problem}\label{sec:resdec}

We report first the reconstructions for the exact and perturbed deformation data, including the unconstrained kinematic reference, and then compare the two discrete strategies for enforcing the determinant constraint. The static results of this subsection concern the pressure-augmented block.

\subsubsection{Test~1}\label{sec:resdec1}

\begin{figure}[ht]
\centering
\includegraphics[width=\textwidth]{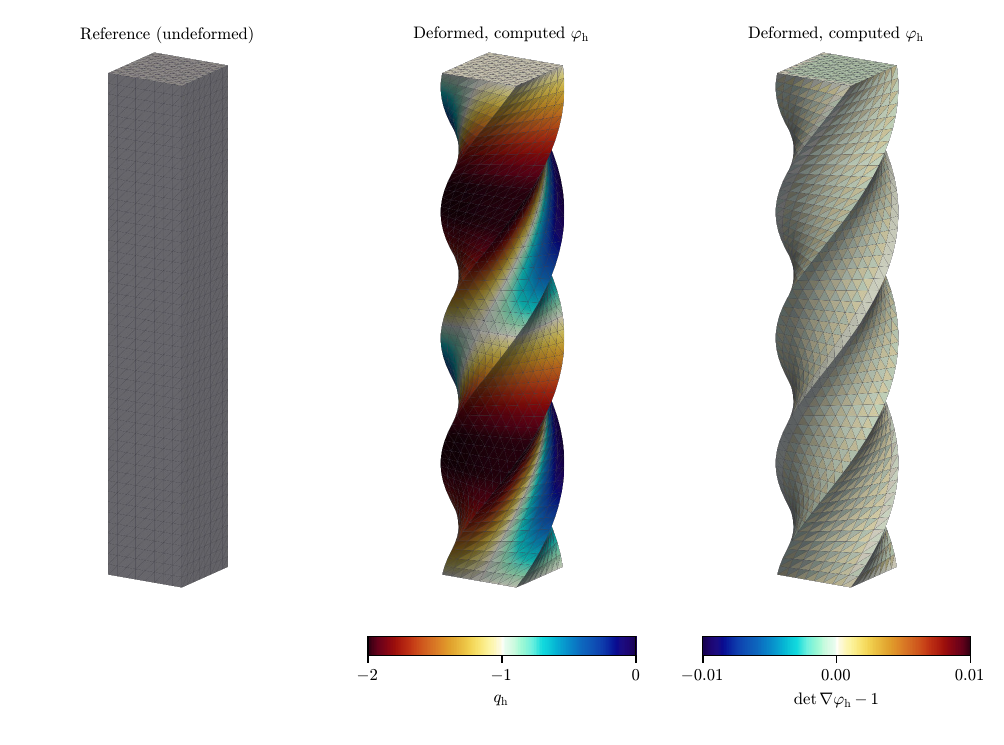}
\caption{Test~1, $N=8$: reference mesh (left) and mesh warped by $\varphi_{\mathrm h}-x$, colored by $q_{\mathrm h}$ (center) and by $\det\nabla\varphi_{\mathrm h}-1$ (right; cell means).}\label{fig:states1}
\end{figure}

\begin{figure}[ht]
\centering
\includegraphics[width=\textwidth]{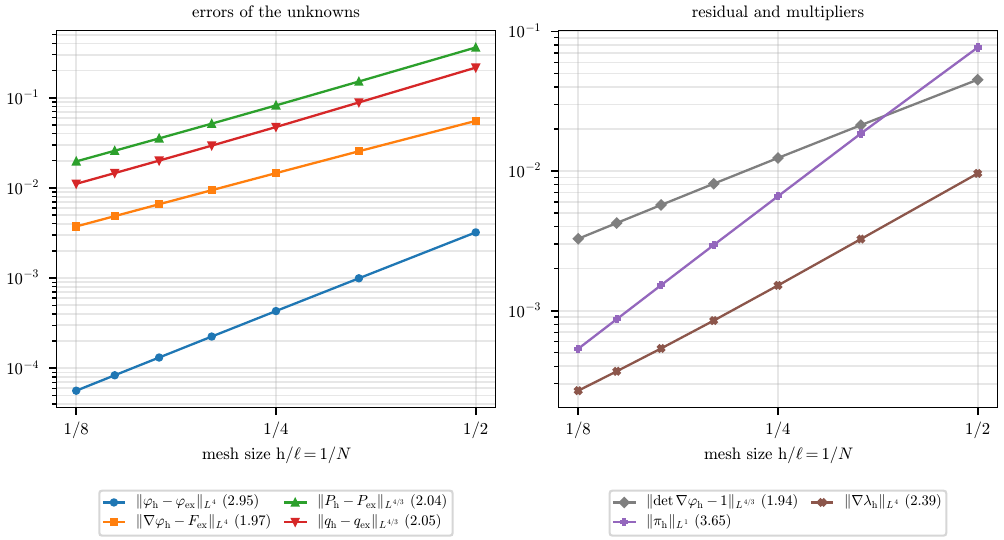}
\caption{Test~1 (Table~\ref{tab:ball}) against $\mathrm h/\ell=1/N$; legends give the rates between $N=7$ and $8$. Left: errors of $\varphi_{\mathrm h}$, $P_{\mathrm h}$, $q_{\mathrm h}$. Right: incompressibility residual and multipliers.}\label{fig:ball}
\end{figure}

For the data of Section~\ref{sec:test1}, Figure~\ref{fig:states1} shows the computed state at $N=8$: the warped mesh reproduces the full turn of the twist, $q_{\mathrm h}$ shows the nonlinear reaction pressure, and $\det\nabla\varphi_{\mathrm h}-1$ is small everywhere on the color scale $\pm10^{-2}$. Over seven meshes the unknowns converge in the norms of their spaces at stable rates, of third order for $\varphi_{\mathrm h}$ in $L^4$ and of second order for its gradient, for the stress and for the pressure, and the incompressibility residual converges at second order as well (Table~\ref{tab:ball}, Figure~\ref{fig:ball}); the residual is the part of $\det\nabla\varphi_{\mathrm h}-1$ that the $\mathrm{CG}_1$ multiplier does not see, and $P_{\mathrm h}$ is obtained from the data and the discrete multiplier $\lambda_{\mathrm h}$, so its error is governed by $q_{\mathrm h}$ and $\nabla\lambda_{\mathrm h}$. The nonlinear additional reaction pressure is recovered from the supplied representative. Without the constraint (Table~\ref{tab:free1}) the kinematic block has errors against the same exact solution that agree with the constrained ones to within a few percent on the coarsest mesh and more closely under refinement: the data are the exact solution, which is compatible and incompressible, so the constraint is consistent with them and neither improves nor degrades the fit, and it matters only when the data are not incompressible. The discrete multipliers tend to zero, consistent with the zero multipliers of the exact solution, and the multiplier of the constraint decreases under refinement and stays below $0.4$, so the computed solutions are stationary points of the $\ell^1$ penalty $\mathcal F_{\mathrm h}$ for every $\rho\ge0.4$. Newton's method needs two to three iterations for each block.

\begin{table}[ht]
\centering
\footnotesize\setlength{\tabcolsep}{2.5pt}
\resizebox{\textwidth}{!}{%
\begin{tabular}{r|cccc|c|cc|c}
 & \multicolumn{4}{c|}{unknowns} & residual & \multicolumn{2}{c|}{discrete multipliers} & \\
$N$ & $\|\varphi_{\mathrm h}-\varphi_{\rm ex}\|_{L^4}$ & $\|\nabla\varphi_{\mathrm h}-F_{\rm ex}\|_{L^4}$ & $\|P_{\mathrm h}-P_{\rm ex}\|_{L^{4/3}}$ & $\|q_{\mathrm h}-q_{\rm ex}\|_{L^{4/3}}$ & $\|\det\nabla\varphi_{\mathrm h}-1\|_{L^{4/3}}$ & $\|\pi_{\mathrm h}\|_{L^1}$ & $\|\nabla\lambda_{\mathrm h}\|_{L^4}$ & Newton\\\hline
2 & $3.22\cdot10^{-3}$ & $5.54\cdot10^{-2}$ & $3.61\cdot10^{-1}$ & $2.16\cdot10^{-1}$ & $4.51\cdot10^{-2}$ & $7.67\cdot10^{-2}$ & $9.61\cdot10^{-3}$ & 3/2\\
3 & $9.95\cdot10^{-4}$ & $2.55\cdot10^{-2}$ & $1.52\cdot10^{-1}$ & $8.87\cdot10^{-2}$ & $2.13\cdot10^{-2}$ & $1.86\cdot10^{-2}$ & $3.26\cdot10^{-3}$ & 3/2\\
4 & $4.31\cdot10^{-4}$ & $1.46\cdot10^{-2}$ & $8.23\cdot10^{-2}$ & $4.74\cdot10^{-2}$ & $1.24\cdot10^{-2}$ & $6.60\cdot10^{-3}$ & $1.52\cdot10^{-3}$ & 2/2\\
5 & $2.25\cdot10^{-4}$ & $9.43\cdot10^{-3}$ & $5.16\cdot10^{-2}$ & $2.94\cdot10^{-2}$ & $8.11\cdot10^{-3}$ & $2.95\cdot10^{-3}$ & $8.49\cdot10^{-4}$ & 2/2\\
6 & $1.32\cdot10^{-4}$ & $6.59\cdot10^{-3}$ & $3.54\cdot10^{-2}$ & $2.01\cdot10^{-2}$ & $5.71\cdot10^{-3}$ & $1.52\cdot10^{-3}$ & $5.36\cdot10^{-4}$ & 2/2\\
7 & $8.36\cdot10^{-5}$ & $4.87\cdot10^{-3}$ & $2.58\cdot10^{-2}$ & $1.46\cdot10^{-2}$ & $4.24\cdot10^{-3}$ & $8.68\cdot10^{-4}$ & $3.68\cdot10^{-4}$ & 2/2\\
8 & $5.64\cdot10^{-5}$ & $3.74\cdot10^{-3}$ & $1.97\cdot10^{-2}$ & $1.11\cdot10^{-2}$ & $3.27\cdot10^{-3}$ & $5.34\cdot10^{-4}$ & $2.67\cdot10^{-4}$ & 2/2\\\hline
rate $7\to8$ & 2.95 & 1.97 & 2.04 & 2.05 & 1.94 & 3.65 & 2.39 & \\
\end{tabular}}
\caption{Test~1: errors of the unknowns, incompressibility residual and discrete multipliers (exact value $0$); Newton iterations for (K$_{\mathrm h}$)/(S$_{\mathrm h}$).}\label{tab:ball}
\end{table}

\begin{table}[ht]
\centering\footnotesize\setlength{\tabcolsep}{3pt}
\begin{tabular}{r|ccc|ccc}
 & \multicolumn{3}{c|}{with the constraint} & \multicolumn{3}{c}{without the constraint}\\
$N$ & $\|\varphi_{\mathrm h}-\varphi_{\rm ex}\|_{L^4}$ & $\|\nabla\varphi_{\mathrm h}-F_{\rm ex}\|_{L^4}$ & $\|\det\nabla\varphi_{\mathrm h}-1\|_{L^{4/3}}$ & $\|\varphi_{\mathrm h}-\varphi_{\rm ex}\|_{L^4}$ & $\|\nabla\varphi_{\mathrm h}-F_{\rm ex}\|_{L^4}$ & $\|\det\nabla\varphi_{\mathrm h}-1\|_{L^{4/3}}$\\\hline
2 & $3.22\cdot10^{-3}$ & $5.54\cdot10^{-2}$ & $4.51\cdot10^{-2}$ & $3.09\cdot10^{-3}$ & $5.50\cdot10^{-2}$ & $4.66\cdot10^{-2}$\\
3 & $9.95\cdot10^{-4}$ & $2.55\cdot10^{-2}$ & $2.13\cdot10^{-2}$ & $9.75\cdot10^{-4}$ & $2.54\cdot10^{-2}$ & $2.16\cdot10^{-2}$\\
4 & $4.31\cdot10^{-4}$ & $1.46\cdot10^{-2}$ & $1.24\cdot10^{-2}$ & $4.26\cdot10^{-4}$ & $1.46\cdot10^{-2}$ & $1.25\cdot10^{-2}$\\
5 & $2.25\cdot10^{-4}$ & $9.43\cdot10^{-3}$ & $8.11\cdot10^{-3}$ & $2.23\cdot10^{-4}$ & $9.42\cdot10^{-3}$ & $8.16\cdot10^{-3}$\\
6 & $1.32\cdot10^{-4}$ & $6.59\cdot10^{-3}$ & $5.71\cdot10^{-3}$ & $1.31\cdot10^{-4}$ & $6.59\cdot10^{-3}$ & $5.74\cdot10^{-3}$\\
7 & $8.36\cdot10^{-5}$ & $4.87\cdot10^{-3}$ & $4.24\cdot10^{-3}$ & $8.31\cdot10^{-5}$ & $4.86\cdot10^{-3}$ & $4.25\cdot10^{-3}$\\
8 & $5.64\cdot10^{-5}$ & $3.74\cdot10^{-3}$ & $3.27\cdot10^{-3}$ & $5.61\cdot10^{-5}$ & $3.74\cdot10^{-3}$ & $3.28\cdot10^{-3}$\\
\end{tabular}
\caption{Test~1, kinematic block against the manufactured solution with the constraint (variant A) and without it. The stress block does not depend on this choice.}\label{tab:free1}
\end{table}

\subsubsection{Test~2}\label{sec:resdec2}

\begin{figure}[ht]
\centering
\includegraphics[width=\textwidth]{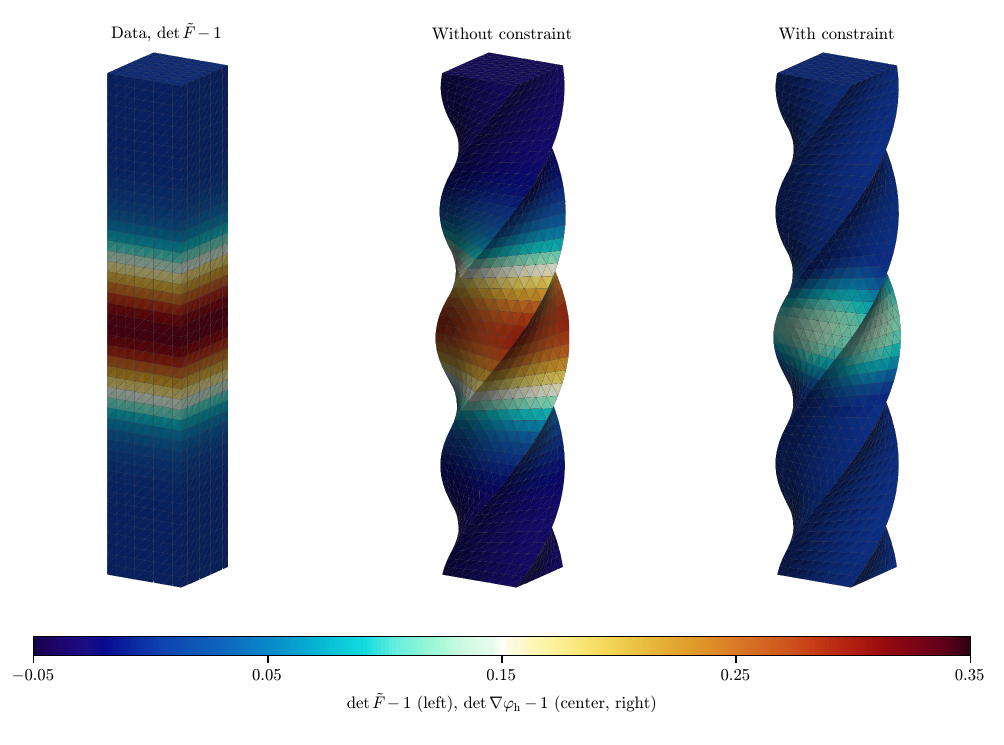}
\caption{Test~2, $N=8$, one color scale: $\det\tilde F-1$ (left) and $\det\nabla\varphi_{\mathrm h}-1$ (cell means) on the warped mesh, without (center) and with (right) the constraint.}\label{fig:states2}
\end{figure}

\begin{figure}[ht]
\centering
\includegraphics[width=\textwidth]{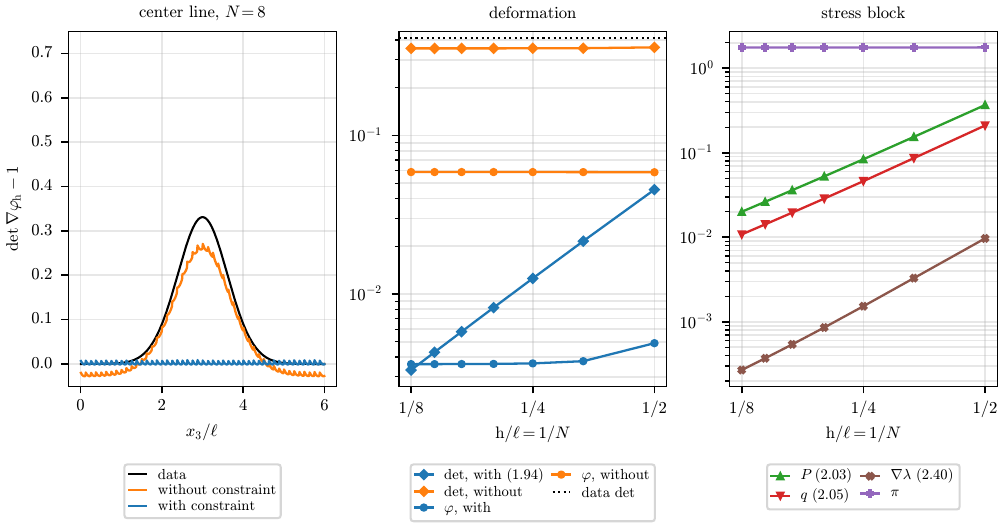}
\caption{Test~2: $\det\nabla\varphi_{\mathrm h}-1$ on the center line at $N=8$ (left), residual and distance to $\varphi_{\rm ex}$ (center), stress block (right).}\label{fig:vol}
\end{figure}

For the data of Section~\ref{sec:test2}, Figure~\ref{fig:states2} shows the effect of the constraint at $N=8$: the volume change injected in the data (left) is carried almost unchanged into the solution without the constraint (center), and it is removed by the constraint (right). With the constraint the incompressibility residual decreases at the rates of Test~1, while without it the residual retains on every mesh most of the violation present in the data (Table~\ref{tab:vol}). Along the center line at $N=8$ (Figure~\ref{fig:vol}) the unconstrained solution follows the injected bump to about $80$~percent of its height and falls below zero away from it, while the constrained solution stays within about one percent; the remaining element-scale ripple is the part of the cubic $\det\nabla\varphi_{\mathrm h}$ that the $\mathrm{CG}_1$ multiplier does not see, and it decreases with $\mathrm h$. In the range computed the constrained solution approaches a deformation an order of magnitude closer to $\varphi_{\rm ex}$ than the unconstrained one, and closer in the gradient as well, although the limits are not zero, since the data are not those of $\varphi_{\rm ex}$. No exact solution is available for {\rm(K)}, so convergence is measured by self-convergence against $N=8$ and not against an exact solution: the distance $J_K(\varphi_{\mathrm h})$ settles, its difference from the value at $N=8$ falling by more than two orders of magnitude up to $N=7$, and the constraint raises the distance above its unconstrained value, the price of incompressibility. The discrete multiplier is now active and its norm settles at a nonzero value, no continuous multiplier being claimed; its convergence is observed in $L^1$ and in the maximum norm only, and no theory is claimed for it. The largest nodal multiplier is nearly independent of the mesh in the range computed (between $1.15$ and $1.20$), so the computed solutions are stationary points of the $\ell^1$ penalty $\mathcal F_{\mathrm h}$ for every $\rho\ge1.21$. Because the perturbation is volumetric, the direction of the pressure term is unchanged, so the limiting augmented stress is unaffected and the stress and the relative pressure are recovered at the observed rates of Test~1. Again Newton's method needs a few iterations for each block. The test uses a single perturbation, of one shape and amplitude, with data that are not compatible, $\tilde F$ not being a gradient and $\det\tilde F$ differing from $1$.

\begin{table}[ht]
\centering
\footnotesize\setlength{\tabcolsep}{2.2pt}
\resizebox{\textwidth}{!}{%
\begin{tabular}{r|cc|cc|cc|cc|cc|c}
 & \multicolumn{2}{c|}{$\|\det\nabla\varphi_{\mathrm h}-1\|_{L^{4/3}}$} & \multicolumn{2}{c|}{$\|\varphi_{\mathrm h}-\varphi_{\rm ex}\|_{L^4}$} & \multicolumn{2}{c|}{$\|\nabla\varphi_{\mathrm h}-F_{\rm ex}\|_{L^4}$} & & & & & \\
$N$ & constrained & unconstrained & constrained & unconstrained & constrained & unconstrained & $J_K(\varphi_{\mathrm h})$ & $\|\pi_{\mathrm h}\|_{L^1}$ & $\|P_{\mathrm h}-P_{\rm ex}\|_{L^{4/3}}$ & $\|q_{\mathrm h}-q_{\rm ex}\|_{L^{4/3}}$ & Newton\\\hline
2 & $4.55\cdot10^{-2}$ & $3.60\cdot10^{-1}$ & $4.89\cdot10^{-3}$ & $5.86\cdot10^{-2}$ & $5.69\cdot10^{-2}$ & $1.51\cdot10^{-1}$ & $2.03\cdot10^{-1}$ & $1.76$ & $3.66\cdot10^{-1}$ & $2.10\cdot10^{-1}$ & 5/2\\
3 & $2.15\cdot10^{-2}$ & $3.55\cdot10^{-1}$ & $3.77\cdot10^{-3}$ & $5.87\cdot10^{-2}$ & $3.05\cdot10^{-2}$ & $1.46\cdot10^{-1}$ & $1.84\cdot10^{-1}$ & $1.75$ & $1.54\cdot10^{-1}$ & $8.63\cdot10^{-2}$ & 5/2\\
4 & $1.25\cdot10^{-2}$ & $3.55\cdot10^{-1}$ & $3.65\cdot10^{-3}$ & $5.87\cdot10^{-2}$ & $2.50\cdot10^{-2}$ & $1.45\cdot10^{-1}$ & $1.81\cdot10^{-1}$ & $1.76$ & $8.36\cdot10^{-2}$ & $4.61\cdot10^{-2}$ & 5/2\\
5 & $8.20\cdot10^{-3}$ & $3.54\cdot10^{-1}$ & $3.62\cdot10^{-3}$ & $5.88\cdot10^{-2}$ & $2.40\cdot10^{-2}$ & $1.45\cdot10^{-1}$ & $1.80\cdot10^{-1}$ & $1.76$ & $5.25\cdot10^{-2}$ & $2.87\cdot10^{-2}$ & 6/2\\
6 & $5.78\cdot10^{-3}$ & $3.54\cdot10^{-1}$ & $3.61\cdot10^{-3}$ & $5.88\cdot10^{-2}$ & $2.38\cdot10^{-2}$ & $1.45\cdot10^{-1}$ & $1.79\cdot10^{-1}$ & $1.76$ & $3.60\cdot10^{-2}$ & $1.96\cdot10^{-2}$ & 6/2\\
7 & $4.29\cdot10^{-3}$ & $3.54\cdot10^{-1}$ & $3.61\cdot10^{-3}$ & $5.88\cdot10^{-2}$ & $2.38\cdot10^{-2}$ & $1.45\cdot10^{-1}$ & $1.79\cdot10^{-1}$ & $1.76$ & $2.63\cdot10^{-2}$ & $1.42\cdot10^{-2}$ & 6/2\\
8 & $3.31\cdot10^{-3}$ & $3.54\cdot10^{-1}$ & $3.61\cdot10^{-3}$ & $5.88\cdot10^{-2}$ & $2.38\cdot10^{-2}$ & $1.45\cdot10^{-1}$ & $1.79\cdot10^{-1}$ & $1.76$ & $2.00\cdot10^{-2}$ & $1.08\cdot10^{-2}$ & 6/2\\
\end{tabular}}
\caption{Test~2: (K$_{\mathrm h}$) with and without the constraint; $J_K$ and $\pi_{\mathrm h}$ of the constrained problem; Newton iterations for (K$_{\mathrm h}$)/(S$_{\mathrm h}$).}\label{tab:vol}
\end{table}

\subsubsection{Variants A and B}\label{sec:cmpAB}

\begin{figure}[ht]
\centering
\includegraphics[width=\textwidth]{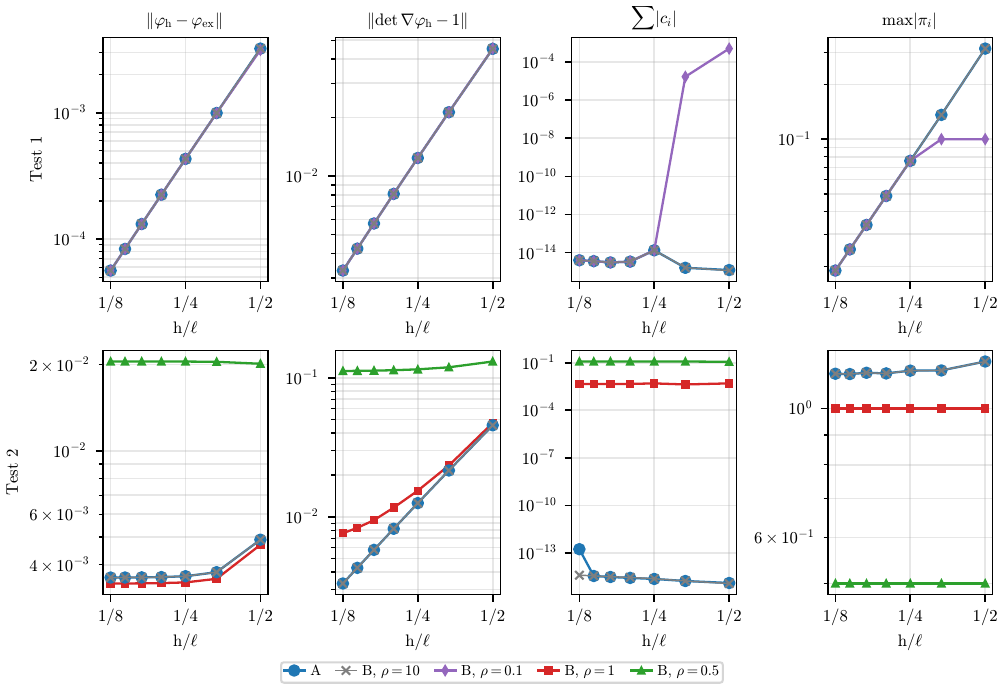}
\caption{Variants A and B against $\mathrm h/\ell=1/N$ (top: Test~1, bottom: Test~2); B with $\rho=10$ lies on A.}\label{fig:cmp}
\end{figure}

\begin{figure}[ht]
\centering
\includegraphics[width=\textwidth]{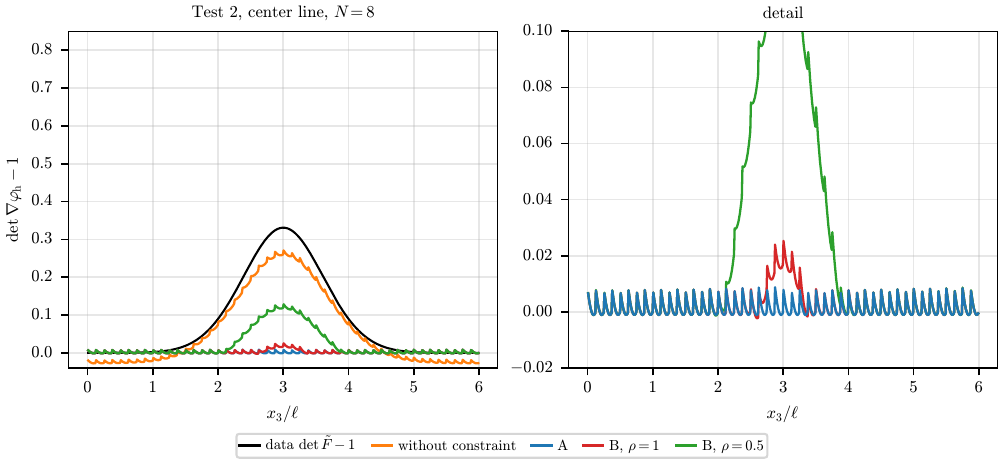}
\caption{Test~2, $N=8$: $\det\nabla\varphi_{\mathrm h}-1$ along the center line for variants A and B, without the constraint, and the data. Right: detail.}\label{fig:cmpprofile}
\end{figure}

Both variants were computed on Tests~1 and~2 for $N=2,\dots,8$, with the same data, meshes and norms. Variant B was run with $\rho=10$, a bound larger than every multiplier found, and with smaller bounds that act on part of the nodes: $\rho=0.1$ in Test~1 and $\rho=1$, $0.5$ in Test~2 (Tables~\ref{tab:cmp1}, \ref{tab:cmp2a} and~\ref{tab:cmp2b}, Figures~\ref{fig:cmp} and~\ref{fig:cmpprofile}). All variational inequalities converged with the constraint rows scaled by $\kappa$; without this scaling the solve for $\rho=1$ and $N=4$ in Test~2 did not converge. With $\rho=10$ no node is saturated in either test, the nodal constraint violation is at round-off, and every quantity agrees with that of variant A in the printed digits, so B is then A. The largest discrete multiplier of A decreases with the mesh in Test~1 but is nearly independent of it in Test~2, and this is what makes the two tests behave differently under a smaller bound. In Test~1 the bound acts only on the two coarsest meshes, where a few nodes saturate, the nodal violation rises above round-off and the errors change by a few percent; from $N=4$ the multiplier is below $\rho$ and B coincides with A. In Test~2 a bound below the multiplier gives a different limit: with $\rho=1$ a fixed fraction of the nodes is saturated on every mesh, the nodal violation stops decreasing, and the incompressibility residual is larger than for A, its rate between the last two meshes collapsing; with $\rho=0.5$ the saturated fraction is larger still, the residual stagnates and the deformation error is several times that of A. In both cases the discrete values of $J_K$ converge, from above, to numbers below that of A, as the nodal $\ell^1$ penalized problem, the minimization of $\mathcal F_{\mathrm h}$, relaxes the constraint: the discrete solutions appear to approach a minimizer of a penalized problem, and for $\rho$ below the discrete multiplier the observed limit, with lower $J_K$ and a residual that does not decrease, is not a minimizer of {\rm(K)}; this is consistent with the fixed-weight integral penalty of Section~\ref{sec:penalty}, but the computed stationary solutions are not thereby proved to converge to its global minimizers. Along the center line (Figure~\ref{fig:cmpprofile}), B with $\rho=1$ differs from A only in the region of the bump, and with $\rho=0.5$ the departure there is a substantial fraction of the volume change present in the data. Variant A needs a few Newton iterations, and B the same when no node is saturated, but many more iterations of the active-set method when many are.

\begin{table}[ht]
\centering\footnotesize\setlength{\tabcolsep}{3pt}
\begin{tabular}{r|ccc|ccccc}
 & \multicolumn{3}{c|}{variant A} & \multicolumn{4}{c}{variant B, $\rho=0.1$}\\
$N$ & $\|\varphi_{\mathrm h}-\varphi_{\rm ex}\|_{L^4}$ & $\|\det\nabla\varphi_{\mathrm h}-1\|_{L^{4/3}}$ & $\max_i|\pi_i|$ & sat./nodes & $\sum_i|c_i|$ & $\|\varphi_{\mathrm h}-\varphi_{\rm ex}\|_{L^4}$ & $\|\det\nabla\varphi_{\mathrm h}-1\|_{L^{4/3}}$\\\hline
2 & $3.22\cdot10^{-3}$ & $4.51\cdot10^{-2}$ & $3.15\cdot10^{-1}$ & 10/117 & $5.08\cdot10^{-4}$ & $3.14\cdot10^{-3}$ & $4.52\cdot10^{-2}$\\
3 & $9.95\cdot10^{-4}$ & $2.13\cdot10^{-2}$ & $1.36\cdot10^{-1}$ & 12/304 & $1.70\cdot10^{-5}$ & $9.92\cdot10^{-4}$ & $2.13\cdot10^{-2}$\\
4 & $4.31\cdot10^{-4}$ & $1.24\cdot10^{-2}$ & $7.60\cdot10^{-2}$ & 0/625 & $1.33\cdot10^{-14}$ & $4.31\cdot10^{-4}$ & $1.24\cdot10^{-2}$\\
5 & $2.25\cdot10^{-4}$ & $8.11\cdot10^{-3}$ & $4.87\cdot10^{-2}$ & 0/1116 & $3.40\cdot10^{-15}$ & $2.25\cdot10^{-4}$ & $8.11\cdot10^{-3}$\\
6 & $1.32\cdot10^{-4}$ & $5.71\cdot10^{-3}$ & $3.38\cdot10^{-2}$ & 0/1813 & $3.04\cdot10^{-15}$ & $1.32\cdot10^{-4}$ & $5.71\cdot10^{-3}$\\
7 & $8.36\cdot10^{-5}$ & $4.24\cdot10^{-3}$ & $2.48\cdot10^{-2}$ & 0/2752 & $3.60\cdot10^{-15}$ & $8.36\cdot10^{-5}$ & $4.24\cdot10^{-3}$\\
8 & $5.64\cdot10^{-5}$ & $3.27\cdot10^{-3}$ & $1.90\cdot10^{-2}$ & 0/3969 & $3.96\cdot10^{-15}$ & $5.64\cdot10^{-5}$ & $3.27\cdot10^{-3}$\\
\end{tabular}
\caption{Test~1, variants A and B. Variant B with $\rho=10$ coincides with A in all printed digits and has no saturated node.}\label{tab:cmp1}
\end{table}

\begin{table}[ht]
\centering\footnotesize\setlength{\tabcolsep}{3pt}
\begin{tabular}{r|ccc|ccccc}
 & \multicolumn{3}{c|}{variant A} & \multicolumn{5}{c}{variant B, $\rho=1$}\\
$N$ & $\|\varphi_{\mathrm h}-\varphi_{\rm ex}\|_{L^4}$ & $\|\det\nabla\varphi_{\mathrm h}-1\|_{L^{4/3}}$ & $J_K$ & sat./nodes & $\sum_i|c_i|$ & $\|\varphi_{\mathrm h}-\varphi_{\rm ex}\|_{L^4}$ & $\|\det\nabla\varphi_{\mathrm h}-1\|_{L^{4/3}}$ & $J_K$\\\hline
2 & $4.89\cdot10^{-3}$ & $4.55\cdot10^{-2}$ & 0.20322 & 9/117 & $4.99\cdot10^{-3}$ & $4.69\cdot10^{-3}$ & $4.73\cdot10^{-2}$ & 0.19784\\
3 & $3.77\cdot10^{-3}$ & $2.15\cdot10^{-2}$ & 0.18427 & 28/304 & $4.28\cdot10^{-3}$ & $3.57\cdot10^{-3}$ & $2.34\cdot10^{-2}$ & 0.17979\\
4 & $3.65\cdot10^{-3}$ & $1.25\cdot10^{-2}$ & 0.18073 & 57/625 & $4.98\cdot10^{-3}$ & $3.47\cdot10^{-3}$ & $1.54\cdot10^{-2}$ & 0.17555\\
5 & $3.62\cdot10^{-3}$ & $8.20\cdot10^{-3}$ & 0.17971 & 86/1116 & $4.63\cdot10^{-3}$ & $3.45\cdot10^{-3}$ & $1.16\cdot10^{-2}$ & 0.17489\\
6 & $3.61\cdot10^{-3}$ & $5.78\cdot10^{-3}$ & 0.17933 & 161/1813 & $4.48\cdot10^{-3}$ & $3.44\cdot10^{-3}$ & $9.46\cdot10^{-3}$ & 0.17466\\
7 & $3.61\cdot10^{-3}$ & $4.29\cdot10^{-3}$ & 0.17916 & 242/2752 & $4.64\cdot10^{-3}$ & $3.44\cdot10^{-3}$ & $8.33\cdot10^{-3}$ & 0.17434\\
8 & $3.61\cdot10^{-3}$ & $3.31\cdot10^{-3}$ & 0.17908 & 329/3969 & $4.58\cdot10^{-3}$ & $3.44\cdot10^{-3}$ & $7.61\cdot10^{-3}$ & 0.17432\\
\end{tabular}
\caption{Test~2, variants A and B with $\rho=1<\max_i|\pi_i|\in[1.15,1.20]$. Variant B with $\rho=10$ coincides with A in all printed digits and has no saturated node.}\label{tab:cmp2a}
\end{table}

\begin{table}[ht]
\centering\footnotesize\setlength{\tabcolsep}{3pt}
\begin{tabular}{r|ccc|ccccc}
 & \multicolumn{3}{c|}{variant A} & \multicolumn{5}{c}{variant B, $\rho=0.5$}\\
$N$ & $\|\varphi_{\mathrm h}-\varphi_{\rm ex}\|_{L^4}$ & $\|\det\nabla\varphi_{\mathrm h}-1\|_{L^{4/3}}$ & $J_K$ & sat./nodes & $\sum_i|c_i|$ & $\|\varphi_{\mathrm h}-\varphi_{\rm ex}\|_{L^4}$ & $\|\det\nabla\varphi_{\mathrm h}-1\|_{L^{4/3}}$ & $J_K$\\\hline
2 & $4.89\cdot10^{-3}$ & $4.55\cdot10^{-2}$ & 0.20322 & 29/117 & $1.15\cdot10^{-1}$ & $2.01\cdot10^{-2}$ & $1.31\cdot10^{-1}$ & 0.12031\\
3 & $3.77\cdot10^{-3}$ & $2.15\cdot10^{-2}$ & 0.18427 & 80/304 & $1.20\cdot10^{-1}$ & $2.05\cdot10^{-2}$ & $1.19\cdot10^{-1}$ & 0.09906\\
4 & $3.65\cdot10^{-3}$ & $1.25\cdot10^{-2}$ & 0.18073 & 169/625 & $1.20\cdot10^{-1}$ & $2.05\cdot10^{-2}$ & $1.15\cdot10^{-1}$ & 0.09547\\
5 & $3.62\cdot10^{-3}$ & $8.20\cdot10^{-3}$ & 0.17971 & 312/1116 & $1.20\cdot10^{-1}$ & $2.05\cdot10^{-2}$ & $1.13\cdot10^{-1}$ & 0.09456\\
6 & $3.61\cdot10^{-3}$ & $5.78\cdot10^{-3}$ & 0.17933 & 503/1813 & $1.20\cdot10^{-1}$ & $2.05\cdot10^{-2}$ & $1.13\cdot10^{-1}$ & 0.09426\\
7 & $3.61\cdot10^{-3}$ & $4.29\cdot10^{-3}$ & 0.17916 & 764/2752 & $1.20\cdot10^{-1}$ & $2.05\cdot10^{-2}$ & $1.12\cdot10^{-1}$ & 0.09411\\
8 & $3.61\cdot10^{-3}$ & $3.31\cdot10^{-3}$ & 0.17908 & 1095/3969 & $1.20\cdot10^{-1}$ & $2.05\cdot10^{-2}$ & $1.12\cdot10^{-1}$ & 0.09403\\
\end{tabular}
\caption{Test~2, variants A and B with $\rho=0.5$.}\label{tab:cmp2b}
\end{table}

\subsection{Ordinary static block and direct pressure sampling}\label{sec:static}

The static block of Part~I (Section~\ref{sec:fullFE}) has no pressure unknown: for a prescribed stress $\tilde P$ it minimizes $\Phi$ over $V_{\mathrm h,0}$ and sets $P_{\mathrm h}=\tilde P+D\psi(\nabla\lambda_{\mathrm h})$. It was computed on both tests with three kinds of stress data: the total stress $\tilde P=P_{\rm ex}$, the representative $\tilde P=P^0_{\rm ex}$ alone, and the representative sampled on a pressure grid, that is, the data $(\tilde F,P^0_{\rm ex}-s\tilde H)$ with $n+1$ equally spaced levels $s\in[-2\alpha,0]$, of spacing $\Delta q=2\alpha/n$, where $\alpha$ is the stress scale of $W_6$; this interval is the range of $\bar q$ in \eqref{eq:qbar} and contains the values of $q_{\rm ex}$ in both tests. For sampled data the static problem is solved by the alternating iteration of data-driven solvers. The global step is the ordinary static block for the currently selected levels. The local step selects at each quadrature point the level nearest to $-(P_{\mathrm h}-P^0_{\rm ex}):\tilde H/|\tilde H|^2$, which minimizes $\psi^*(P_{\mathrm h}-P^0_{\rm ex}+s\tilde H)$ over the levels because $\psi^*$ is isotropic and increasing in the norm. The iteration starts from $s=0$ and stops when no selection changes. The deformation data enter the ordinary block only through $\tilde H$, so with total-stress data and with the representative its results are the same in both tests.

\begin{table}[ht]
\centering\footnotesize\setlength{\tabcolsep}{3pt}
\begin{tabular}{r|cc|cc|cc}
 & \multicolumn{2}{c|}{ordinary block, Tests 1 and 2} & \multicolumn{2}{c|}{direct sampling, $n=16$} & \multicolumn{2}{c}{augmented block}\\
$N$ & $\tilde P=P_{\rm ex}$ & $\tilde P=P^0_{\rm ex}$ & Test 1 & Test 2 & Test 1 & Test 2\\\hline
2 & $3.10\cdot10^{-5}$ & $5.01\cdot10^{0}$ & $5.71\cdot10^{-1}$ & $5.96\cdot10^{-1}$ & $3.61\cdot10^{-1}$ & $3.66\cdot10^{-1}$\\
3 & $2.33\cdot10^{-6}$ & $4.98\cdot10^{0}$ & $5.18\cdot10^{-1}$ & $5.35\cdot10^{-1}$ & $1.52\cdot10^{-1}$ & $1.54\cdot10^{-1}$\\
4 & $3.67\cdot10^{-7}$ & $4.98\cdot10^{0}$ & $4.79\cdot10^{-1}$ & $4.97\cdot10^{-1}$ & $8.23\cdot10^{-2}$ & $8.36\cdot10^{-2}$\\
5 & $8.73\cdot10^{-8}$ & $4.98\cdot10^{0}$ & $4.66\cdot10^{-1}$ & $4.83\cdot10^{-1}$ & $5.16\cdot10^{-2}$ & $5.25\cdot10^{-2}$\\
6 & $2.71\cdot10^{-8}$ & $4.97\cdot10^{0}$ & $4.59\cdot10^{-1}$ & $4.76\cdot10^{-1}$ & $3.54\cdot10^{-2}$ & $3.60\cdot10^{-2}$\\
7 & $1.01\cdot10^{-8}$ & $4.97\cdot10^{0}$ & $4.45\cdot10^{-1}$ & $4.61\cdot10^{-1}$ & $2.58\cdot10^{-2}$ & $2.63\cdot10^{-2}$\\
8 & $4.31\cdot10^{-9}$ & $4.97\cdot10^{0}$ & $4.43\cdot10^{-1}$ & $4.60\cdot10^{-1}$ & $1.97\cdot10^{-2}$ & $2.00\cdot10^{-2}$\\
\end{tabular}
\caption{Stress errors $\|P_{\mathrm h}-P_{\rm ex}\|_{L^{4/3}}$ of the ordinary static block (total-stress data, representative alone, sixteen pressure intervals) and of the augmented block.}\label{tab:static}
\end{table}

With total-stress data the ordinary block returns the exact stress up to quadrature, $\|P_{\mathrm h}-P_{\rm ex}\|_{L^{4/3}}=4.31\cdot10^{-9}$ at $N=8$, with one Newton iteration and no inf--sup condition (Table~\ref{tab:static}); this is the zero-distance case of the static problem of Section~\ref{sec:fullFE}. With the representative alone the error is about $5.0$ on every mesh and the computed minimum approaches $0.633$ ($0.624$ at $N=2$): the omitted reaction is not recovered, as in the hydrostatic example of Part~I. With sixteen pressure intervals the error decreases only from $0.57$ to $0.44$ in Test~1 and from $0.60$ to $0.46$ in Test~2 over the seven meshes, whereas the augmented block converges at second order. The error of direct sampling is thus governed by the pressure resolution, not by the mesh.

\begin{table}[ht]
\centering\footnotesize\setlength{\tabcolsep}{2.5pt}
\begin{tabular}{r|cccc|cccc}
 & \multicolumn{4}{c|}{Test 1} & \multicolumn{4}{c}{Test 2}\\
$n$ & $m_{\Delta q,\mathrm h}$ & bound & $\|P_{\mathrm h}-P_{\rm ex}\|_{L^{4/3}}$ & its & $m_{\Delta q,\mathrm h}$ & bound & $\|P_{\mathrm h}-P_{\rm ex}\|_{L^{4/3}}$ & its\\\hline
1 & $4.43\cdot10^{-1}$ & $9.55\cdot10^{-1}$ & $4.57\cdot10^{0}$ & 8 & $4.73\cdot10^{-1}$ & $1.07\cdot10^{0}$ & $4.65\cdot10^{0}$ & 6\\
2 & $1.30\cdot10^{-1}$ & $2.39\cdot10^{-1}$ & $2.68\cdot10^{0}$ & 7 & $1.51\cdot10^{-1}$ & $2.67\cdot10^{-1}$ & $2.88\cdot10^{0}$ & 7\\
4 & $2.98\cdot10^{-2}$ & $5.97\cdot10^{-2}$ & $1.44\cdot10^{0}$ & 8 & $3.40\cdot10^{-2}$ & $6.67\cdot10^{-2}$ & $1.51\cdot10^{0}$ & 8\\
8 & $7.85\cdot10^{-3}$ & $1.49\cdot10^{-2}$ & $7.90\cdot10^{-1}$ & 10 & $8.43\cdot10^{-3}$ & $1.67\cdot10^{-2}$ & $8.10\cdot10^{-1}$ & 10\\
16 & $2.04\cdot10^{-3}$ & $3.73\cdot10^{-3}$ & $4.43\cdot10^{-1}$ & 18 & $2.26\cdot10^{-3}$ & $4.17\cdot10^{-3}$ & $4.60\cdot10^{-1}$ & 18\\
32 & $6.37\cdot10^{-4}$ & $9.32\cdot10^{-4}$ & $2.67\cdot10^{-1}$ & 22 & $6.90\cdot10^{-4}$ & $1.04\cdot10^{-3}$ & $2.76\cdot10^{-1}$ & 21\\
64 & $1.99\cdot10^{-4}$ & $2.33\cdot10^{-4}$ & $1.60\cdot10^{-1}$ & 26 & $2.22\cdot10^{-4}$ & $2.61\cdot10^{-4}$ & $1.66\cdot10^{-1}$ & 24\\
augm. & -- & -- & $1.97\cdot10^{-2}$ & 1 & -- & -- & $2.00\cdot10^{-2}$ & 1\\
\end{tabular}
\caption{Direct pressure sampling with $n$ intervals at $N=8$: computed minimum, bound \eqref{eq:pressureResolution}, stress error and alternating iterations; last row: augmented block.}\label{tab:sampling}
\end{table}

At $N=8$ the computed minimum $m_{\Delta q,\mathrm h}$ of the sampled static problem stays below the bound \eqref{eq:pressureResolution} for every $n$, at $0.44$ to $0.85$ of it, and decreases approximately like $(\Delta q)^2$ (Table~\ref{tab:sampling}). The bound is applied to the static part, for which it only requires $P_{\rm ex}=\tilde P-q_{\rm ex}\tilde H$ with $q_{\rm ex}\in[-2\alpha,0]$; it applies to the discrete minimum because the discrete balance, tested on $V_{\mathrm h,0}$ only, admits more stresses than (B). The stress error decreases by factors between $1.6$ and $1.9$ when $\Delta q$ is halved, somewhat slower than the $O(\Delta q)$ continuum estimate \eqref{eq:stressSamplingError}, whose inf--sup argument does not carry over to levels selected at quadrature points, and at $n=64$ it is still eight times that of the augmented block on the same mesh. In Test~2 the bound is $1.07/n^2$ instead of $0.955/n^2$ because $|\tilde H|$ is larger where the data are dilated; otherwise the two tests behave alike, since the volumetric perturbation does not change the direction of $\tilde H$. The number of alternating iterations grows from $6$--$8$ at $n=1$ to $24$--$26$ at $n=64$. Measured serially at $N=8$, excluding setup and form compilation, and in multiples of the time of the augmented block, the ordinary block with total-stress data takes $0.4\times$ (a single solve, since these data already contain the reaction), whereas direct sampling takes $10.0$--$10.5\times$ for $n=8$, $16.7$--$17.4\times$ for $n=16$ and $20.1$--$20.5\times$ for $n=64$, for a stress error at least eight times larger.

\subsection{Discrete inf--sup diagnostics}\label{sec:comparison}

The mixed formulations introduce stability questions absent from the direct single-state baseline. To complement the conditional inf--sup analysis, we report the available discrete diagnostics, taking care to distinguish upper estimates from certified stability constants.

Table~\ref{tab:infsup} retains the computed upper bounds for the constrained kinematic and pressure-augmented static blocks in the gradient $L^4$ and pressure $L^{4/3}$ norms. Their values lie between $0.624$ and $0.632$ on the tested meshes. A positive upper bound is not a positive lower bound, so these computations do not establish uniform discrete stability. The ordinary static block has no pressure multiplier and needs no such diagnostic.
\begin{table}[ht]
\centering\footnotesize
\begin{tabular}{ll|ccccccc}
 & $N$ & 2 & 3 & 4 & 5 & 6 & 7 & 8\\\hline
 constrained kinematic, $H=\cof\nabla\varphi_{\mathrm h}$ & Test 1 & $0.629$ & $0.625$ & $0.624$ & $0.626$ & $0.628$ & $0.629$ & $0.629$\\
 & Test 2 & $0.629$ & $0.625$ & $0.624$ & $0.625$ & $0.628$ & $0.628$ & $0.629$\\\hline
 pressure-augmented static, $H=\tilde H$ & Test 1 & $0.632$ & $0.626$ & $0.625$ & $0.625$ & $0.628$ & $0.629$ & $0.629$\\
 & Test 2 & $0.632$ & $0.627$ & $0.625$ & $0.627$ & $0.629$ & $0.629$ & $0.630$
\end{tabular}
\caption{Upper bounds of the discrete inf--sup constants of $(\sigma_{\mathrm h},\delta\varphi_{\mathrm h})\mapsto\int_\Omega\sigma_{\mathrm h}\,H:\nabla\delta\varphi_{\mathrm h}\,\mathrm dx$ in the norms $\|\nabla\delta\varphi_{\mathrm h}\|_{L^4}$, $\|\sigma_{\mathrm h}\|_{L^{4/3}}$.}\label{tab:infsup}
\end{table}

\section{Assessment of the value of a priori material information}\label{sec:assessment}

The two uses of the incompressibility prior are logically independent. To isolate their effects, consider the four problems in Table~\ref{tab:fourcases}, all using the CMO deviation \eqref{eq:CMOdistance}. We denote the four infima by $m_1,m_2,m_3,m_4$. The principal comparison is between formulations 1 and 4; formulation 2 isolates volume enforcement and formulation 3 isolates data augmentation. Inclusion of admissible sets and material sets gives, whenever the infima are finite,
\begin{equation}\label{eq:ordercomparisons}
    m_1\le m_2,\quad m_3\le m_4,\quad m_3\le m_1,\quad m_4\le m_2.
\end{equation}
There is no general ordering between $m_1$ and $m_4$. A smaller discrepancy is not necessarily a more physical reconstruction: it may reflect a less restrictive admissible class or an augmented material set. Thus one should compare errors against a common physical reference, not just the optimized objective values.

\begin{table}[htbp]
    \centering
    \footnotesize
    \begin{tabular}{c|ll}
        & Direct measurements & Pressure-augmented measurements\\\hline
        $\mathcal E_0$ & 1: baseline (Part~I) & 3: augmentation only\\
        $\mathcal E_I$ & 2: constraint only & 4: both priors (Part~II)
    \end{tabular}
    \caption{Four formulations isolating the two independent uses of a priori knowledge. Moment balance, if required, can be imposed on every admissible class.}
    \label{tab:fourcases}
\end{table}

\subsection{Mathematical gains and costs}

The analytical results allow us to distinguish the benefits of exact admissibility from those of an enlarged material set. We assess these benefits together with the additional feasibility, compactness and stability requirements of the two operations.

The direct baseline has the least restrictive admissible class and, for fixed single-state data without moment balance, a unique solution of two strictly convex problems on affine spaces. Incompressibility is a prediction, not an enforced property. Theorem~\ref{thm:recovervolume} gives a sufficient criterion for asymptotic recovery and an a posteriori upper bound in terms of measured data inconsistency and computed deviation. In contrast, the hard constraint guarantees exact continuous incompressibility even for biased or sparse data. The price of this guarantee is the loss of convexity of the kinematic problem, additional feasibility and multiplier questions and, when imposed discretely, a recovery or penalty-limit argument. The existing theory proves minimizer convergence under explicit hypotheses, not convergence of arbitrary Newton iterates. In particular, the hard nodal constraint gives exact satisfaction of the tested moments, not pointwise determinant equality on each mesh.

Pressure augmentation removes the dependence of the material discrepancy on the arbitrary pressure shift of a representative. For exact isochoric observations this is exact prior knowledge of the constitutive set; for noisy gradients the measured pressure direction is only an approximation. Augmentation trades data acquisition for a scalar local minimization, explicitly eliminable for the chosen isotropic deviation. The noncompactness of the translation group requires a new coercivity argument. The fixed-cofactor inf--sup condition supplies it here, but uniform discrete inf--sup stability and uniform control for general changing material assignments remain open. With fixed exact representatives and an equilibrated incompressible target, Proposition~\ref{prop:commonlimit} shows that direct and augmented material sampling have the same limit; thus the prior is not needed for recovery in that case. Its benefit is reliability at finite sampling and a reduction of sampling requirements, not a different limiting constitutive response. Without a zero-distance target the two problems can have different limits.

\subsection{Computational assessment: volume enforcement}
Test~2 is a controlled kinematic comparison of formulations 1 and 2 (or 3 and 4) because, for fixed representatives and without moment balance, the kinematic objective does not depend on stress augmentation. At fixed nonzero volumetric data error, refining the mesh is not refining the material data. Table~\ref{tab:volumeBenefit} extracts the last-mesh errors from Table~\ref{tab:vol}. Hard nodal enforcement reduces the $L^{4/3}$ determinant residual by a factor of approximately $107$ at $N=8$, the deformation error by a factor of $16.3$, and the gradient error by a factor of $6.1$. These ratios are specific to this benchmark and use its common norms. They demonstrate resistance to a persistent volumetric bias, not a general bound on the relative performance of constrained and unconstrained reconstructions. The nonzero deformation and gradient errors with the constraint reflect the remaining mismatch in the supplied deformation data. The exact-data benchmark gives a zero-distance continuum kinematic target for either formulation; for that case the additional constraint is not necessary for consistency.

\begin{table}[htbp]
    \centering
    \footnotesize
    \begin{tabular}{lrrr}
        Quantity at $N=8$ & Unconstrained & Constrained & Ratio\\\hline
        $\|\det\nabla\varphi_{\mathrm h}-1\|_{L^{4/3}}$ & $3.54\cdot10^{-1}$ & $3.31\cdot10^{-3}$ & $107$\\
        $\|\varphi_{\mathrm h}-\varphi_{\rm ex}\|_{L^4}$ & $5.88\cdot10^{-2}$ & $3.61\cdot10^{-3}$ & $16.3$\\
        $\|\nabla\varphi_{\mathrm h}-F_{\rm ex}\|_{L^4}$ & $1.45\cdot10^{-1}$ & $2.38\cdot10^{-2}$ & $6.1$
    \end{tabular}
    \caption{Effect of the determinant prior in Test~2 at $N=8$ (values of Table~\ref{tab:vol}; ratio unconstrained/constrained).}
    \label{tab:volumeBenefit}
\end{table}

\begin{figure}[htbp]
    \centering
    \includegraphics[width=\textwidth]{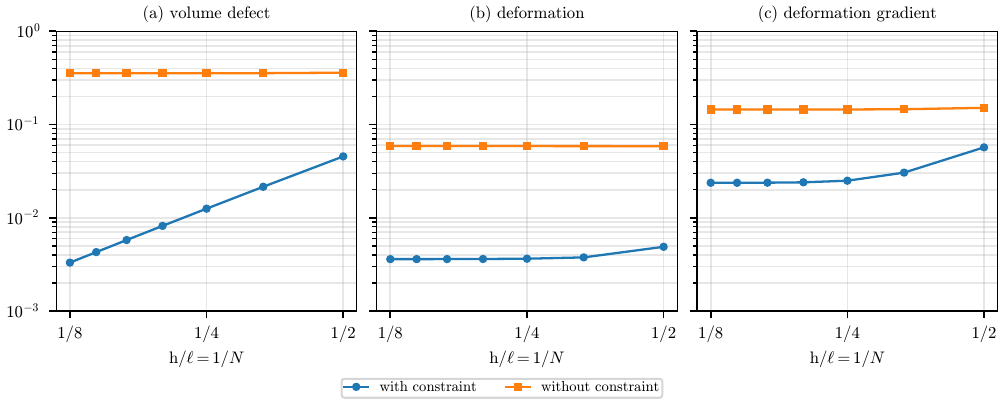}
    \caption{
        Test~2: errors with and without the constraint against the mesh size, at fixed volumetrically perturbed data (values of Table~\ref{tab:vol}).}
    \label{fig:volumeBenefit}
\end{figure}

Figure~\ref{fig:volumeBenefit} provides a graphical assessment of the computational benefits of exploiting a priori knowledge of incompressibility. Without explicit enforcement, mesh refinement does not appreciably reduce the volume defect induced by the inconsistent material data. By contrast, enforcing incompressibility through the discrete constraint results in a systematic reduction of the determinant residual. In addition, the constraint improves the reconstruction of both the deformation and its gradient, despite the remaining inconsistency of the material data.

These results illustrate a fundamental distinction between recovering incompressibility from material data and exploiting it as a priori knowledge. In the former case, recovery relies on the accuracy and coverage of the material data, and spatial refinement alone cannot eliminate a persistent material-data bias. In the latter case, the determinant constraint prevents such a bias from being transferred directly to the reconstructed volume change, subject to the accuracy of its discrete enforcement. The additional constraint thus acts as a means of suppressing physically inadmissible components of the material-data error.

For the finest mesh considered, the improvements in the three error measures are approximately
\begin{equation}
    R_{\det}=107,
    \quad
    R_{\varphi}=16.3,
    \quad
    R_F=6.1,
\end{equation}
where each ratio is defined as the unconstrained error divided by the corresponding constrained error. These improvements are obtained without increasing the amount or accuracy of the material data, but at the expense of solving a nonconvex constrained problem in place of the convex unconstrained one.

The persistence of nonzero deformation and deformation-gradient errors also shows the limitations of the a priori information: incompressibility eliminates the volumetric inconsistency of the continuous reconstructed deformation, but it cannot in general compensate for all errors in the material data.

The unconstrained baseline solves the positive-definite kinematic problem \eqref{eq:ordinarykinematic} and an analogous static dual problem for fixed assignments. In the constrained formulation the discrete kinematic equations have an additional scalar field and a mixed stationarity system for a nonconvex problem, or a nonsmooth penalty solved by an active-set method. At $N=8$, Table~\ref{tab:cmp1} lists $3969$ scalar nodes; this is the size of each of the multiplier fields $\pi_{\mathrm h}$ and $q_{\mathrm h}$ used separately in the constrained kinematic and pressure-augmented static blocks. The volume prior incurs the former additional field in the mixed implementation, and the pressure augmentation incurs the latter. The tables show that small penalty weights may leave significant volume error and many saturated nodes, while large weights in the tested cases reproduce the hard nodal stationary solution. This provides evidence about enforcement, not a timing or complexity comparison of nonlinear solvers.

\subsection{Computational assessment: material sampling}
For the manufactured Test~1, the exact nominal stress is $\tilde P-\bar q\cof F_{\rm ex}$, where $\bar q\in[-2\alpha,0]$. The following controlled sampling calculation uses the analytical fields of Section~\ref{sec:test1}; the computed minima of Table~\ref{tab:sampling} confirm it. A grid of $n+1$ equally spaced pressure levels on this interval has $\Delta q=2\alpha/n$. Equation~\eqref{eq:pressureResolution} bounds the continuum infimum of direct sampling on either admissible class by
\begin{equation}\label{eq:columnSampleBound}
    m_{\Delta q}\le \frac{\alpha^2}{2\kappa n^2}\int_\Omega|\cof F_{\rm ex}|^2\,\mathrm dx,
    \quad m_{\rm aug}=0.
\end{equation}
For the twisting column, the explicit cofactor in Section~\ref{sec:test1} gives $|\cof F_{\rm ex}|^2=3+\omega^2r^2$. Integration on the square cross-section yields
\begin{equation}
    \int_\Omega|\cof F_{\rm ex}|^2\,\mathrm dx
    =L\ell^2(3+\omega^2\ell^2/6).
\end{equation}
With the benchmark values $\ell=1$, $L=6$, $\omega=2\pi/L$, $\alpha=1$, $\kappa=10\alpha$, the right-hand side of \eqref{eq:columnSampleBound} is approximately $0.955/n^2$ in the units of the deviation. Table~\ref{tab:sampleCost} reports rounded values of this bound, not measured objective values. It quantifies the pressure resolution needed for a guaranteed small discrepancy at the exact state. Augmentation represents that pressure range with one measured representative at each deformation state, independent of $n$. The analytical stress-error bound \eqref{eq:stressSamplingError} also explains why pressure coverage matters for total-stress recovery. In Test~2 the gradient data contain a bias that pressure sampling cannot correct; the direction of the measured cofactor is unchanged by its positive scalar factor, so the augmented stress remains consistent with the manufactured target, but kinematic exactness still has to be addressed separately.

\begin{table}[htbp]
    \centering
    \footnotesize
    \begin{tabular}{rrrr}
        Intervals $n$ & Direct levels $n+1$ & $\Delta q/\alpha$ & Bound on $m_{\Delta q}$\\\hline
        1 & 2 & 2 & $9.55\cdot10^{-1}$\\
        2 & 3 & 1 & $2.39\cdot10^{-1}$\\
        4 & 5 & 0.5 & $5.97\cdot10^{-2}$\\
        8 & 9 & 0.25 & $1.49\cdot10^{-2}$\\
        16 & 17 & 0.125 & $3.73\cdot10^{-3}$\\
        32 & 33 & 0.0625 & $9.32\cdot10^{-4}$\\\hline
        Augmented & 1 & --- & $0$ (exact target)
    \end{tabular}
    \caption{Analytical upper bound on the continuum minimum of direct sampling for Test~1 (not a simulated value).}
    \label{tab:sampleCost}
\end{table}

For general local constitutive data, if $N_F$ deformation states and $N_q$ pressure levels are needed on a product grid, the direct database contains $N_FN_q$ observations and the augmented database contains $N_F$ representatives. An exhaustive local assignment checks that many candidates, respectively; in the augmented case each candidate requires only a projection along its known cofactor, precomputable for fixed data. Efficient search structures can change the actual operation count. Moreover, the pressure-augmented global step has an additional multiplier and stability requirements in the separated discretization. For fixed representatives the measurements of Section~\ref{sec:static} show that augmentation is about twenty times faster than direct sampling with $n=64$ and eight times more accurate; for general databases with search structures no such conclusion is drawn. This is precisely the trade-off between acquiring more material information and incorporating a known constitutive invariance into the data set, in the spirit of KO.

For fixed representatives and without moment balance the kinematic and static blocks are independent, so the four formulations of Table~\ref{tab:fourcases} combine the unconstrained or constrained kinematic block with the directly sampled or augmented static block. Table~\ref{tab:formulations} assembles them for Test~2 at $N=8$, with the finest pressure grid $n=64$ for direct sampling. The volume prior acts only on the kinematic errors, which it reduces by the factors of Table~\ref{tab:volumeBenefit}; pressure augmentation acts only on the static errors, which it reduces by factors of about $8$ (stress) and $7$ (pressure) at a twentieth of the static solution time; for direct sampling $q_{\mathrm h}=-(P_{\mathrm h}-P^0_{\rm ex}):\tilde H/|\tilde H|^2$. For the same representative data, formulation~4 attains the smallest error in every quantity, jointly with formulation~2 for the kinematic and formulation~3 for the static errors, and formulation~1, which uses neither prior, the largest; total-stress data, which already contain the reaction, give the exact stress.

\begin{table}[htbp]
\centering\footnotesize\setlength{\tabcolsep}{3pt}
\begin{tabular}{c|ccc|ccc}
 & \multicolumn{3}{c|}{kinematic block} & \multicolumn{3}{c}{static block}\\
formulation & $\|\det\nabla\varphi_{\mathrm h}-1\|_{L^{4/3}}$ & $\|\varphi_{\mathrm h}-\varphi_{\rm ex}\|_{L^4}$ & $\|\nabla\varphi_{\mathrm h}-F_{\rm ex}\|_{L^4}$ & $\|P_{\mathrm h}-P_{\rm ex}\|_{L^{4/3}}$ & $\|q_{\mathrm h}-q_{\rm ex}\|_{L^{4/3}}$ & time\\\hline
1 & $3.54\cdot10^{-1}$ & $5.88\cdot10^{-2}$ & $1.45\cdot10^{-1}$ & $1.66\cdot10^{-1}$ & $7.68\cdot10^{-2}$ & $20.5\times$\\
2 & $3.31\cdot10^{-3}$ & $3.61\cdot10^{-3}$ & $2.38\cdot10^{-2}$ & $1.66\cdot10^{-1}$ & $7.68\cdot10^{-2}$ & $20.5\times$\\
3 & $3.54\cdot10^{-1}$ & $5.88\cdot10^{-2}$ & $1.45\cdot10^{-1}$ & $2.00\cdot10^{-2}$ & $1.08\cdot10^{-2}$ & $1\times$\\
4 & $3.31\cdot10^{-3}$ & $3.61\cdot10^{-3}$ & $2.38\cdot10^{-2}$ & $2.00\cdot10^{-2}$ & $1.08\cdot10^{-2}$ & $1\times$\\
\end{tabular}
\caption{The four formulations of Table~\ref{tab:fourcases} for Test~2 at $N=8$; direct sampling with $n=64$; serial static solution time in multiples of that of the augmented block.}\label{tab:formulations}
\end{table}

\subsection{Scope of the comparison}

The preceding comparisons isolate specific effects of the two priors but do not constitute a comprehensive end-to-end comparison of material acquisition and solver cost. We therefore delineate the scope of the numerical evidence and the conditions under which the priors are appropriate.

The most informative further experiment would generate increasingly dense, independently sampled total-stress databases with progressively reduced gradient noise, compare formulations 1--4 on identical meshes and loads, and measure determinant residuals, stress and gradient errors, numbers of data assignments and runtime. The present work provides the analytical benchmark, the constrained/unconstrained kinematic comparison and the comparison of direct and augmented pressure sampling for fixed representatives (Table~\ref{tab:formulations}), but not this full experiment. For applications in which incompressibility is unknown, the baseline remains appropriate and volume errors may be monitored by \eqref{eq:volumeFromData}. If incompressibility is reliable prior information, imposing it removes dependence on data quality for the continuum determinant constraint; pressure augmentation is particularly useful when pressure variation is expensive to sample. If the material is only nearly incompressible or the cofactor directions of the observations are unreliable, those priors may introduce bias and should not be regarded as universally advantageous.

\section{Conclusions}\label{sec:conclusions}

We have compared recovery of incompressibility from material data alone with explicit exploitation of known incompressible material behavior within the original CMO framework. Part~I leaves the determinant unconstrained in the admissible class and uses measured total nominal stresses directly. Part~II imposes the determinant constraint and extends the observed stresses along their cofactor pressure lines in the spirit of KO's augmentation by material symmetries. The two operations are independent. In both parts the discrepancy is the same convex-conjugate CMO pair, and no state-dependent stress projection or modification of the distance is introduced.

The first accomplishment is a direct quantitative criterion for the emergence of incompressibility from data. The $L^{4/3}$ volume defect is bounded by the defect of the selected observations plus a constant times the $L^4$ gradient mismatch for bounded gradients. In the zero-discrepancy data limit, with asymptotically isochoric observations, this proves strong convergence of the determinant without introducing a multiplier or penalty or requiring full stress compactness. The existence of a resolved zero-distance comparison state suffices for vanishing minimal discrepancy; data convergence by itself does not. General nonconvex data still require material consistency, compactness and weak lower semicontinuity or relaxation. For fixed singleton total-stress data without moment balance the direct baseline consists of two strictly convex problems; their conforming approximations converge strongly under the stated standard approximation conditions. The baseline therefore provides a simpler mathematical and computational starting point than a mixed incompressible formulation.

The second accomplishment is to identify what exact constraint enforcement buys. Weak continuity of minors gives weak closedness of the isochoric admissible class and, together with coercivity and weak lower semicontinuity, constrained existence. Feasible fixed total-stress data satisfy the relevant hypotheses. The $L^1$ penalty has minimizers and converges variationally to the hard constraint without a multiplier hypothesis; the existence of a bounded global saddle-point multiplier provides a sufficient condition for finite-weight global exactness. The nodal penalty used in the computations satisfies a weak liminf consistency estimate, and strong recovery provides admissible mesh--data--penalty diagonals for fixed singleton data. Incompressibility is exact for continuous constrained states regardless of measurement noise, but the hard nodal finite element constraint is only a weak enforcement. The mathematical costs are nonconvexity, discrete recovery conditions, possible multiplier nonexistence and stability questions.

The third accomplishment concerns the reduction in sampling by material augmentation. Pressure translations constitute a noncompact group, in contrast to the rotational augmentation of KO. They destroy standard CMO material coercivity even for a fixed representative. For fixed bounded cofactors, a cofactor-weighted inf--sup condition restores coercivity through equilibrium and characterizes the unique fully equilibrated stress and relative pressure in the separated problem. The pressure-sampling theorem proves convergence of increasingly fine finite grids on expanding pressure intervals to the augmented objective on either fixed admissible class. With a compatible isochoric gradient representative and a zero-deviation equilibrium target, both principal formulations have the same limit, with strong phase-space recovery under the fixed-cofactor inf--sup hypothesis. On bounded pressure ranges the explicit sampling estimate quantifies the additional pressure resolution required in the direct approach. This provides a rigorous link between the two levels of prior knowledge, rather than a claim of finite-data equivalence. The determinant multiplier remains an optimization variable distinct from the relative material pressure.

The manufactured twisting-column computations support the kinematic and static comparisons. With exact gradient data, both approaches are consistent with the isochoric continuum target. At fixed volumetric bias, the unconstrained numerical reconstruction retains a substantial volume residual as the mesh is refined; on the finest reported mesh the constrained reconstruction reduces the residual by a factor of about $107$, the deformation error by $16.3$ and the gradient error by $6.1$. The pressure-augmented block recovers the omitted reaction at the observed rates, whereas the ordinary static block with the representative alone does not recover it. With directly sampled pressure levels the computed minimum stays below the analytical bound and the stress error decreases with the pressure spacing; with $65$ levels it is still about eight times that of the augmented block, at about twenty times its static solution time. The tables concern fixed spatial targets and fixed representatives, not independently sampled databases; beyond these static timings they do not establish speedup, global minimization or uniform discrete stability. Reported inf--sup upper bounds are not positive lower-bound certificates. The reduction of material sampling dimension and the additional multiplier degrees of freedom in the augmented and constrained solves are two opposing contributions to computational cost.

Important limitations remain: uniform control for varying unbounded pressure-augmented material sets, lower semicontinuity and relaxation for general objective point clouds, continuous stationary multiplier existence, exact discrete hard-constraint recovery and a uniform cofactor inf--sup estimate for the chosen variable-coefficient finite element spaces. The theory also does not enforce global injectivity, and the separated numerical examples do not impose moment balance, although joint continuous existence follows under the corresponding hypotheses. Future work should address these issues and perform the four-formulation study with independently sampled databases described above, including runtime and storage, gradient-noise reduction and independent total-stress observations at different pressures. It should also investigate near-incompressibility, where an exact prior may be inappropriate.

The main conclusion is that exploiting the incompressibility prior is not necessary for consistency when the data resolve an attainable incompressible response, but can provide much stronger control at finite and imperfect sampling and eliminate an otherwise necessary experimental pressure dimension. Its advantage is consequently conditional on the reliability of the prior and the relevant approximation regime. This distinction gives a common interpretation of nonlinear constraint enforcement and KO-inspired data augmentation without departing from the original CMO discrepancy.

\section*{Acknowledgments}

RC gratefully acknowledges support from the ICREA Acad\`emia programme of the Generalitat de Catalunya.

CGG gratefully acknowledges the financial support from the European Research Council through the ERC Consolidator Grant ``DATA-DRIVEN OFFSHORE'' (Project ID 101083157).

MO gratefully acknowledges the financial support of the \emph{Centre Internacional de M\`etodes Num\`erics a l'Enginyeria} (CIMNE) of the \emph{Universitat Polit\`ecnica de Catalunya} (UPC), Spain, through the \emph{UNESCO Chair in Numerical Methods in Engineering}.

\section*{Funding}
This work was supported by the ICREA Acad\`emia programme of the Generalitat de Catalunya (R.~Codina), by the European Research Council through the ERC Consolidator Grant ``DATA-DRIVEN OFFSHORE'', Project ID 101083157 (C.~G.~Gebhardt), and by the Centre Internacional de M\`etodes Num\`erics a l'Enginyeria (CIMNE), Universitat Polit\`ecnica de Catalunya, through the UNESCO Chair in Numerical Methods in Engineering (M.~Ortiz).

\section*{CRediT authorship contribution statement}
\noindent R.~Codina: Conceptualization, Methodology, Formal analysis, Investigation, Writing -- original draft, Writing -- review \& editing.

\noindent C.~G.~Gebhardt: Conceptualization, Methodology, Formal analysis, Investigation, Software, Writing -- original draft, Writing -- review \& editing.

\noindent M.~Ortiz: Conceptualization, Methodology, Formal analysis, Investigation, Writing -- original draft, Writing -- review \& editing.

\section*{Declaration of competing interest}
The authors declare the following financial interests/personal relationships which may be considered as potential competing interests: R.~Codina reports financial support provided by the Government of Catalonia; C.~G.~Gebhardt reports financial support provided by the European Research Council; M.~Ortiz reports financial support provided by the International Centre for Numerical Methods in Engineering (CIMNE). The authors declare that they have no other known competing financial interests or personal relationships that could have appeared to influence the work reported in this paper.

\section*{Data availability}
The code and data supporting the numerical results are available from the corresponding author upon reasonable request.

\FloatBarrier

\end{document}